\documentclass[twoside]{article}

\usepackage{aistats2027}

\usepackage{times}
\usepackage{amsmath,amssymb,amsthm}
\usepackage{graphicx}
\usepackage{booktabs}
\usepackage[round,semicolon]{natbib}
\usepackage[colorlinks=true,linkcolor=black,citecolor=black,urlcolor=black]{hyperref}

\newtheorem{theorem}{Theorem}
\newtheorem{proposition}[theorem]{Proposition}
\newtheorem{lemma}[theorem]{Lemma}
\newtheorem{corollary}[theorem]{Corollary}
\newtheorem{assumption}{Assumption}
\theoremstyle{remark}
\newtheorem{remark}{Remark}
\theoremstyle{plain}

\newcommand{\dist}{d}
\newcommand{\prox}{\operatorname{prox}}
\newcommand{\Log}{\operatorname{Log}}
\newcommand{\Exp}{\operatorname{Exp}}
\newcommand{\E}{\mathbb{E}}
\newcommand{\R}{\mathbb{R}}
\newcommand{\Hyp}{\mathbb{H}}
\newcommand{\M}{\mathcal{M}}
\newcommand{\F}{\mathcal{F}}

\DeclareMathOperator*{\argmin}{arg\,min}

\begin{document}

\twocolumn[
\aistatstitle{A Stability Frontier for Implicit Riemannian SGD in Hyperbolic Space}
\aistatsauthor{ Marios Papamichalis }
\aistatsaddress{ Regina Ruane } ]

\begin{abstract}
Hyperbolic embeddings are trained with Riemannian stochastic gradient descent (RSGD), which becomes unstable at large step sizes: points are pushed toward the boundary of the Poincaré ball until floating-point arithmetic can no longer represent them, and their updates vanish. Existing safeguards, such as projection onto a ball or a change of parameterization, are chosen by experiment. We ask which property of the loss and of the update keeps the iterate bounded at a fixed step size. For one point moving against fixed anchors, the other points of its training examples, we prove that the answer is the tail of the repulsive force: if the force decays with distance, the implicit (proximal) update, which evaluates the force at the new point, drifts inward in expectation beyond a radius that grows logarithmically in the step size for an exponentially decaying force, while the outward move of one explicit step grows linearly. We then show that the softmax loss of hyperbolic embedding lacks this property: its weights do not change when all distances grow together, so the radius alone never implies a restoring drift. We therefore study the order in which an incremental implicit update applies the terms of the loss. Applying the attraction of the related pair after the repulsions of the sampled unrelated nodes, we prove that, for one node and under conditions checked at each example, the iterate stays in a ball for step sizes in an explicit interval. On WordNet, this reordering, with the same loss and no extra cost over the other orders, raises the smallest step size at which every seed fails from 10 to 1000, and direct tests confirm each statement in the setting it assumes.
\end{abstract}

\section{Introduction}
\label{sec:intro}

Hyperbolic space embeds hierarchies with low distortion, and embeddings of graphs such as the WordNet noun hierarchy are trained by RSGD on a loss that pulls related nodes together and pushes unrelated nodes apart \citep{nickel2017}. The step size $\gamma$ (the learning rate) is limited by a numerical failure. On WordNet mammals at $\gamma=10$, nodes reach the boundary of the Poincar\'e ball within one epoch: their norm reaches the clamp value $1-10^{-15}$ of our implementation, hyperbolic radius $35.23$, and the Riemannian scaling of the gradient then makes every later update numerically zero \citep{mishne2023}. At $\gamma=0.03$, where RSGD reaches its best accuracy, the same run stays bounded. Published methods therefore add a safeguard chosen by experiment: burn-in and projection onto a ball \citep{nickel2017}, adaptive normalization \citep{becigneul2019}, another model of hyperbolic space \citep{nickel2018,yu2019}, or a Euclidean parameterization \citep{mishne2023}. Projection bounds the iterate through a cap radius fixed by hand, and none of the others comes with a condition under which the iterate provably stays bounded.

\begin{figure*}[t]
\centering
\includegraphics[width=0.96\textwidth]{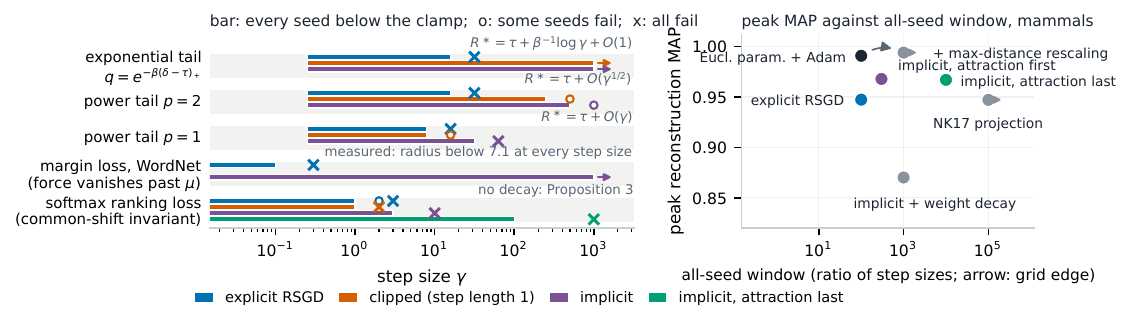}
\caption{Left: for each force tail and update (legend below), the step sizes over which every seed stays below the clamp radius $35.23$, drawn to the last passing grid point; an open circle marks the first grid point at which some seed fails, a cross the first at which every seed fails, an arrow a range reaching the edge of the grid. Decaying rows: the synthetic task of Section~\ref{sec:experiments} (twenty seeds); margin and softmax rows: WordNet mammals after $300$ epochs (five seeds; clipping not run on the margin loss; the margin bar is attraction first; on the softmax row the third range is attraction first and the fourth attraction last). Grey text: the sufficient radius of Theorem~\ref{thm:tail}(b) up to its $O(1)$ term, or the measured radius or relevant result. Right: peak reconstruction MAP against the all-seed window for seven methods of Table~\ref{tab:conv} (clipping, burn-in, Lorentz, geoopt, random order and post-step rescaling omitted); arrows mark windows reaching the edge of the grid, grey marks a radius cap or contraction, and the curved arrow the rescaling of \citet{bdeir2025} added to the Euclidean parameterization.}
\label{fig:frontier}
\end{figure*}

We ask two questions. Which property of the loss and of the update keeps a stochastic iterate bounded at a fixed step size? When the loss has no such property, can the update itself provide one, without changing the loss? The first question concerns stochastic approximation with repulsive terms, which convergence analyses of Riemannian and proximal methods do not cover: they assume geodesic convexity \citep{bacak2014sior,martinezrubio2024} or a Lyapunov drift condition \citep{durmus2021}. The second is practical: a wider range of stable step sizes makes the step size easier to choose.

A training example consists of a node $u$, a related node $v$ (the positive) and $k$ sampled unrelated nodes $w_1,\dots,w_k$ (the negatives); we call $v$ and the $w_j$ the anchors of the example. We answer both questions for one node moving against the anchors of an example. The answer to the first question is the tail of the repulsive force. When the force decays with distance, the implicit (proximal) update evaluates it after the move, where it is weaker, and the expected radial drift is inward beyond a radius logarithmic in $\gamma$ for an exponential tail and polynomial for a power tail, whereas the excursion of one explicit step grows linearly in $\gamma$ for every tail. The softmax ranking loss of hyperbolic embedding lacks this property: its weights do not change when all distances grow by the same amount, so the radius alone never implies a restoring drift. The answer to the second question is the order in which an incremental implicit update applies the proximal maps of the terms. Applying the attraction to the positive pair after the repulsions from the negatives evaluates it at the enlarged distance, where the pull is stronger, so the node is pulled back after the negatives push it out. With the same loss and the same block solves in a different sequence, this reordering raises the first tested step size at which every seed fails on WordNet mammals from $10$ (attraction first) to $1000$ (Figure~\ref{fig:frontier}).

We are not aware of a prior analysis of boundedness for a Riemannian stochastic iterate under a loss with repulsive terms, or of a result in which the order of incremental proximal steps changes the sign of the radial drift. Earlier analyses of the order of incremental methods concern the constant of a convergence rate \citep{bertsekas2011}, which cannot separate two orders that agree to first order in $\gamma$.

\paragraph{Contributions.}
\emph{(i)} We classify repulsive forces by their tail and prove a sufficient radius beyond which the expected drift of the implicit step is inward, logarithmic in $\gamma$ for an exponential tail and polynomial for a power tail, whereas the explicit one-step excursion is linear in $\gamma$ for every tail (Theorem~\ref{thm:tail}).
\emph{(ii)} We prove that the softmax ranking loss is invariant under a common shift of all distances and that the radius alone does not determine the sign of the radial displacement of a gradient step (Proposition~\ref{prop:flat}).
\emph{(iii)} We derive the second-order radial displacement of the incremental implicit update and show that its sign depends on the order of the terms, with an explicit threshold on the softmax weight of the positive pair (Proposition~\ref{prop:order}).
\emph{(iv)} We prove, for the attraction-last order, a conditional invariant ball whose radius exceeds the radius of the anchors by $2\log(1+\gamma\Omega)$ plus a margin, with $\Omega$ the odds sum of the repulsive weights of an example, for step sizes in an explicit interval and without a small-step expansion (Theorem~\ref{thm:invariant}).
\emph{(v)} On WordNet mammals, the incremental implicit update reaches a peak reconstruction MAP of $0.967$ against $0.947$ for explicit RSGD, and the attraction-last order widens the range of step sizes at which every seed survives from a factor of $100$ (explicit RSGD) and $300$ (attraction first) to $10^4$. On two collaboration graphs it keeps held-out link-prediction MAP at $0.355$ and $0.229$ at $\gamma=10$, where projection scores $0.006$ and $0.002$ and every seed of explicit RSGD fails, and in $\R^{10}$ it alone keeps the largest norm below $10^2$ at $\gamma=100$ (Table~\ref{tab:euclid}). The rescaled Euclidean parameterization has a higher peak ($0.994$), and projection is better on the full noun hierarchy.
\emph{(vi)} We check each statement numerically in the setting it assumes and measure the conditions of Theorem~\ref{thm:invariant} in training (Appendix~\ref{app:tests}).

\section{Related Work}
\label{sec:related}

\textbf{Implicit and proximal steps.} The proximal point iteration on Hadamard spaces and its incremental form are due to \citet{bacak2013,bacak2014sior}, with the Euclidean incremental analysis in \citet{bertsekas2011}. \citet{martinezrubio2024} bound the iterates of Riemannian gradient descent and proximal point under geodesic convexity. Implicit stochastic gradient descent is studied by \citet{toulis2014,toulis2017,toulis2021} and \citet{ryu2014}, and model-based variants by \citet{asi2019}. These results concern convergence or confinement for objectives with a minimizer; the quantity here is the radius reached at a fixed step size under repulsive terms.

\textbf{Riemannian stochastic optimization.} Convergence of RSGD is due to \citet{bonnabel2013}, with rates in \citet{zhangsra2016} and adaptive and learning-rate-free variants in \citet{becigneul2019,dodd2024}. \citet{durmus2021} study fixed-step Riemannian stochastic approximation under a Lyapunov drift condition, with strongly geodesically convex objectives as the main application, whereas the conditions here are on the repulsive-force tail of a nonconvex loss.

\textbf{Hyperbolic embedding and its numerics.} \citet{nickel2017,nickel2018} introduced the task and the two models used here, \citet{sala2018} quantify the precision a hyperbolic representation demands, \citet{yu2019} address representation error with tiling, and \citet{mishne2023} analyse representation limits and gradient behaviour in the Poincar\'e, Lorentz and Euclidean parameterizations. \citet{bdeir2025} add a smooth maximum-distance rescaling, of which we test the scaling component. We adapt the Euclidean parameterization to the softmax objective and compare it empirically, since Proposition~\ref{prop:flat} concerns the intrinsic gradient step only.

\section{Incremental Implicit Updates}
\label{sec:algo}

Let $\M$ be a Hadamard manifold. For a geodesically convex loss $\ell(\cdot;\xi)$ the implicit, or proximal, stochastic step is
\begin{equation}
\theta_n=\arg\min_{\theta\in\M}\Big\{\ell(\theta;\xi_n)+\tfrac{1}{2\gamma_n}\dist^2(\theta,\theta_{n-1})\Big\},
\label{eq:implicit}
\end{equation}
well posed for $\gamma_n>0$ by strong convexity of the second term (Appendix~\ref{app:wellposed}). The sampled loss of hyperbolic embedding is not geodesically convex and \eqref{eq:implicit} has no closed form for it, so the scheme used here composes the proximal maps of $k+1$ pairwise blocks, one for each anchor of the example defined below, in an order $\pi$,
\begin{equation}
\theta_n=\prox_{\gamma_n f_{\pi(k)}}\circ\cdots\circ\prox_{\gamma_n f_{\pi(0)}}(\theta_{n-1}),
\label{eq:incremental}
\end{equation}
each $f_j$ depending on $\theta$ only through the distance to one anchor, so that each block is a scalar problem; the notation suppresses the anchor, which the block also moves. Our principal objective is the softmax ranking loss of \citet{nickel2017}. An example draws a positive pair $(u,v)$ from the training relation and $k$ negatives $w_1,\dots,w_k$, and contributes
\begin{equation}
\ell(u,v,w_{1:k})=-\log\frac{e^{-\dist(u,v)}}{e^{-\dist(u,v)}+\sum_{j=1}^{k}e^{-\dist(u,w_j)}} .
\label{eq:softmax}
\end{equation}
Write $d_0=\dist(u,v)$, $d_j=\dist(u,w_j)$, $Z=\sum_{i=0}^ke^{-d_i}$ and $p_i=e^{-d_i}/Z$ for the softmax weights at the start of the example, and $C_i=Z-e^{-d_i}$ for the competitor sums. The blocks are $f_0(\delta)=\delta+\log(C_0+e^{-\delta})$ for the positive pair and $f_j(\delta)=\log(C_j+e^{-\delta})$ for negative $j$, with $C_i$ held fixed during the example, so their forces $\phi_0=f_0'$ and $q_j=-f_j'$, with $\phi_0(\delta)=C_0/(C_0+e^{-\delta})$ and $q_j(\delta)=e^{-\delta}/(C_j+e^{-\delta})$, vary with the current pair distance. At the start state the block gradients sum to the gradient of \eqref{eq:softmax}. The sum of the blocks is not the loss, and the composition is not the joint proximal map \eqref{eq:implicit}; an approximate solver for \eqref{eq:implicit} itself, with $25$ inner steps, fails in every seed at $\gamma=1$ and $10$ (Appendix~\ref{app:tables}). Each block moves both of its endpoints. The attractive block solves
\begin{equation}
h=\min\big\{\gamma\,\phi_0(\widetilde D-2h),\ \tfrac12\widetilde D\big\},
\label{eq:block-att-cap}
\end{equation}
where $h$ is the move of each endpoint, $\widetilde D$ is the pair distance immediately before the block, and the minimum encodes that the two endpoints never pass each other. Table~\ref{tab:algo} gives one example. We call this scheme (frozen coupling: the $C_i$ fixed during an example) the incremental implicit update, with the orders attraction first, attraction last and random order; examples are processed one at a time, each reading the current embedding.

\begin{table}[t]
\caption{One example of the incremental implicit update on the softmax ranking loss, as run in the experiments; each scalar equation is monotone in $h$ and solved by a safeguarded Newton iteration (Appendix~\ref{app:tests}). Reversing steps 2 and 3 gives attraction first, and a uniformly random permutation of the $k+1$ blocks the random order.}
\label{tab:algo}
\centering
\small
\begin{tabular}{@{}p{0.94\columnwidth}@{}}
\toprule
\textbf{One example, attraction-last order} \\
\midrule
\textbf{input} embeddings of $u$, $v$, $w_1,\dots,w_k$; step size $\gamma$ \\
1. compute $d_i$, $Z$ and the competitor sums $C_i=Z-e^{-d_i}$ and hold the $C_i$ fixed \\
2. \textbf{for} $j=1,\dots,k$: solve $h=\gamma\,q_j(\dist(u,w_j)+2h)$ for $h\ge0$ and move $u$ and $w_j$ apart by $h$ each \\
3. solve \eqref{eq:block-att-cap} with $\widetilde D=\dist(u,v)$ and move $u$ and $v$ together by $h$ each \\
\textbf{output} the updated embeddings \\
\bottomrule
\end{tabular}
\end{table}

\begin{lemma}[Geodesic reduction, Appendix~\ref{app:reduction}]
\label{lem:reduction}
Let $f(\theta)=\varphi(\dist(\theta,a))$ with $\varphi$ convex, non-decreasing and differentiable on $(0,\infty)$, and $D=\dist(\theta,a)$. Then $\prox_{\gamma f}(\theta)$ lies on the geodesic from $\theta$ to $a$ at distance $t^\ast\le D$ from $\theta$: $t^\ast=D$ when $D/\gamma\le\varphi'_+(0)$, and otherwise $t^\ast<D$ is the unique root of $t=\gamma\varphi'(D-t)$. For a repulsive term $f=-\psi(\dist(\theta,a))$ with $\psi$ concave, non-decreasing and differentiable, and $D>0$, the map moves $\theta$ away from $a$ by the root $s^\ast$ of $s=\gamma\psi'(D+s)$. When both endpoints are free the same roots apply with $\gamma$ replaced by $2\gamma$ and each endpoint moving half the distance. Appendix~\ref{app:reduction} treats nonsmooth profiles and the collision $t^\ast=D$, and Appendix~\ref{app:stability} the coincidence $D=0$.
\end{lemma}

The analysis uses two properties of the blocks: an attractive block never moves a point past its anchor, and a repulsive block is damped because the force is evaluated at the post-update distance $D+s$ and not at $D$. A block costs one distance, one geodesic point and one scalar root (median $0.29$ s per epoch on WordNet mammals with $50$ negatives, against $0.18$ for the identically compiled explicit step); the three orders perform the same block solves in a different sequence.

\section{The Stability Frontier}
\label{sec:frontier}

Fix $o\in\M$, write $\rho(\theta)=\dist(\theta,o)$ and $B(o,R_0)$ for the closed ball of radius $R_0$ about $o$. Throughout this section a single point moves against anchors held fixed inside $B(o,R_0)$, that is, the dynamics of one node with the rest of the embedding fixed.

\begin{assumption}[Force tail]
\label{ass:tail}
Each step processes at most $m$ terms, each a convex, lower-semicontinuous function of the distance to one anchor in $B(o,R_0)$, non-decreasing (attractive) or non-increasing (repulsive). With conditional probability at least $p_a$, the step contains an attractive term whose subgradient is bounded below by $c_a>0$ at distances at least $1$. The repulsive force is bounded by $G_r\,q(\delta)$ with $q:[0,\infty)\to(0,1]$ non-increasing and $q\equiv1$ on $[0,\tau]$. Step sizes satisfy $\gamma_n\le\bar\gamma$ and $\E\,\rho(\theta_0)<\infty$.
\end{assumption}

\begin{theorem}[Force tails, Appendices~\ref{app:stability} and~\ref{app:instability}]
\label{thm:tail}
Under Assumption~\ref{ass:tail}, with $\gamma>0$ fixed:
\emph{(a)} one explicit repulsive step at pair distance $\delta$ moves the point away from the anchor by exactly $\gamma$ times the force there, which is linear in $\gamma$ for every tail.
\emph{(b)} one implicit repulsive step moves it by $s^\ast$ obeying $s^\ast\le\gamma G_rq(\delta+s^\ast)$, with equality when the force saturates the bound, and if $q(\delta)\to0$ as $\delta\to\infty$ there is a radius $R^\ast$ beyond which the expected radial drift of one step is negative, with $R^\ast=\tau+\beta^{-1}\log\gamma+O(1)$ for $q(\delta)=e^{-\beta(\delta-\tau)_+}$ and $R^\ast=\tau+O(\gamma^{1/p})$ for $q(\delta)=(1+(\delta-\tau)_+)^{-p}$, where the $O(1)$ is explicit in Appendix~\ref{app:stability} and depends on $R_0$, $m$, $G_r$, $p_a$ and $\beta$, and on $c_a$ only for $\gamma<1/c_a$.
\emph{(c)} if the point is at radius in $[\tau-1,\tau+1]$ and the sampled term is a single repulsive term whose force at the current distance is at least $F_0$, one explicit step moves it to radius at least $\gamma F_0+\tau-1-2R_0$, so no bound on the explicit excursion that is uniform in $\gamma$ exists.
\end{theorem}

\emph{Interpretation.} Part (b) gives a sufficient radius beyond which the attractive pull dominates one implicit repulsive excursion on average; it is not a characterization of where the motion stops, and an expected drift is not by itself a pathwise bound. Part (c) rules out a $\gamma$-uniform bound on the explicit excursion, not boundedness of the explicit iterate.

The softmax ranking loss does not satisfy Assumption~\ref{ass:tail}, because its repulsive weights depend on all distances of the example.

\begin{proposition}[Common-shift invariance, Appendix~\ref{app:flat}]
\label{prop:flat}
For the softmax ranking loss on the hyperbolic space $\Hyp^d_\kappa$ of dimension $d\ge2$ and sectional curvature $-\kappa$, with anchors in $B(o,R_0)$, $R_0>0$, and the moving point at radius $\rho=\rho(\theta)>R_0$:
\emph{(a)} the loss and its weights are invariant under a common shift of all $k+1$ distances, on the set of shifted tuples that remain realizable.
\emph{(b)} the total force on the moving point has magnitude at most $2(1-p_0)e^{-\sqrt\kappa(\rho-R_0)}$ and its radial component has magnitude at most $(1-p_0)e^{-2\sqrt\kappa(\rho-R_0)}$, and these bounds do not determine the sign of the radial component, which can take either sign.
\emph{(c)} the radial displacement of one step $\Exp_\theta(z)$, $z$ a tangent vector at $\theta$, is given by an exact criterion in the radial and tangential parts of $z$, so the sign of one gradient step is not determined by $\rho$ alone, for any $\gamma$.
\end{proposition}

\emph{Interpretation.} By (a), a common additive shift of all distances leaves the weights unchanged wherever the shifted configuration is realizable, so the weights $p_j$ need not vanish at large radius and no envelope of the kind Assumption~\ref{ass:tail} requires holds uniformly over configurations. The radial component in (b) decays twice as fast as the force because at large radius every anchor lies in almost the same direction. Appendix~\ref{app:flat} gives a one-negative configuration with inward drift. The proposition does not prove that every update fails, only that no restoring drift follows from the radius alone. Section~\ref{sec:order} studies the order of the terms as an alternative to a radius control.

\section{Term Order and a Finite-Step Ball}
\label{sec:order}

One example of the softmax loss contributes an attractive term with softmax weight $p_0$ and $k$ repulsive terms with weights $p_j$. Write $\bar p=(1-p_0)/k$ for the equal-weight case, $\omega_j=p_j/(1-p_j)$, $\Omega=\sum_j\omega_j$ and $S_\gamma=\log(1+\gamma\Omega)$, all computed for the example being processed.

\begin{proposition}[Order-dependent drift, Appendix~\ref{app:order}]
\label{prop:order}
Consider the two-endpoint frozen-coupling scheme of Section~\ref{sec:algo} on $\Hyp^d_\kappa$ with $\kappa>0$, with fresh anchors used once each, all on the geodesic through $o$ and the central point and on the same side of the point as $o$, so that the direction away from every anchor is the outward radial direction, and equal repulsive weights $\bar p=(1-p_0)/k$. The radial displacement of the central point over one example is
\[
\Delta_L=\gamma^2(1-p_0)^2\Big[p_0-\frac{(1-\bar p)(k+3)}{2k}\Big]+O(\gamma^3)
\]
with attraction last and
\[
\Delta_F=\gamma^2(1-p_0)^2\Big[2p_0+\frac{(1-\bar p)(k-3)}{2k}\Big]+O(\gamma^3)
\]
with attraction first. For every sufficiently small $\gamma$ the attraction-first scheme moves the point outward whenever $k\ge3$, and the attraction-last scheme moves it inward when $p_0<(1-\bar p)(k+3)/(2k)$ and outward when $p_0$ exceeds that threshold, and at equality the second-order term vanishes.
\end{proposition}

\emph{Interpretation.} A positive pair that is distant relative to the sampled negatives has a small $p_0$, so the inward regime contains the nodes that have been pushed far from their positive. The mechanism is the evaluation point: processed last, the attractive block sees the distance after the repulsive excursion, where the pull is larger. The equal-weight threshold on $p_0$ is $1$ at $k=3$, $0.63$ at $k=10$ and $0.52$ at the $k=50$ of the experiments, tending to $1/2$.

\begin{figure}[t]
\centering
\includegraphics[width=0.76\columnwidth]{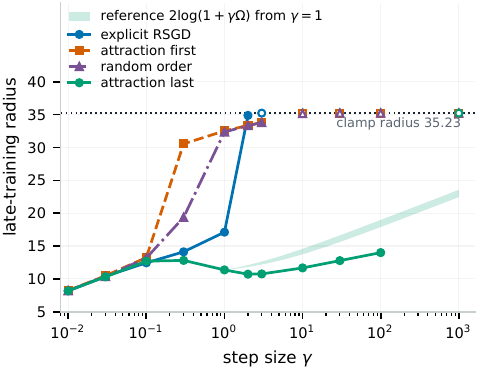}
\caption{Late-training radius on WordNet mammals against the step size, for explicit RSGD and the three term orders: mean over the last $50$ of $300$ epochs of the largest node radius, worst of five paired seeds (at $\gamma=2$ three explicit seeds reach the clamp only after epoch $245$); an open marker on the dotted line marks a step size at which every seed reaches the clamp. The band is a reference curve, not a certified bound: the growth $2\log(1+\gamma\Omega)$ of Theorem~\ref{thm:invariant}(c) for $\Omega\in[0.34,0.80]$, the range of the median $\Omega$ of far examples in training (Table~\ref{tab:seqdiag}), anchored at the measured radius at $\gamma=1$.}
\label{fig:ball}
\end{figure}

\begin{theorem}[Conditional invariant ball for finite step sizes, Appendix~\ref{app:invariant}]
\label{thm:invariant}
Let $\kappa=1$, fix $c>0$, and consider the attraction-last two-endpoint frozen-coupling scheme in the collinear model: fresh anchors in $B(o,R_0)$ on the radial ray through the node, between $o$ and the node. Let $D_0=d_0$ be the positive-pair distance at the start of the example, $s$ the total outward displacement of the node over the $k$ repulsive blocks, and $u_n$ the node after $n$ examples.
\emph{(a)} $s\le\min\{\gamma(1-p_0),\,S_\gamma\}$, and the inward displacement of the attractive block obeys $h_0\le\log\big(1+\gamma e^{S_\gamma}(1-p_0)/p_0\big)$.
\emph{(b)} if (D1) $D_0\ge S_\gamma+2c$ and (D2) $S_\gamma+c\le\gamma\Phi(p_0,S_\gamma+2c)$ hold, with $\Phi(p,y)=(1-p)e^{-y}/\{(1-p)e^{-y}+p\}$, then the example moves the node inward by at least $c$, pathwise; (D1) holds automatically when $\rho(u_{n-1})\ge R_0+S_\gamma+2c$.
\emph{(c)} if (D1) and (D2) hold at every example at which $\rho(u_{n-1})\ge R_0+S_\gamma+2c$, then $\rho(u_n)\le\max\{\rho(u_0),\,R_0+2S_\gamma+2c\}$ for every $n$, with $S_\gamma$ computed from the supremum of $\Omega$ over the examples, which is finite.
\emph{(d)} as $c\downarrow0$ condition (D2) reads $(1+p_0\gamma\Omega)\log(1+\gamma\Omega)\le\gamma(1-p_0)$, which holds on an interval $[\gamma_-,\gamma_+]$ whose endpoints are the roots of the corresponding equation, with $\gamma_+=\Omega^{-1}\exp\{(1-p_0)/(p_0\Omega)\}(1+o(1))$ as $p_0\to0$ with $\Omega$ bounded, and it fails for every $\gamma$ once $p_0$ is large enough.
\end{theorem}

\emph{Interpretation.} Part (a) allows a statement at large $\gamma$: the repulsive excursion grows only logarithmically because each block evaluates its force after the move. Part (b) is pathwise, which makes (c) an invariant ball and not a moment bound, conditional on (D1) and (D2) at every relevant step, which Section~\ref{sec:experiments} checks directly. Part (d) identifies where the sufficient condition stops applying: at the $k=50$ equal weights of the experiments, $\gamma_+$ is $758$ at $p_0=0.15$, $135$ at $p_0=0.20$ and $52$ at $p_0=0.24$, and $\gamma_->0$ because at small $\gamma$ the pull and the excursion agree to first order, so (D2), which compares upper bounds, cannot resolve the sign; that regime is where Proposition~\ref{prop:order} applies. The condition is sufficient and not necessary, and anchors off the ray are not covered (Appendix~\ref{app:invariant}).

\emph{Proof sketch.} Repulsive block $j$ solves $h=\gamma q_j(\widetilde D+2h)$ with $\widetilde D$ the pair distance immediately before the block, already increased by the preceding blocks. Because $q_j(D_j+t)\le\omega_je^{-t}$, the root obeys $h_je^{2h_j}\le\gamma\omega_je^{-s_{<j}}$ with $s_{<j}$ the displacement so far, hence $e^{s_{\le j}}-e^{s_{<j}}\le\gamma\omega_j$, which sums to $s\le\log(1+\gamma\Omega)$; bounding each root by $\gamma p_j$ instead gives the linear branch $\gamma(1-p_0)$. The attractive block then solves $h=\gamma\phi_0(D_0+s-2h)$, and its root is at least $s+c$ as soon as $s+c\le\gamma\phi_0(D_0-s-2c)$; since $\phi_0(D_0-y)=\Phi(p_0,y)$ with $\Phi$ decreasing in $y$ and $s\le S_\gamma$, this is (D2), which gives the drift in (b). The minimum in \eqref{eq:block-att-cap} is why (b) needs (D1): if the cap $\tfrac12\widetilde D$ is active, the endpoints meet at the midpoint and the inward move can be smaller than $c$.

\section{Experiments}
\label{sec:experiments}

Datasets: the WordNet mammal closure of \citet{nickel2017} ($1{,}182$ synsets, $6{,}542$ pairs), the WordNet noun closure ($82{,}115$ synsets), and the ca-GrQc ($5{,}242$ nodes) and ca-CondMat ($23{,}133$ nodes) collaboration networks, all public. Step sizes: an eleven-point grid $\{0.01,0.03,0.1,0.3,1,2,3,10,30,100,1000\}$ for the Riemannian fixed-step methods, $10^{-4}$ to $10^{-1}$ for the Adam-based rows, whose steps are in different units, and a schedule parameter for the learning-rate-free rows (Appendix~\ref{app:details}). Seeds: five paired seeds (identical examples, negatives and initializations across optimizers and step sizes) for the WordNet and graph sweeps and the drift diagnostic, three for the Euclidean check, twenty for the synthetic runs. Budgets: $300$ epochs on mammals and the graphs and $100$ on the nouns, with $k=50$ negatives on mammals and $10$ elsewhere; every ``peak'' is the best mean over the grid step sizes at which no seed fails, after that budget, selected on the evaluation data since no separate validation split was used. Compute: $145.5$ single-core CPU-hours, no GPU, plus $3.5$ for the direct tests (Appendix~\ref{app:details}). The block roots of the reported runs were computed by a Newton iteration whose safeguard can stop away from a steep root (in $3.4\cdot10^{-5}$ of the block solves at $\gamma=100$). Rerun with a convergent iteration at the eight order and step-size combinations where this can matter, every rerun keeps its failure count and the surviving ones change mean MAP by at most $0.004$ (Appendix~\ref{app:tests}).

We report three failure modes separately. \emph{Numerical failure} is a non-finite value or, in the Poincar\'e model, a node at the clamp radius $35.23$ of our implementation, after which its updates are numerically zero; the Lorentz model has no clamp and fails by non-finite values only. \emph{Boundary contact} is a maximal radius of at least $34$ (a prespecified threshold). \emph{Task failure} is a MAP below $0.15$, an operational cutoff fixed before the sweeps. A bounded run can fail this criterion (implicit weight decay at $\gamma=100$) and a run with failed seeds can keep a high mean MAP (our RADAM reimplementation at $3\cdot10^{-4}$, four of five seeds failed), so the tables of Appendix~\ref{app:tables} report failed seeds beside each value. Unless stated otherwise, a failed seed is a numerical failure. Attraction last does not reach boundary contact at any step size up to $100$; attraction first reaches a maximal radius of $33.96$ at $\gamma=3$ and passes the threshold from $\gamma=10$.

\textbf{Displacement and radius scaling.} The synthetic task satisfies the assumptions of Theorem~\ref{thm:tail}: twenty fixed anchors in the unit ball of $\Hyp^2$, a repulsive force with one of three tails, $4000$ steps with common random numbers, twenty seeds, and the largest radius over the run as the measured quantity (Figure~\ref{fig:frontier}, left). The explicit maximum reaches the clamp in every seed from $\gamma$ between $16$ and $32$, depending on the tail, while the implicit maximum stays below it in every seed up to $\gamma=10^3$ on the exponential tail, where the worst seed reaches $13.5$, up to $\gamma\approx500$ on the $p=2$ tail and up to $\gamma\approx32$ on the $p=1$ tail; over the passing points at $\gamma\ge10$ its median growth exponent in $\gamma$ is $0.36$ for $p=2$ and $0.53$ for $p=1$, below the $1/p$ of the sufficient radius, consistent with an upper bound (clipping: Appendix~\ref{app:details}). The sufficient radius itself is tested by evaluating the model's expected one-step drift on a grid of radii and angles in fifteen configurations (Appendix~\ref{app:tests}): the radius beyond which the drift is negative at every tested angle lies below $R^\ast$ throughout, the drift bound of the proof holds at every grid radius beyond $R^\ast$, and the computed radius grows by $0.44/\beta$ per unit of $\log\gamma$ against the $1/\beta$ of $R^\ast$.

\textbf{A decaying force on real data.} The margin loss $\tfrac12\dist^2(u,v)+\sum_j(\mu-\dist(u,w_j))_+^2$ with margin $\mu=2$ has a repulsive force that vanishes beyond the margin, so it satisfies Assumption~\ref{ass:tail} with $\tau=\mu$ and any tail. The run moves every node, outside the fixed-anchor setting of the theorem, and shows the same behaviour: on WordNet mammals the incremental implicit update peaks at $0.783$ against $0.788$ for explicit RSGD on the same loss and stays below radius $7.1$ (attraction first) and $4.8$ (attraction last) at every step size up to $10^3$, while explicit RSGD fails in every seed from $\gamma=0.3$ (Figure~\ref{fig:frontier}, Appendix~\ref{app:tables}). On this loss the order is not needed to stay below the clamp, though it still changes MAP at $\gamma=10^3$ ($0.237$ against $0.147$).

\begin{table}[t]
\caption{Principal methods on WordNet mammals after $300$ epochs ($50$ negatives, dimension $10$, five paired seeds); the remaining configurations are in Appendix~\ref{app:tables}. Peak: best mean reconstruction MAP over the step sizes at which no seed fails, with the standard deviation over seeds. Window: ratio of the largest to the smallest tested step size at which every seed survives with mean MAP above $0.15$; $\ge$ marks a window reaching the largest step size run. Grid mean: MAP averaged over the eleven step sizes, a failed seed counting as zero. Bold: best among the methods without radius control. Rows marked $\ast$ take Adam-normalized steps swept from $10^{-4}$ to $10^{-1}$, so their windows are in other units and they have no grid mean (n/a). n/r: not run.}
\label{tab:conv}
\centering
\scriptsize
\setlength{\tabcolsep}{2.4pt}
\begin{tabular}{@{}lcccl@{}}
\toprule
method & peak MAP & window & grid mean & radius control \\
\midrule
explicit RSGD & $0.947\pm0.004$ & 100 & $0.370$ & none \\
clipped (step length $1$) & $0.947\pm0.004$ & 100 & $0.362$ & none \\
burn-in explicit & $0.932\pm0.004$ & n/r & n/r & none \\
Lorentz model & $0.947\pm0.004$ & 10 & $0.268$ & none \\
Riem.\ Adam, geoopt$^\ast$ & $0.856\pm0.004$ & $\ge$1000 & n/a & cap $12.2$ \\
Eucl.\ param.\ + Adam$^\ast$ & $\mathbf{0.991}\pm0.000$ & 100 & n/a & none \\
\;\;+ rescaling$^\ast$ & $0.994\pm0.001$ & $\ge$1000 & n/a & cap $9.1$ \\
RSGD, rescaled after step & $0.627\pm0.027$ & 300 & $0.346$ & cap $9.1$ \\
NK17 projection & $0.947\pm0.004$ & $\ge10^5$ & $0.586$ & cap $12.2$ \\
implicit + WD, attr.\ last & $0.870\pm0.005$ & 1000 & $0.492$ & weight decay \\
implicit, attr.\ first & $0.968\pm0.002$ & 300 & $0.403$ & none \\
implicit, random order & $0.967\pm0.002$ & 300 & $0.408$ & none \\
implicit, attr.\ last & $0.967\pm0.002$ & $\mathbf{10^4}$ & $\mathbf{0.555}$ & none \\
\bottomrule
\end{tabular}
\end{table}

\textbf{Reconstruction MAP, peak and over the grid.} Table~\ref{tab:conv} compares the principal methods on WordNet mammals after $300$ epochs. The incremental implicit update has a peak reconstruction MAP of $0.967$ to $0.968$ across the three orders against $0.947\pm0.004$ for explicit RSGD. The paired difference at the shared best step size $0.03$ is $0.020$ ($0.015$ to $0.023$ over seeds) and persists across dimension ($0.020$, $0.018$, $0.014$ at $d\in\{5,20,50\}$, Appendix~\ref{app:tables}). The implicit step accounts for the peak, which the three orders share; the order accounts for the window, the ratio of the largest to the smallest tested step size at which every seed survives with mean MAP above $0.15$: $10^4$ for attraction last against $300$ for attraction first and random order and $100$ for explicit RSGD. Over the eleven step sizes with a failed seed counted as zero (grid mean), attraction last scores $0.555$ against $0.408$ for random order and $0.370$ for explicit RSGD, while projection scores $0.586$ with a wider window, so the advantage over projection is on held-out link prediction, not on reconstruction. Its peak is exceeded by the Euclidean parameterization with Adam ($0.991$, window $100$) and by the learning-rate-free composite of Appendix~\ref{app:tables} ($0.982$). At $\gamma=100$ attraction last has the highest MAP of the methods run, $0.347$ against $0.278$ for projection, and is the only surviving method without radius control.

\textbf{Failures of the fixed-step baselines.} Proposition~\ref{prop:flat} predicts no failure rate. Empirically, every fixed-step baseline without radius control reaches the failure criterion within two decades of its best step size: explicit RSGD at $\gamma=3$, with three of five seeds already failed at $2$, burn-in at $3$, clipping at $2$, the Lorentz model at $1$, with three of five seeds failed at $0.3$, and the Euclidean parameterization with Adam one grid step above its best step size. The geoopt Riemannian Adam survives its whole grid because its default projection caps the radius at $12.2$. The one-step statements of Theorem~\ref{thm:tail}(a),(c) and Proposition~\ref{prop:flat}(b),(c) hold on states taken from the training runs: at $\gamma=100$ one explicit step of the heaviest repulsive term reaches the clamp in $31\%$ of the examples of the $\gamma=1$ run, while the implicit example moves the node by at most $2.3$ (Appendix~\ref{app:tests}).

\textbf{Placement of the rescaling.} The Euclidean parameterization of \citet{mishne2023} with Adam reaches $0.991$ and fails one grid step above its best step size. The maximum-distance rescaling of \citet{bdeir2025}, applied to its free variable before the exponential map, caps the radius at $9.1$, prevents failure at every step size run and raises the peak to $0.994$, the highest in Table~\ref{tab:conv}. Applied to the point after each explicit step, the same rescaling contracts the embedding (MAP at most $0.627$) and from $\gamma=10$ loses the radius in double precision once a node passes radius $22$ (Appendix~\ref{app:details}).

\textbf{Term order.} Proposition~\ref{prop:order} predicts, in its collinear equal-weight model, that at $k=50$ the attraction-first scheme drifts outward at every weight and the attraction-last scheme drifts inward whenever $p_0<0.52$. Solving the block equations numerically reproduces the thresholds to $10^{-4}$ at $\gamma=10^{-3}$, and the sign pattern persists at finite $\gamma$: attraction first moves the node outward at every weight up to $\gamma=10^3$, and attraction last moves it inward below a threshold that falls to $0.37$, $0.25$ and $0.17$ at $\gamma=10$, $100$ and $10^3$ (Appendix~\ref{app:tests}). In training, outside the hypotheses of the proposition, the effect of the order is large: with attraction first and with random order every seed fails from $\gamma=10$, whereas with attraction last every seed survives every step size up to $100$ (Figure~\ref{fig:ball}) and fails at $1000$. The late-training worst-seed radius lies between $10.7$ and $14.0$ for $1\le\gamma\le100$, growing by $1.5$ per decade of $\gamma$ against $3.3$ to $3.9$ for the reference curve of Figure~\ref{fig:ball}, below what Theorem~\ref{thm:invariant}(c) allows. With attraction last, far examples (central node in the top decile of radius at the start of the example) have a mean radial change of $-0.29$ at $\gamma=10$ and $-0.64$ at $\gamma=100$, while the same examples processed with attraction first from the same start state would have $+1.07$ and $+2.24$. The inward move holds in every bin of $p_0$ below $0.7$, above the thresholds of the model, so in training the order acts over a wider range of weights than the model predicts. At $\gamma=10$, changing only the order from attraction first to attraction last raises MAP by $0.28$; adding weight decay to attraction first raises it by $0.47$ (Appendix~\ref{app:tables}), and projection of an explicit step scores $0.41$ above attraction first, but both impose a radius control.

\textbf{Order dependence in Euclidean space.} The collinear calculation behind Proposition~\ref{prop:order} does not use curvature, so it holds verbatim on a line in $\R^d$; negative curvature enters only in the far-field reduction of general anchors to collinear ones (Appendix~\ref{app:invariant}). We therefore test the ordering with general anchors in $\R^{10}$ as an empirical hypothesis, not a case of the proposition. Over $100$ epochs and three seeds, attraction last has the smallest maximal norm at every $\gamma\ge0.3$: at $\gamma=10$ it is $22.6$ with attraction last, $36.8$ with random order, $2440$ with explicit SGD and $5.4\cdot10^5$ with attraction first, and at $\gamma=100$ only attraction last stays below $10^2$, at $36.5$.

\textbf{The drift during training.} Theorem~\ref{thm:invariant}(a) bounds the repulsive excursion by $\log(1+\gamma\Omega)$ and (b) gives an inward move of at least $c$ under (D1) and (D2). We record every example of the second half of the attraction-last runs ($4.9\cdot10^6$ per step size over five seeds) and measure both (Appendix~\ref{app:tests}). The excursion bound, proved for collinear anchors, holds for $99.98\%$, $99.92\%$ and $99.96\%$ of the examples at $\gamma=1$, $10$ and $100$. Among far examples, (D1) and (D2) with $c=0.1$ hold for $0.03\%$, $17\%$ and $20\%$; the anchors of training are not collinear, so this is an empirical check and not an application of the theorem, and every such example moves inward by at least $c$, while the remaining far examples have a negative mean radial change as well ($-0.13$ and $-0.29$ at $\gamma=10$ and $100$). In its own collinear model the certificate is conservative in $\gamma$: the range of inward drift ends at $\gamma\approx3.1\cdot10^3$, $3.6\cdot10^2$ and $1.2\cdot10^2$ for $p_0=0.15$, $0.20$ and $0.24$ against the certified $758$, $135$ and $52$, a factor of $2.3$ to $4.1$, and replacing $S_\gamma$ by the exact excursion closes the gap. The far examples of training have a median $p_0$ of $0.51$ and $0.54$ at $\gamma=10$ and $100$, where the certified interval is empty and the model drifts outward, and they still move inward, so most of the gap between $\gamma_+$ and the observed range of inward drift is not explained by the model. Per epoch, a node in the top decile of radius moves inward by $0.93$ and $2.34$ at $\gamma=10$ and $100$ as the central node of its examples and outward by $0.70$ and $1.81$ as a negative of other examples, which the one-node theory does not describe. At $\gamma=10^3$ far examples still move inward on average before boundary contact (epochs $2$ to $15$), so the failure there is not a reversal of this drift.

\begin{table}[t]
\caption{Held-out link-prediction MAP at selected step sizes, mean over five seeds with $10$ negatives, for explicit RSGD, the same update in the Lorentz model, the retraction-plus-projection step of \citet{nickel2017} (NK17), and the incremental implicit update with attraction last. Best per dataset in bold. A dagger marks a step size at which every seed fails, with the MAP of the failed runs where it was recorded. Seed standard deviations are below $0.01$ except on the nouns at $\gamma\ge0.1$ (up to $0.019$); protocol and remaining rows in Table~\ref{tab:lpfull}.}
\label{tab:lp}
\centering
\scriptsize
\setlength{\tabcolsep}{3pt}
\begin{tabular}{llcccccc}
\toprule
dataset & method & $0.03$ & $0.1$ & $0.3$ & $1$ & $3$ & $10$ \\
\midrule
WordNet & explicit & $0.220$ & $0.150$ & $0.090$ & $0.142$ & $0.101$ & $0.002^{\dagger}$ \\
nouns & Lorentz & $0.220$ & $0.150$ & $0.090$ & $0.142$ & $\dagger$ & $\dagger$ \\
 & projection & $0.220$ & $0.153$ & $0.175$ & $\mathbf{0.310}$ & $0.236$ & $0.107$ \\
 & implicit & $0.250$ & $0.260$ & $0.104$ & $0.044$ & $0.027$ & $0.022$ \\
\addlinespace[1.5pt]
ca-GrQc & explicit & $0.463$ & $0.448$ & $0.375$ & $0.247$ & $0.134$ & $0.006^{\dagger}$ \\
 & Lorentz & $0.463$ & $0.448$ & $0.375$ & $0.247$ & $0.136$ & $\dagger$ \\
 & projection & $0.463$ & $0.449$ & $0.377$ & $0.188$ & $0.007$ & $0.006$ \\
 & implicit & $0.463$ & $\mathbf{0.465}$ & $0.425$ & $0.382$ & $0.372$ & $0.355$ \\
\addlinespace[1.5pt]
ca-CondMat & explicit & $0.360$ & $0.323$ & $0.239$ & $0.097$ & $0.009$ & $0.001^{\dagger}$ \\
 & Lorentz & $0.360$ & $0.323$ & $0.239$ & $0.097$ & $0.010$ & $\dagger$ \\
 & projection & $0.360$ & $0.319$ & $0.238$ & $0.042$ & $0.003$ & $0.002$ \\
 & implicit & $\mathbf{0.368}$ & $0.347$ & $0.312$ & $0.316$ & $0.292$ & $0.229$ \\
\bottomrule
\end{tabular}
\end{table}

\textbf{Held-out link prediction.} On the two collaboration graphs the incremental implicit update has a peak comparable to explicit RSGD (GrQc $0.465$ against $0.463$, CondMat $0.368$ against $0.360$) and retains a far higher MAP at larger step sizes (Table~\ref{tab:lp}): at $\gamma=10$ it scores $0.355$ and $0.229$ where projection scores $0.006$ and $0.002$ and every seed of explicit RSGD and the Lorentz model fails. On the noun hierarchy, $70$ times larger, the incremental implicit update has a lower held-out MAP than projection from $\gamma=0.3$ and than explicit RSGD at $\gamma=1$ and $3$: its best is $0.260$ at $\gamma=0.1$ against $0.220$ at $\gamma=0.03$ for explicit RSGD, and at $\gamma=1$ it scores $0.044$ against $0.142$ for explicit RSGD and $0.310$ for projection. It reaches the lowest training loss of the four methods at every step size ($0.167$ at $\gamma=1$ against $0.171$ and $0.252$), consistent with a generalization gap that the hard cap reduces; the experiment does not isolate the cause. The learning-rate-free RDoG rule reaches $0.53$ to $0.56$ on the nouns with two seeds and $40$ epochs, above every fixed-step method at its $100$-epoch budget (Appendix~\ref{app:tables}).

\textbf{Settings with lower performance.} The rescaled Euclidean parameterization has the highest peak and no failure at any step size run, so it is the strongest choice when a step size and a cap radius can be tuned; projection has a higher MAP than attraction last on mammals at every step size from $\gamma=1$ except $\gamma=100$ and on the nouns from $\gamma=0.3$, and implicit weight decay on mammals from $\gamma=0.3$ to $3$. At $k=10$ negatives the peak gain disappears (implicit and explicit peaks within $0.004$) while the window gain remains (from $100$ to at least $1000$, with maximal radius at most $11.7$), and at $\gamma=10$ the far examples, with median $p_0$ $0.92$ above the model's thresholds of $0.51$ at that step size and $0.63$ at small $\gamma$, still move inward in every bin of $p_0$ and outward with attraction first (Appendix~\ref{app:tables}).

\section{Conclusion}
\label{sec:conclusion}

For one point against fixed anchors, we gave sufficient conditions on the tail of the repulsive force: with a decaying tail, the implicit update drifts inward in expectation beyond a radius logarithmic or polynomial in the step size, while the explicit excursion admits no bound uniform in the step size. We showed that the softmax ranking loss lacks this property, and that the order of the incremental implicit update can provide an inward drift: with attraction last, the exact block equations give a conditional invariant ball for one node with collinear anchors, for step sizes in an explicit interval. On WordNet mammals this order raises the first tested step size at which every seed fails from $10$ to $1000$ at the same loss and cost, and on two collaboration graphs it keeps link-prediction MAP at step sizes where every seed of explicit RSGD fails and projection falls below $0.01$.

\textbf{Limitations and future work.} The theory follows one node with the rest of the embedding fixed, and the invariant ball assumes collinear anchors and a condition checked at each example; in training, the pushes a node receives as a negative of other examples offset most of its inward drift, so a statement for the whole embedding is the main open problem. The order does not give the highest accuracy, and the reported peaks are selected on the evaluation data (Section~\ref{sec:experiments}). Future work includes explaining the accuracy ranking of the methods and the drop of projection on link prediction, the generalization gap on the nouns, a proof of the order effect for general anchor configurations, in hyperbolic and in Euclidean space, and the combination with learning-rate-free step sizes.


\bibliographystyle{abbrvnat}
\bibliography{references}

\onecolumn
\raggedbottom

\clearpage
\appendix
\section*{Supplementary Material}
\addcontentsline{toc}{section}{Supplementary Material}
\vspace{0.5\baselineskip}
This supplement carries the full statements and proofs of the four principal results and of Lemma~\ref{lem:reduction}, the direct
tests of each statement in the setting it assumes (Appendix~\ref{app:tests}), the experimental protocol, the full result tables and the
full AI use statement; the reproducibility checklist precedes it.
It is set in one column and is not counted against the page limit of the main text.
\medskip

\section{Well-posedness}
\label{app:wellposed}

\begin{lemma}[Existence and uniqueness of the prox]
\label{lem:wellposed}
Let $\gamma>0$. \emph{(a)} If $\M$ is a Hadamard space and $\ell(\cdot;\xi)$ is lower semicontinuous, bounded below and geodesically convex, then \eqref{eq:implicit} has a unique minimizer. \emph{(b)} If $\M$ is a finite-dimensional Hadamard manifold and $\ell(\cdot;\xi)$ is merely lower semicontinuous and bounded below, minimizers exist but need not be unique. \emph{(c)} On $S^\kappa$, (a) holds for the problem restricted to a closed ball of radius $<\pi/(4\sqrt\kappa)$ containing $\theta^-$, provided $\ell(\cdot;\xi)$ is geodesically convex on that ball.
\end{lemma}

\begin{proof}
(a) On a Hadamard space the squared distance to a fixed point is $2$-strongly convex along geodesics: for the geodesic $t\mapsto y_t$ from $y_0$ to $y_1$,
\begin{equation}
\dist^2(y_t,z)\;\le\;(1-t)\dist^2(y_0,z)+t\,\dist^2(y_1,z)-t(1-t)\dist^2(y_0,y_1)
\label{eq:npc}
\end{equation}
for all $z$ \citep{sturm2003}. Geodesic convexity of $\ell$ and \eqref{eq:npc} with $t=\tfrac12$ give, for $\Psi(\theta):=\ell(\theta;\xi)+\dist^2(\theta,\theta^-)/2\gamma$ and $w$ the midpoint of $u,v$,
$\Psi(w)\le\tfrac12\Psi(u)+\tfrac12\Psi(v)-\tfrac{1}{8\gamma}\dist^2(u,v)$.
Let $m=\inf\Psi>-\infty$. If $\Psi(u),\Psi(v)\le m+\varepsilon$ then $m\le\Psi(w)$ gives $\dist^2(u,v)\le8\gamma\varepsilon$: minimizing sequences are Cauchy, and by completeness and lower semicontinuity the limit is a minimizer; the same inequality with $\varepsilon=0$ gives uniqueness.
(b) $\Psi\ge\inf\ell+\dist^2(\cdot,\theta^-)/2\gamma$ is lower semicontinuous and coercive, and a finite-dimensional complete Riemannian manifold is proper (Hopf--Rinow), so $\Psi$ attains its minimum. Uniqueness can fail without convexity: on $\R$ with $\ell(\theta)=-\min(|\theta|,1)$, $\theta^-=0$ and large $\gamma$, the two points $\pm1$ are both minimizers.
(c) On $S^\kappa$ restrict to the closed ball $B(o,r)$ with $r<\pi/(4\sqrt\kappa)$. The ball is geodesically convex, any two of its points are joined by a unique minimal geodesic of length $<\pi/(2\sqrt\kappa)$, and along such geodesics the Hessian of $\tfrac12\dist^2(\cdot,z)$, $z\in B(o,r)$, has eigenvalues $1$ (radially) and $\sqrt\kappa\,\delta\cot(\sqrt\kappa\,\delta)>0$ (tangentially); hence $\dist^2(\cdot,\theta^-)$ is strongly convex on $B(o,r)$ and, with $\ell$ geodesically convex there, the argument of (a) applies to the constrained problem.
\end{proof}

\section{Geodesic reduction (Lemma~\ref{lem:reduction}): full statement and proof}
\label{app:reduction}

The lemma below is the complete form of Lemma~\ref{lem:reduction}; it treats subdifferentials, the collision case, and the two-endpoint block prox.

\begin{lemma}[Geodesic reduction]
\label{lem:geodesic-reduction-corrected}
Let $(\mathcal M,g)$ be a Hadamard manifold; that is, a complete,
simply connected Riemannian manifold with nonpositive sectional
curvature. Let $\gamma>0$, and let
\[
f:[0,\infty)\longrightarrow\mathbb R
\]
be lower semicontinuous and convex.
Extend $f$ to
$\widetilde f:\mathbb R\to(-\infty,+\infty]$ by
\[
\widetilde f(u):=
\begin{cases}
f(u), & u\geq0,\\
+\infty, & u<0.
\end{cases}
\]
For $u\geq0$, write
\[
\partial f(u):=\partial\widetilde f(u),
\]
and let
\[
f'_+(u):=
\lim_{h\downarrow0}\frac{f(u+h)-f(u)}{h}
\]
denote the right derivative, interpreted in the extended-real
sense when necessary. Also write
\[
(z)_+:=\max\{z,0\}.
\]
Let $\theta^-,x\in\mathcal M$ be distinct, and put
\[
D_-:=d(\theta^-,x)>0,
\qquad
\ell(y):=f(d(y,x)).
\]
Let $c_0:\mathbb R\to\mathcal M$ be the unique complete unit-speed
geodesic satisfying
\[
c_0(0)=x,
\qquad
c_0(D_-)=\theta^-.
\]
Let $\delta_\gamma$ denote the unique minimizer over
$[0,\infty)$ of
\[
\Psi_\gamma(\delta)
:=
f(\delta)+\frac{(\delta-D_-)^2}{2\gamma}.
\]
Then
\[
\argmin_{y\in\mathcal M}
\left\{
f(d(y,x))+\frac{d^2(y,\theta^-)}{2\gamma}
\right\}
=
\{c_0(\delta_\gamma)\}.
\]
In particular, the proximal point is uniquely defined by
\[
\operatorname{prox}_{\gamma\ell}(\theta^-)
:=c_0(\delta_\gamma).
\]

\begin{enumerate}

\item[(a)]
Suppose that $f$ is nondecreasing. Then
$\delta_\gamma\leq D_-$. Writing
\[
t_\gamma:=D_--\delta_\gamma\in[0,D_-],
\]
the proximal point moves from $\theta^-$ toward $x$ by distance
$t_\gamma$. Moreover,
\[
t_\gamma=D_-
\quad\Longleftrightarrow\quad
\frac{D_-}{\gamma}\leq f'_+(0).
\]
If
\[
\frac{D_-}{\gamma}>f'_+(0),
\]
then $t_\gamma$ is the unique element of $[0,D_-)$ satisfying
\[
\frac{t_\gamma}{\gamma}
\in\partial f(D_--t_\gamma).
\]
The solution in this noncollision case may equal $t_\gamma=0$.

\item[(b)]
Suppose that $f$ is nonincreasing. Then
$\delta_\gamma\geq D_-$. Writing
\[
s_\gamma:=\delta_\gamma-D_-\geq0,
\]
the proximal point lies at or beyond $\theta^-$ on the geodesic
extension away from $x$. The number $s_\gamma$ is the unique
element of $[0,\infty)$ satisfying
\[
\frac{s_\gamma}{\gamma}
\in-\partial f(D_-+s_\gamma).
\]
Furthermore,
\[
0\leq s_\gamma\leq-\gamma f'_+(D_-).
\]
If $f$ is differentiable at $D_-$, this becomes
\[
s_\gamma\leq\gamma\lvert f'(D_-)\rvert.
\]

\item[(c)]
For the squared-distance loss,
\[
f(u)=\frac12u^2,
\]
one has
\[
\delta_\gamma=\frac{D_-}{1+\gamma},
\qquad
t_\gamma=\frac{\gamma D_-}{1+\gamma}.
\]
For the distance loss,
\[
f(u)=u,
\]
one has
\[
\delta_\gamma=(D_--\gamma)_+,
\qquad
t_\gamma=\min\{\gamma,D_-\}.
\]
If $\mu>0$ and
\[
f(u)=(\mu-u)_+^2,
\]
then
\[
s_\gamma
=
\frac{2\gamma}{1+2\gamma}(\mu-D_-)_+.
\]
The post-update distance is
\[
D_-+s_\gamma
=
\begin{cases}
\displaystyle
\frac{D_-+2\gamma \mu}{1+2\gamma}<\mu,
& D_-<\mu,\\[1.2ex]
D_-, & D_-\geq \mu.
\end{cases}
\]
Thus the proximal update is the identity whenever $D_-\geq \mu$.

\item[(d)]
Let $\bar\theta_1,\bar\theta_2\in\mathcal M$ be distinct, and put
\[
D_{12}:=d(\bar\theta_1,\bar\theta_2)>0.
\]
Let $c_{12}:\mathbb R\to\mathcal M$ be the unique complete
unit-speed geodesic satisfying
\[
c_{12}(0)=\bar\theta_1,
\qquad
c_{12}(D_{12})=\bar\theta_2.
\]
Let $r_\gamma$ denote the unique minimizer over $[0,\infty)$ of
\[
\psi_\gamma(r)
:=
f(r)+\frac{(r-D_{12})^2}{4\gamma}.
\]
Then
\[
\begin{split}
&\argmin_{(y_1,y_2)\in\mathcal M^2}
\left\{
f(d(y_1,y_2))
+\frac{
d^2(y_1,\bar\theta_1)+d^2(y_2,\bar\theta_2)}
{2\gamma}
\right\} \\
&\qquad=
\left\{
\left(
c_{12}\!\left(\frac{D_{12}-r_\gamma}{2}\right),
c_{12}\!\left(\frac{D_{12}+r_\gamma}{2}\right)
\right)
\right\}.
\end{split}
\]
Thus the joint proximal point is unique. Moreover,
\[
r_\gamma=0
\quad\Longleftrightarrow\quad
\frac{D_{12}}{2\gamma}\leq f'_+(0),
\]
and, whenever $r_\gamma>0$,
\[
\frac{D_{12}-r_\gamma}{2\gamma}
\in\partial f(r_\gamma).
\]
If $f$ is nondecreasing, then $r_\gamma\leq D_{12}$. Setting
\[
T_\gamma:=D_{12}-r_\gamma\in[0,D_{12}],
\]
both endpoints move toward one another by $T_\gamma/2$. They
collide at their midpoint precisely when
\[
T_\gamma=D_{12}
\quad\Longleftrightarrow\quad
\frac{D_{12}}{2\gamma}\leq f'_+(0).
\]
Otherwise, $T_\gamma$ is the unique element of $[0,D_{12})$
satisfying
\[
\frac{T_\gamma}{2\gamma}
\in\partial f(D_{12}-T_\gamma).
\]
If $f$ is nonincreasing, then $r_\gamma\geq D_{12}$. Setting
\[
\Sigma_\gamma:=r_\gamma-D_{12}\geq0,
\]
each endpoint moves outward by $\Sigma_\gamma/2$, and $\Sigma_\gamma$ is
the unique solution of
\[
\frac{\Sigma_\gamma}{2\gamma}
\in-\partial f(D_{12}+\Sigma_\gamma).
\]
Furthermore,
\[
0\leq \Sigma_\gamma\leq-2\gamma f'_+(D_{12}).
\]
In particular, if $f(u)=u^2/2$, then
\[
T_\gamma
=
\frac{2\gamma D_{12}}{1+2\gamma}.
\]
If $f(u)=(\mu-u)_+^2$, then
\[
\Sigma_\gamma
=
\frac{4\gamma}{1+4\gamma}(\mu-D_{12})_+.
\]
For the latter loss,
\[
D_{12}+\Sigma_\gamma
=
\begin{cases}
\displaystyle
\frac{D_{12}+4\gamma \mu}{1+4\gamma}<\mu,
&D_{12}<\mu,\\[1.2ex]
D_{12},&D_{12}\geq \mu.
\end{cases}
\]
Thus the pair update is the identity when $D_{12}\geq \mu$.

\end{enumerate}

\end{lemma}

\begin{proof}
We first prove the one-endpoint reduction. For arbitrary
$y\in\mathcal M$, set
\[
\delta:=d(y,x).
\]
The reverse triangle inequality gives
\[
d(y,\theta^-)
\geq
\bigl|d(y,x)-d(\theta^-,x)\bigr|
=
|\delta-D_-|.
\]
Because every segment of a geodesic line in a Hadamard manifold
is globally minimizing,
\[
d(c_0(\delta),x)=\delta,
\qquad
d(c_0(\delta),\theta^-)=|\delta-D_-|.
\]
Consequently,
\[
\begin{split}
f(d(y,x))+\frac{d^2(y,\theta^-)}{2\gamma}
&\geq
f(\delta)+\frac{(\delta-D_-)^2}{2\gamma}\\
&=
f(d(c_0(\delta),x))
+\frac{d^2(c_0(\delta),\theta^-)}{2\gamma}.
\end{split}
\]
Thus the manifold problem and the scalar problem have the same
minimum value.
The function $\Psi_\gamma$ is lower semicontinuous and
$1/\gamma$-strongly convex on $[0,\infty)$. It is also coercive.
Indeed, $D_->0$ lies in the interior of
$\operatorname{dom}\widetilde f=[0,\infty)$, so
$\partial f(D_-)\neq\varnothing$. Choose
$a_0\in\partial f(D_-)$. The subgradient inequality gives
\[
\begin{split}
\Psi_\gamma(\delta)
&\geq
f(D_-)+a_0(\delta-D_-)
+\frac{(\delta-D_-)^2}{2\gamma}\\
&\longrightarrow+\infty
\qquad(\delta\to\infty).
\end{split}
\]
Hence $\Psi_\gamma$ has a unique minimizer $\delta_\gamma$.
Let $y$ be any minimizer of the manifold problem. The preceding
lower bounds and uniqueness of $\delta_\gamma$ imply
\[
d(y,x)=\delta_\gamma,
\qquad
d(y,\theta^-)=|\delta_\gamma-D_-|.
\]
If $\delta_\gamma<D_-$, then
\[
d(x,y)+d(y,\theta^-)=d(x,\theta^-),
\]
so $y$ lies on the unique minimizing segment from $x$ to
$\theta^-$, at distance $\delta_\gamma$ from $x$. Thus
$y=c_0(\delta_\gamma)$. If $\delta_\gamma>D_-$, then
\[
d(x,\theta^-)+d(\theta^-,y)=d(x,y),
\]
so $\theta^-$ lies on the unique minimizing segment from $x$ to
$y$, again implying $y=c_0(\delta_\gamma)$. If
$\delta_\gamma=D_-$, then equality gives
$d(y,\theta^-)=0$, and hence
\[
y=\theta^-=c_0(D_-).
\]
This proves the exact reduction and uniqueness.
Suppose that $f$ is nondecreasing. If $\delta>D_-$, then
\[
\begin{split}
\Psi_\gamma(\delta)-\Psi_\gamma(D_-)
&=
f(\delta)-f(D_-)
+\frac{(\delta-D_-)^2}{2\gamma}\\
&>0.
\end{split}
\]
Therefore $\delta_\gamma\leq D_-$. Moreover,
\[
\Psi'_{\gamma,+}(0)
=
f'_+(0)-\frac{D_-}{\gamma}.
\]
For a convex function on $[0,\infty)$, zero is a minimizer if and
only if its right derivative at zero is nonnegative. Since
$\Psi_\gamma$ is strictly convex,
\[
\delta_\gamma=0
\quad\Longleftrightarrow\quad
\frac{D_-}{\gamma}\leq f'_+(0).
\]
This is equivalent to $t_\gamma=D_-$.
If the preceding condition fails, then $\delta_\gamma>0$, so the
normal-cone term vanishes. The convex Fermat rule gives
\[
0
\in
\partial f(\delta_\gamma)
+\frac{\delta_\gamma-D_-}{\gamma}.
\]
Substituting
$\delta_\gamma=D_--t_\gamma$ yields
\[
\frac{t_\gamma}{\gamma}
\in\partial f(D_--t_\gamma).
\]
Uniqueness follows from the strict convexity of $\Psi_\gamma$. This
proves part~\textup{(a)}.
Suppose instead that $f$ is nonincreasing. If $\delta<D_-$, then
\[
\begin{split}
\Psi_\gamma(\delta)-\Psi_\gamma(D_-)
&=
f(\delta)-f(D_-)
+\frac{(\delta-D_-)^2}{2\gamma}\\
&>0.
\end{split}
\]
Hence $\delta_\gamma\geq D_-$. Writing
$\delta_\gamma=D_-+s_\gamma$, the convex Fermat rule gives
\[
0
\in
\partial f(D_-+s_\gamma)+\frac{s_\gamma}{\gamma},
\]
or equivalently
\[
\frac{s_\gamma}{\gamma}
\in-\partial f(D_-+s_\gamma).
\]
If $s_\gamma>0$, choose
\[
p_\gamma:=-\frac{s_\gamma}{\gamma}
\in\partial f(D_-+s_\gamma).
\]
Since $f'_+(D_-)\in\partial f(D_-)$ and the subdifferential of a
one-dimensional convex function is monotone,
\[
p_\gamma\geq f'_+(D_-).
\]
It follows that
\[
s_\gamma=-\gamma p_\gamma
\leq-\gamma f'_+(D_-).
\]
If $s_\gamma=0$, the same inequality follows from
$f'_+(D_-)\leq0$. This proves part~\textup{(b)}.
For $f(\delta)=\delta^2/2$, scalar optimality gives
\[
\delta+\frac{\delta-D_-}{\gamma}=0,
\]
and therefore
\[
\delta_\gamma=\frac{D_-}{1+\gamma},
\qquad
t_\gamma=\frac{\gamma D_-}{1+\gamma}.
\]
For $f(\delta)=\delta$, the unconstrained stationary point is
$D_--\gamma$. Enforcing $\delta\geq0$ gives
\[
\delta_\gamma=(D_--\gamma)_+,
\qquad
t_\gamma=\min\{\gamma,D_-\}.
\]
Now let $f(\delta)=(\mu-\delta)_+^2$. If $D_-<\mu$, write
$\delta=D_-+s$. In the region $\delta<\mu$, the scalar optimality
equation is
\[
-2(\mu-D_--s)+\frac{s}{\gamma}=0.
\]
Hence
\[
s
=
\frac{2\gamma(\mu-D_-)}{1+2\gamma}
<\mu-D_-.
\]
The computed solution therefore belongs to the region in which
the equation was derived, and
\[
D_-+s
=
\frac{D_-+2\gamma \mu}{1+2\gamma}<\mu.
\]
If $D_-\geq \mu$, the objective is nonnegative and equals zero at
$\delta=D_-$. Strict convexity therefore makes
$\delta_\gamma=D_-$ the unique minimizer. This proves
part~\textup{(c)}.
We now prove the two-endpoint reduction. For arbitrary
$(y_1,y_2)\in\mathcal M^2$, set
\[
\begin{aligned}
A&:=d(y_1,\bar\theta_1),&
B&:=d(y_2,\bar\theta_2),&
R&:=d(y_1,y_2).
\end{aligned}
\]
The triangle inequality applied in both directions gives
\[
R\leq A+D_{12}+B,
\qquad
D_{12}\leq A+R+B,
\]
and therefore
\[
|R-D_{12}|\leq A+B.
\]
Together with $(A-B)^2\geq0$, this yields
\[
\begin{split}
\frac{A^2+B^2}{2\gamma}
&\geq
\frac{(A+B)^2}{4\gamma}\\
&\geq
\frac{(R-D_{12})^2}{4\gamma}.
\end{split}
\]
Consequently,
\[
\begin{split}
&f(d(y_1,y_2))
+\frac{
d^2(y_1,\bar\theta_1)+d^2(y_2,\bar\theta_2)}
{2\gamma}\\
&\qquad\geq
f(R)+\frac{(R-D_{12})^2}{4\gamma}
=
\psi_\gamma(R).
\end{split}
\]
Conversely, for every $R\geq0$, define
\[
z_1(R):=
c_{12}\!\left(\frac{D_{12}-R}{2}\right),
\qquad
z_2(R):=
c_{12}\!\left(\frac{D_{12}+R}{2}\right).
\]
Since $c_{12}$ is globally minimizing,
\[
d(z_1(R),z_2(R))=R
\]
and
\[
d(z_1(R),\bar\theta_1)
=
d(z_2(R),\bar\theta_2)
=
\frac{|R-D_{12}|}{2}.
\]
Thus the preceding lower bound is attained for every $R\geq0$,
and the pair problem reduces exactly to minimizing $\psi_\gamma$.
The function $\psi_\gamma$ is lower semicontinuous, strictly convex,
and coercive. Indeed, since $D_{12}>0$, choose
$a_0\in\partial f(D_{12})$. Then
\[
\psi_\gamma(R)
\geq
f(D_{12})+a_0(R-D_{12})
+\frac{(R-D_{12})^2}{4\gamma}
\longrightarrow+\infty
\qquad(R\to\infty).
\]
Hence $\psi_\gamma$ has a unique minimizer $r_\gamma$.
Let $(y_1,y_2)$ be any joint minimizer. Then
\[
\psi_\gamma(r_\gamma)
\leq
\psi_\gamma(R)
\leq
f(R)+\frac{A^2+B^2}{2\gamma}
=
\psi_\gamma(r_\gamma).
\]
Every inequality is therefore an equality. Strict convexity gives
\[
R=r_\gamma,
\]
while equality in the two metric inequalities gives
\[
A=B=\frac{|R-D_{12}|}{2}.
\]
If $0\leq R<D_{12}$, then
\[
D_{12}=A+R+B.
\]
Hence the concatenated path
\[
\bar\theta_1\longrightarrow y_1
\longrightarrow y_2\longrightarrow\bar\theta_2
\]
has length $D_{12}$ and is a minimizing curve from
$\bar\theta_1$ to $\bar\theta_2$. Uniqueness of the minimizing
geodesic implies
\[
y_1=c_{12}\!\left(\frac{D_{12}-R}{2}\right),
\qquad
y_2=c_{12}\!\left(\frac{D_{12}+R}{2}\right).
\]
If $R>D_{12}$, then
\[
R=A+D_{12}+B.
\]
The concatenated path
\[
y_1\longrightarrow\bar\theta_1
\longrightarrow\bar\theta_2\longrightarrow y_2
\]
is a minimizing curve from $y_1$ to $y_2$. Uniqueness of
geodesics gives the same two formulas. Finally, if
$R=D_{12}$, then $A=B=0$, so
\[
(y_1,y_2)=(\bar\theta_1,\bar\theta_2).
\]
This proves uniqueness of the displayed joint proximal point.
Scalar convex optimality gives
\[
0
\in
\partial f(r_\gamma)
+\frac{r_\gamma-D_{12}}{2\gamma}.
\]
At the boundary,
\[
\psi'_{\gamma,+}(0)
=
f'_+(0)-\frac{D_{12}}{2\gamma}.
\]
Since $\psi_\gamma$ is strictly convex,
\[
r_\gamma=0
\quad\Longleftrightarrow\quad
\frac{D_{12}}{2\gamma}\leq f'_+(0).
\]
When $r_\gamma>0$, the normal-cone term vanishes and
\[
\frac{D_{12}-r_\gamma}{2\gamma}
\in\partial f(r_\gamma).
\]
If $f$ is nondecreasing, then
$\psi_\gamma(R)>\psi_\gamma(D_{12})$ for every $R>D_{12}$, so
$r_\gamma\leq D_{12}$. Substitution of
$T_\gamma=D_{12}-r_\gamma$ gives the attractive conclusions.
If $f$ is nonincreasing, then
$\psi_\gamma(R)>\psi_\gamma(D_{12})$ for every $R<D_{12}$, so
$r_\gamma\geq D_{12}$. Substitution of
$r_\gamma=D_{12}+\Sigma_\gamma$ gives
\[
\frac{\Sigma_\gamma}{2\gamma}
\in-\partial f(D_{12}+\Sigma_\gamma).
\]
If $\Sigma_\gamma>0$, choose
\[
p_\gamma:=-\frac{\Sigma_\gamma}{2\gamma}
\in\partial f(D_{12}+\Sigma_\gamma).
\]
Monotonicity of the subdifferential gives
\[
p_\gamma\geq f'_+(D_{12}),
\]
and therefore
\[
\Sigma_\gamma=-2\gamma p_\gamma
\leq-2\gamma f'_+(D_{12}).
\]
For $\Sigma_\gamma=0$, the same bound follows from
$f'_+(D_{12})\leq0$.
For $f(u)=u^2/2$, the attractive equation becomes
\[
\frac{T_\gamma}{2\gamma}
=
D_{12}-T_\gamma,
\]
which yields
\[
T_\gamma
=
\frac{2\gamma D_{12}}{1+2\gamma}.
\]
For $f(u)=(\mu-u)_+^2$ and $D_{12}<\mu$, the repulsive equation is
\[
\frac{\Sigma_\gamma}{2\gamma}
=
2(\mu-D_{12}-\Sigma_\gamma),
\]
which yields
\[
\Sigma_\gamma
=
\frac{4\gamma(\mu-D_{12})}{1+4\gamma}
<\mu-D_{12}.
\]
If $D_{12}\geq \mu$, then the pair loss is inactive and
$\Sigma_\gamma=0$. This completes the proof.

\end{proof}

\section{Force-tail stability: full statement and proof}
\label{app:stability}

The statement below is the full form of Theorem~\ref{thm:tail}(b) of the main text, together with two
auxiliary parts that the main text does not state. The parts of the appendix theorem are: (a) attractive hull
invariance, which is the tool used in the proof of (b); (b) the sufficient implicit balance radius, which is
main-text Theorem~\ref{thm:tail}(b); and (c) one-sub-update excursions at the tail boundary, which are sharp for a single sub-update and give no lower bound on a stationary radius. Main-text parts (a) and (c), which concern
the explicit update, are proved in Appendix~\ref{app:instability}.

\paragraph{Overview of the argument.} Main-text part (a) of Theorem~\ref{thm:tail} follows from the geodesic reduction: an explicit repulsive step moves along the geodesic away from the anchor by exactly $\gamma$ times the force at the pre-update distance. Part (b) is where the update matters. The implicit displacement is the fixed point of a decreasing map, so monotonicity of $q$ makes it unique and bounds it by $\gamma G_rq(\delta)$, which is the damping. Comparing that bound against the attractive pull, which is at least $c_a$ with probability at least $p_a$ on $\rho\ge R_0+1$, gives a radius beyond which the conditional drift is negative, and substituting each tail gives the two expressions of the main text. Main-text part (c) is a one-step statement: a single repulsive term whose force at the current distance is at least $F_0$ moves the point away from its anchor by at least $\gamma F_0$, and Appendix~\ref{app:instability} gives the radius bound.

The results of this section are stated for a single moving point processed against \emph{fixed} anchors, which is the setting of Assumption~\ref{ass:tail}. When both endpoints of a pair term move, as in the two-endpoint blocks run in \S\ref{sec:experiments}, the configuration-level analogue is open. The generalized inverse $q^{\leftarrow}$ is defined below.

\begin{assumption}[Force-tail assumptions for fixed anchors]
\label{ass:force-tail-corrected}
Work on a filtered probability space
\[
(\Xi,\mathcal F,(\mathcal F_n)_{n\ge0},\mathbb P).
\]
Let $(\mathcal M,g)$ be a positive-dimensional, finite-dimensional
Hadamard manifold. Fix $o\in\mathcal M$, and let
\[
m\in\mathbb N,\quad m\ge1,\qquad
R_0,\tau\ge0,\qquad
\bar\gamma,G_r,c_a>0,\qquad
p_a\in(0,1].
\]
All these constants, and the function $q$ introduced below, are
deterministic. Throughout,
\[
B(o,R_0):=\{x\in\mathcal M:d(x,o)\le R_0\},
\qquad
[a]_+:=\max\{a,0\}.
\]
For every $n\ge1$, let
\[
m_n\in\{0,\ldots,m\}.
\]
At step $n$, the ordered one-point terms
\[
f_{n,j}\bigl(d(\,\cdot\,,x_{n,j})\bigr),
\qquad j=1,\ldots,m_n,
\]
are processed sequentially, where
\[
x_{n,j}\in B(o,R_0)
\qquad\text{a.s.}
\]
The common step size within step $n$ is
$\mathcal F_{n-1}$-measurable and satisfies
\[
0<\gamma_n\le\bar\gamma
\qquad\text{a.s.}
\]
Each
\[
f_{n,j}:[0,\infty)\longrightarrow\mathbb R
\]
is finite, lower semicontinuous, convex, and is designated as either
nondecreasing (attractive) or nonincreasing (repulsive). No
lower-boundedness assumption is imposed on the repulsive scalar
terms.
For $\delta>0$, let $\partial f_{n,j}(\delta)$ denote the ordinary
one-dimensional convex subdifferential at the interior point
$\delta$. For every repulsive term, assume
\[
\partial f_{n,j}(\delta)
\subseteq[-G_rq(\delta),0],
\qquad \delta>0,
\]
where
\[
q:[0,\infty)\longrightarrow(0,1]
\]
is nonincreasing and satisfies
\[
q(\delta)=1,\qquad 0\le\delta\le\tau.
\]
For $x>0$, define
\[
q^{\leftarrow}(x)
:=
\inf\{\delta\ge\tau:q(\delta)\le x\},
\qquad
\inf\varnothing:=+\infty.
\]
Define $\mathcal A_n$ to be the event that there exists
$j\in\{1,\ldots,m_n\}$ such that the $j$th term is attractive and
\[
\partial f_{n,j}(\delta)\subseteq[c_a,\infty)
\qquad\text{for every }\delta\ge1.
\]
Assume that $\mathcal A_n\in\mathcal F_n$ and
\[
\mathbb P(\mathcal A_n\mid\mathcal F_{n-1})
\ge p_a
\qquad\text{a.s.}
\]
Let $\theta_0$ be $\mathcal F_0$-measurable and satisfy
\[
\mathbb E[d(\theta_0,o)]<\infty.
\]
Define
\[
z_{n,0}:=\theta_{n-1}
\]
and, successively,
\[
z_{n,j}\in
\argmin_{z\in\mathcal M}
\left\{
f_{n,j}\bigl(d(z,x_{n,j})\bigr)
+\frac{1}{2\gamma_n}d^2(z,z_{n,j-1})
\right\},
\qquad
\theta_n:=z_{n,m_n}.
\]
The random counts, within-step data, type labels, processing order,
and selected proximal points are assumed measurable so that $m_n$
and $\mathcal A_n$ are $\mathcal F_n$-measurable and every
$z_{n,j}$ is $\mathcal F_n$-measurable. At a repulsive coincidence
$z_{n,j-1}=x_{n,j}$, any such measurable minimizer may be selected.
All samplewise structural, monotonicity, force, and anchor
assumptions above are understood to hold simultaneously on a common
event of probability one.

\end{assumption}

\begin{lemma}[Fixed-anchor geodesic reduction]
\label{lem:fixed-anchor-geodesic-reduction}
Let $(\mathcal M,g)$ be a positive-dimensional, finite-dimensional
Hadamard manifold. Let $x,z_-\in\mathcal M$, let $\gamma>0$, and put
\[
D:=d(x,z_-).
\]
Let $f:[0,\infty)\to\mathbb R$ be finite, lower semicontinuous,
and convex, and define
\[
\Psi_D(u):=
f(u)+\frac{(u-D)^2}{2\gamma},
\qquad u\ge0.
\]
Then $\Psi_D$ has a unique minimizer $U\in[0,\infty)$.
If $D>0$, let $\sigma:[0,\infty)\to\mathcal M$ be the unit-speed
geodesic ray satisfying
\[
\sigma(0)=x,\qquad \sigma(D)=z_-.
\]
Then
\[
\argmin_{y\in\mathcal M}
\left\{
f(d(y,x))+\frac{1}{2\gamma}d^2(y,z_-)
\right\}
=
\{\sigma(U)\}.
\tag{GR1}
\]
If $D=0$, then the minimizer set is
\[
\{y\in\mathcal M:d(y,x)=U\}.
\tag{GR2}
\]
Let $z_+$ be any minimizer and put
\[
s:=d(z_+,z_-).
\]
If $f$ is nondecreasing, then
\[
U\le D,\qquad z_+\in[x,z_-],\qquad s=D-U.
\tag{GR3}
\]
If $U>0$, then
\[
\frac{s}{\gamma}\in\partial f(U).
\tag{GR4}
\]
If $f$ is nonincreasing, then
\[
U\ge D,\qquad U=D+s.
\tag{GR5}
\]
When $D>0$, $z_+$ lies on the ray from $x$ through $z_-$. If
$U>0$, there exists $\xi\in\partial f(U)$ such that
\[
\frac{s}{\gamma}=-\xi.
\tag{GR6}
\]
Consequently, if
\[
\partial f(u)\subseteq[-Gq(u),0],
\qquad u>0,
\]
where $G>0$ and
\[
q:[0,\infty)\to[0,\infty)
\]
is nonincreasing, then
\[
s\le\gamma Gq(U)\le\gamma Gq(D).
\tag{GR7}
\]
If $U=0$, then $D=s=0$, and \textup{(GR7)} holds directly.

\end{lemma}

\begin{proof}
Since $1$ is an interior point of the effective domain of $f$,
there exists $g\in\partial f(1)$. Thus
\[
f(u)\ge f(1)+g(u-1),
\qquad u\ge0.
\]
Consequently,
\[
\Psi_D(u)
\ge
f(1)+g(u-1)+\frac{(u-D)^2}{2\gamma}
\longrightarrow+\infty
\qquad\text{as }u\to\infty.
\]
Hence $\Psi_D$ is lower semicontinuous and coercive on
$[0,\infty)$, so it attains its minimum. Since $\Psi_D$ is the sum
of a convex function and a strictly convex quadratic, its minimizer
$U$ is unique.
For $y\in\mathcal M$, put $u=d(y,x)$. The reverse triangle
inequality gives
\[
d(y,z_-)\ge |u-D|,
\]
and therefore
\[
f(d(y,x))+\frac{1}{2\gamma}d^2(y,z_-)
\ge
f(u)+\frac{(u-D)^2}{2\gamma}
=
\Psi_D(u).
\tag{GR8}
\]
Suppose first that $D>0$. By geodesic completeness and the
Cartan--Hadamard theorem, the segment from $x$ to $z_-$ extends to
a globally minimizing ray $\sigma$. Hence, for every $u\ge0$,
\[
d(\sigma(u),x)=u,
\qquad
d(\sigma(u),z_-)=|u-D|,
\]
so equality in \textup{(GR8)} is attained at $\sigma(u)$.
If $u\le D$, equality in the reverse triangle inequality means
\[
u+d(y,z_-)=D,
\]
so $y$ lies on $[x,z_-]$. If $u\ge D$, equality means
\[
D+d(y,z_-)=u,
\]
so $z_-$ lies on $[x,y]$. Uniqueness of geodesics therefore
implies in either case that $y=\sigma(u)$. Since the optimal scalar
radius is uniquely $U$, this proves \textup{(GR1)}.
If $D=0$, then $z_-=x$ and the objective depends only on
$d(y,x)$. For $u>0$, choose $v\in T_x\mathcal M$ with
$\|v\|_x=1$. By the Cartan--Hadamard theorem,
\[
d(\operatorname{Exp}_x(uv),x)=u.
\]
Thus every radius is attained, and the minimizers are precisely the
points at distance $U$ from $x$. For $U=0$, this sphere is the
singleton $\{x\}$. This proves \textup{(GR2)}.
If $f$ is nondecreasing and $u>D$, then
\[
\Psi_D(u)
\ge f(D)+\frac{(u-D)^2}{2\gamma}
>
f(D)
=
\Psi_D(D).
\]
Thus $U\le D$. The geometric conclusions in \textup{(GR3)}
follow. If $U>0$, scalar optimality gives
\[
0\in\partial f(U)+\frac{U-D}{\gamma},
\]
which is equivalent to \textup{(GR4)}.
If $f$ is nonincreasing and $u<D$, then
\[
\Psi_D(u)
\ge f(D)+\frac{(u-D)^2}{2\gamma}
>
f(D)
=
\Psi_D(D).
\]
Thus $U\ge D$. The geometric conclusions and \textup{(GR5)}
follow. If $U>0$, scalar optimality gives
\[
0\in\partial f(U)+\frac{U-D}{\gamma},
\]
which proves \textup{(GR6)}. Under the force bound,
\[
s=-\gamma\xi\le\gamma Gq(U).
\]
Since $U\ge D$ and $q$ is nonincreasing,
\[
q(U)\le q(D),
\]
which proves \textup{(GR7)}. If $U=0$, then \textup{(GR5)}
implies $D=s=0$.

\end{proof}

\begin{theorem}[Force-tail bounds for fixed-anchor incremental proxes]
\label{thm:force-tail-corrected}
Suppose Assumption~\ref{ass:force-tail-corrected} holds and write
\[
d_n:=d(\theta_n,o).
\]

\begin{enumerate}

\item[(a)] \textbf{Attractive hull invariance.}
Suppose every processed term is attractive. For almost every
$\varsigma\in\Xi$, define
\[
C(\varsigma):=
\overline{\operatorname{conv}}_{\!g}
\bigl(\{\theta_0(\varsigma)\}\cup B(o,R_0)\bigr).
\]
Then, even if the uniform upper step-size bound is replaced by
merely
\[
0<\gamma_n<\infty,
\]
one has
\[
\theta_n(\varsigma)\in C(\varsigma),
\qquad n\ge0.
\]
In particular,
\[
d_n\le\max\{d_0,R_0\}
\qquad\text{a.s. for every }n\ge0.
\]

\item[(b)] \textbf{A sufficient implicit balance radius.}
Put
\[
h_n:=\min\{1,\gamma_nc_a\},
\qquad
h_+:=\min\{1,\bar\gamma c_a\},
\]
\[
x_*:=
\min\left\{
1,\frac{p_ah_+}{8m\bar\gamma G_r}
\right\},
\qquad
b_*:=q^{\leftarrow}(x_*),
\]
and
\[
R^\ast:=
\max\{3R_0+2,\;R_0+1+b_*\},
\qquad
\Delta_+:=m\bar\gamma G_r.
\]
For every repulsive sub-update, let $D$ and $U$ be its pre- and
post-update anchor distances, and let $s$ be its displacement. Then
\[
U=D+s,
\qquad
s\le\gamma_nG_rq(U)
\le\gamma_nG_rq(D).
\tag{FT1}
\]
If $b_*<\infty$, then
\[
\mathbf 1_{\{d_{n-1}\ge R^\ast\}}
\mathbb E[d_n-d_{n-1}\mid\mathcal F_{n-1}]
\le
-\frac38p_ah_n\,
\mathbf 1_{\{d_{n-1}\ge R^\ast\}}
\tag{FT2}
\]
almost surely. In particular, the right-hand side may be weakened
from $-3p_ah_n/8$ to $-p_ah_n/4$.
Suppose additionally that $b_*<\infty$,
\[
\gamma_n\ge\underline\gamma>0
\qquad\text{a.s. for every }n,
\]
and
\[
\mathbb E e^{\lambda_0d_0}<\infty
\qquad\text{for some }\lambda_0>0.
\]
Define
\[
h_-:=\min\{1,\underline\gamma c_a\}.
\]
For every
\[
0<\lambda\le\min\{\lambda_0,1\},
\]
put
\[
c_\lambda:=
\exp\left(-\frac{p_a\lambda h_-}{4}\right)<1.
\]
Then
\[
\sup_{n\ge0}\mathbb E e^{\lambda d_n}
\le
\max\left\{
\mathbb E e^{\lambda d_0},
\frac{e^{\lambda(R^\ast+\Delta_+)}}{1-c_\lambda}
\right\}
<\infty.
\tag{FT3}
\]
For the constant-step scheme $\gamma_n\equiv\gamma$, take
$\bar\gamma=\gamma$ and define
\[
h_\gamma:=\min\{1,\gamma c_a\},
\qquad
C_\gamma:=
\frac{8m\gamma G_r}{p_ah_\gamma}.
\]
Then
\[
x_*=\min\{1,C_\gamma^{-1}\}.
\]
For
\[
q(\delta)=e^{-\beta(\delta-\tau)_+},
\qquad \beta>0,
\]
one has
\[
q^{\leftarrow}(x)
=
\tau+\frac1\beta[\log(1/x)]_+,
\qquad x>0,
\]
and hence
\[
R^\ast(\gamma)
=
\max\left\{
3R_0+2,\,
R_0+1+\tau+\frac1\beta[\log C_\gamma]_+
\right\}.
\tag{FT4}
\]
As $\gamma\to\infty$, with all other parameters fixed,
\[
R^\ast(\gamma)
=
\tau+\frac1\beta\log\gamma+O(1).
\tag{FT5}
\]
For
\[
q(\delta)=
\bigl(1+(\delta-\tau)_+\bigr)^{-p},
\qquad p>0,
\]
one has
\[
q^{\leftarrow}(x)
=
\tau+[x^{-1/p}-1]_+,
\qquad x>0,
\]
and therefore
\[
R^\ast(\gamma)
=
\max\left\{
3R_0+2,\,
R_0+1+\tau+[C_\gamma^{1/p}-1]_+
\right\}.
\tag{FT6}
\]
As $\gamma\to\infty$, with all other parameters fixed,
\[
R^\ast(\gamma)
=
\tau+
\left(\frac{8mG_r}{p_a}\right)^{1/p}
\gamma^{1/p}
+O(1).
\tag{FT7}
\]
Still in the constant-step scheme, suppose $q\equiv1$. Then
\[
q^{\leftarrow}(x_*)=
\begin{cases}
\tau,&x_*=1,\\
+\infty,&x_*<1.
\end{cases}
\]
Thus this particular inverse-tail construction gives a finite
radius exactly when
\[
8m\gamma G_r\le p_ah_\gamma.
\tag{FT8}
\]
Since $q\equiv1$ satisfies the plateau condition for every
$\tau\ge0$, the choice $\tau=0$ gives the smallest radius produced
by this construction.
When the reverse strict inequality in \textup{(FT8)} holds, this
construction is vacuous; it neither proves instability nor excludes
a different finite-radius estimate. Independently of the inverse
construction,
\[
\mathbf 1_{\{d_{n-1}\ge3R_0+2\}}
\mathbb E[d_n-d_{n-1}\mid\mathcal F_{n-1}]
\le
\left(
m\gamma G_r-\frac12p_ah_\gamma
\right)
\mathbf 1_{\{d_{n-1}\ge3R_0+2\}}
\tag{FT9}
\]
almost surely. Consequently, this gives a strict negative-drift
bound whenever
\[
m\gamma G_r<\frac12p_ah_\gamma.
\tag{FT10}
\]
Statement \textup{(FT10)} alone does not assert exponential-moment
stability or existence of a stationary distribution.

\item[(c)] \textbf{Sharp one-sub-update excursions at the tail boundary.}
Consider one fixed-anchor repulsive proximal sub-update with actual
step size $\gamma>0$. Let its scalar loss $f$ be finite, lower
semicontinuous, convex, and nonincreasing. Assume $\tau>0$, assume
$q$ is continuous on $[\tau,\infty)$, assume $f$ is continuously
differentiable on $(0,\infty)$, and suppose
\[
D:=d(z_-,x)=\tau,
\qquad
-f'(r)=G_rq(r),\quad r\ge\tau.
\]
Let $z_+$ be the resulting proximal point and put
\[
s:=d(z_+,z_-).
\]
Then $z_+$ lies on the ray from $x$ through $z_-$ and
\[
d(z_+,x)=\tau+s,
\qquad
s=\gamma G_rq(\tau+s).
\tag{FT11}
\]
For the exponential tail
\[
q(\delta)=e^{-\beta(\delta-\tau)_+},
\qquad \beta>0,
\]
one has
\[
s=\frac1\beta W_0(\beta\gamma G_r),
\tag{FT12}
\]
where $W_0$ denotes the principal branch of the Lambert
$W$-function. If
\[
A:=\beta\gamma G_r\ge e,
\]
then
\[
\frac1\beta\{\log A-\log\log A\}
\le s\le\frac1\beta\log A.
\tag{FT13}
\]
Moreover, as $A\to\infty$,
\[
s=
\frac1\beta
\left\{
\log A-\log\log A
+O\left(\frac{\log\log A}{\log A}\right)
\right\}.
\tag{FT14}
\]
For the power tail
\[
q(\delta)=
\bigl(1+(\delta-\tau)_+\bigr)^{-p},
\qquad p>0,
\]
one has
\[
s(1+s)^p=\gamma G_r
\tag{FT15}
\]
and
\[
\bigl[(\gamma G_r)^{1/(p+1)}-1\bigr]_+
\le s\le(\gamma G_r)^{1/(p+1)}.
\tag{FT16}
\]
Consequently, as $\gamma G_r\to\infty$,
\[
s=(\gamma G_r)^{1/(p+1)}+O(1).
\tag{FT17}
\]
If $x\in B(o,R_0)$, then
\[
d(z_+,o)\ge\tau+s-R_0.
\tag{FT18}
\]
For either of the two specific tails above, let $\mathcal R_q$
denote the class of all finite, lower semicontinuous, convex,
nonincreasing functions
\[
f:[0,\infty)\to\mathbb R
\]
such that
\[
\partial f(u)\subseteq[-G_rq(u),0],
\qquad u>0.
\]
For $f\in\mathcal R_q$, let $s_f$ denote the displacement of its
proximal update with step size $\gamma$ and initial anchor distance
$D=\tau$. For $A\ge0$, let $\rho_p(A)$ denote the unique
nonnegative solution of
\[
\rho(1+\rho)^p=A.
\]
Then
\[
\max_{f\in\mathcal R_q}s_f
=
\frac1\beta W_0(\beta\gamma G_r)
\]
for the exponential tail, whereas
\[
\max_{f\in\mathcal R_q}s_f
=
\rho_p(\gamma G_r)
\]
for the power tail. These are sharp one-sub-update statements only;
they do not imply lower bounds for a stationary balance radius.

\end{enumerate}

\end{theorem}

\begin{proof}
Fix a sample point in the common probability-one event on which all
samplewise assumptions hold. All geometric arguments below are
pathwise, and the sample point is suppressed from the notation.
By Lemma~\ref{lem:fixed-anchor-geodesic-reduction}, every attractive
proximal point lies on the segment joining the current point to its
anchor. Hence, if all terms are attractive, induction over all
sub-updates gives
\[
\theta_n(\varsigma)\in C(\varsigma).
\]
The ball
\[
B\left(
o,\max\{d(\theta_0(\varsigma),o),R_0\}
\right)
\]
is closed and geodesically convex and contains both
$\theta_0(\varsigma)$ and $B(o,R_0)$. Hence it contains $C(\varsigma)$,
which proves part~\textup{(a)}.
For a repulsive sub-update,
Lemma~\ref{lem:fixed-anchor-geodesic-reduction} gives
\[
U=D+s.
\]
If $U>0$, scalar optimality gives some
$\xi\in\partial f(U)$ satisfying
\[
\frac{s}{\gamma_n}=-\xi.
\]
The force assumption and monotonicity of $q$ imply
\[
s\le\gamma_nG_rq(U)
\le\gamma_nG_rq(D).
\]
If $U=0$, then $D=s=0$, so the same inequalities hold directly.
This proves \textup{(FT1)}.
We first establish a global envelope and integrability. For a fixed
outer step $n$, put
\[
w_{n,j}:=\max\{d(z_{n,j},o),R_0\}.
\]
An attractive sub-update does not increase $w_{n,j}$. A repulsive
sub-update of length $s$ satisfies
\[
w_{n,j}
\le w_{n,j-1}+s
\le w_{n,j-1}+\bar\gamma G_r.
\]
Since there are at most $m$ sub-updates,
\[
d_n
\le
\max\{d_{n-1},R_0\}+\Delta_+.
\tag{P0}
\]
Because $\mathbb E d_0<\infty$, induction using \textup{(P0)}
shows that
\[
d_n\in L^1,
\qquad
d_n-d_{n-1}\in L^1,
\qquad n\ge1.
\]
We next establish an estimate for a qualifying attractive update;
this estimate does not require $b_*<\infty$. Let $r,r^+$ be its
pre- and post-update radii, let $D,U$ be its pre- and post-update
anchor distances, and put
\[
t:=D-U=d(z_+,z_-).
\]
Whenever $r>R_0$,
\[
D\ge r-R_0>0.
\]
Writing $a:=d(o,x)\le R_0$, geodesic convexity of the distance to
$o$ along the attractive segment gives
\[
r^+
\le
\left(1-\frac{t}{D}\right)r+\frac{t}{D}a.
\]
Since $D\le r+a\le r+R_0$,
\[
r-r^+
\ge
\frac{t}{D}(r-a)
\ge
t\,\frac{r-R_0}{r+R_0}.
\tag{P1}
\]
Consequently,
\[
r>3R_0
\quad\Longrightarrow\quad
r-r^+\ge\frac{t}{2}.
\tag{P2}
\]
If $U\ge1$, scalar optimality gives
\[
\frac{t}{\gamma_n}\in\partial f(U),
\]
and therefore
\[
t\ge\gamma_nc_a\ge h_n.
\]
If $U<1$ and $r\ge3R_0+2$, then
\[
t=D-U>D-1
\ge r-R_0-1
\ge1
\ge h_n.
\]
Combining these observations with \textup{(P2)} gives
\[
r\ge3R_0+2
\quad\Longrightarrow\quad
r-r^+\ge\frac{h_n}{2}.
\tag{P3}
\]
We now assume $b_*<\infty$ and prove the conclusions requiring this
condition. Put
\[
L:=R_0+b_*,
\qquad
\upsilon_n:=\gamma_nG_rx_*.
\]
Let a repulsive update have pre- and post-update radii $r$ and
$r^+$. We claim
\[
r^+\le\max\{r+\upsilon_n,L\}.
\tag{P4}
\]
If $U\le b_*$, then
\[
r^+\le d(o,x)+U\le R_0+b_*=L.
\]
If $U>b_*$, let
\[
S_*:=\{\delta\ge\tau:q(\delta)\le x_*\}.
\]
Since $b_*=\inf S_*<U$, there exists $\delta\in S_*$ with
$\delta<U$. Since $q$ is nonincreasing,
\[
q(U)\le q(\delta)\le x_*.
\]
Therefore
\[
s\le\gamma_nG_rx_*=\upsilon_n,
\qquad
r^+\le r+\upsilon_n,
\]
which proves \textup{(P4)}. No continuity of $q$, and
no assertion that $q(b_*)\le x_*$, is needed.
Since
\[
x_*
\le
\frac{p_ah_+}{8m\bar\gamma G_r}
\]
and
\[
t\longmapsto\frac{\min\{1,tc_a\}}{t}
\]
is nonincreasing on $(0,\infty)$,
\[
m\upsilon_n
\le
\frac{p_ah_+}{8}
\frac{\gamma_n}{\bar\gamma}
\le
\frac{p_ah_n}{8}.
\tag{P5}
\]
Fix a sample point such that
\[
r_0:=d_{n-1}\ge R^\ast
=
\max\{3R_0+2,L+1\},
\]
and write
\[
\varrho_{j}:=d(z_{n,j},o),
\qquad
\Delta_j:=\varrho_{j}-\varrho_{j-1},
\qquad
j=1,\ldots,m_n.
\]
Suppose first that $\varrho_{j}\le L$ for at least one $j$, and let $j_0$
be the least such index. Define
\[
E_j:=\max\{\varrho_{j},L\}.
\]
For $j>j_0$, an attractive update satisfies
\[
E_j\le E_{j-1},
\]
whereas \textup{(P4)} implies for a repulsive update that
\[
E_j\le E_{j-1}+\upsilon_n.
\]
Since $E_{j_0}=L$,
\[
d_n\le E_{m_n}\le L+m\upsilon_n.
\]
As $r_0\ge L+1$ and $h_n\le1$,
\[
d_n-r_0
\le
-1+m\upsilon_n
\le
m\upsilon_n-\frac{h_n}{2}\mathbf 1_{\mathcal A_n}.
\tag{P6}
\]
Suppose next that
\[
\varrho_{j}>L
\qquad\text{for every }j.
\]
Then every attractive update has $\Delta_j\le0$, while
\textup{(P4)} gives
\[
\sum_{\substack{1\le j\le m_n:\\
j\text{ repulsive},\ \Delta_j>0}}
\Delta_j
\le m\upsilon_n.
\tag{P7}
\]
On $\mathcal A_n$, choose the least qualifying attractive index
$k$, and let
\[
r:=r_{k-1},
\qquad
r^+:=r_k.
\]
If $r\ge3R_0+2$, then \textup{(P3)} gives
\[
r-r^+\ge\frac{h_n}{2}.
\]
Together with \textup{(P7)}, this yields
\[
d_n-d_{n-1}
\le m\upsilon_n-\frac{h_n}{2}.
\]
It remains to consider
\[
r=3R_0+2-v<3R_0+2,
\qquad v>0.
\]
The prefix ending immediately before the qualifying update satisfies
\[
\sum_{j<k}\Delta_j
=
r-r_0
\le-v.
\tag{P8}
\]
If $v\ge h_n/2$, then the prefix already supplies the required
decrease. Since attractive updates are radius-nonincreasing and the
remaining positive repulsive increments sum to at most $m\upsilon_n$,
\[
d_n-d_{n-1}
\le m\upsilon_n-\frac{h_n}{2}.
\]
Suppose instead that $v<h_n/2$. Since $h_n\le1$,
\[
r>3R_0+\frac32.
\]
Let $D,U,t$ refer to the qualifying update. If $U\ge1$, then
$t\ge h_n$, and \textup{(P2)} gives
\[
r-r^+\ge\frac{h_n}{2}.
\]
If $U<1$, then
\[
t=D-U>D-1
\ge r-R_0-1
=2R_0+1-v.
\]
Since $r>3R_0$, formula \textup{(P2)} gives
\[
r-r^+>
\frac{2R_0+1-v}{2}.
\]
Together with \textup{(P8)}, the prefix and qualifying update have
total decrease strictly greater than
\[
v+\frac{2R_0+1-v}{2}
=
R_0+\frac12+\frac v2
\ge\frac12
\ge\frac{h_n}{2}.
\]
The remaining positive repulsive increments sum to at most $m\upsilon_n$,
so the same final estimate follows.
On $\mathcal A_n^c$, formula \textup{(P7)} gives
\[
d_n-d_{n-1}\le m\upsilon_n.
\]
Combining all cases with \textup{(P6)} proves the pathwise estimate
\[
d_n-d_{n-1}
\le
m\upsilon_n-\frac{h_n}{2}\mathbf 1_{\mathcal A_n}
\qquad
\text{on }\{d_{n-1}\ge R^\ast\}.
\tag{P9}
\]
Returning to random-variable notation, $h_n$ and $\upsilon_n$ are
$\mathcal F_{n-1}$-measurable. Taking conditional expectations in
\textup{(P9)}, using
\[
\mathbb P(\mathcal A_n\mid\mathcal F_{n-1})\ge p_a
\]
and \textup{(P5)}, gives
\begin{align*}
\mathbf 1_{\{d_{n-1}\ge R^\ast\}}
\mathbb E[d_n-d_{n-1}\mid\mathcal F_{n-1}]
&\le
\mathbf 1_{\{d_{n-1}\ge R^\ast\}}
\left(
m\upsilon_n-\frac{h_n}{2}
\mathbb P(\mathcal A_n\mid\mathcal F_{n-1})
\right)\\
&\le
-\frac38p_ah_n
\mathbf 1_{\{d_{n-1}\ge R^\ast\}}.
\end{align*}
This proves \textup{(FT2)}.
Assume now that
\[
\gamma_n\ge\underline\gamma>0
\]
and that the stated initial exponential moment exists. Put
\[
H_{n-1}:=\{d_{n-1}\ge R^\ast\},
\qquad
a_n:=m\upsilon_n,
\qquad
b_n:=\frac{h_n}{2}.
\]
On $H_{n-1}$, \textup{(P9)} gives
\[
\Delta_n:=d_n-d_{n-1}
\le a_n-b_n\mathbf 1_{\mathcal A_n},
\qquad
a_n\le\frac{p_ah_n}{8}.
\]
Writing
\[
\pi_n:=
\mathbb P(\mathcal A_n\mid\mathcal F_{n-1})
\ge p_a,
\]
we obtain, on $H_{n-1}$,
\begin{align*}
\mathbb E[
e^{\lambda\Delta_n}\mid\mathcal F_{n-1}]
&\le
e^{\lambda a_n}
\left[
1-\pi_n\bigl(1-e^{-\lambda b_n}\bigr)
\right]\\
&\le
\exp\left\{
\frac{\lambda p_ah_n}{8}
-p_a\bigl(1-e^{-\lambda h_n/2}\bigr)
\right\}.
\tag{P10}
\end{align*}
For
\[
0<\lambda\le\min\{\lambda_0,1\},
\]
the inequality
\[
1-e^{-x}\ge x-\frac{x^2}{2},
\qquad x\ge0,
\]
together with $h_n\le1$, shows that the exponent in
\textup{(P10)} is at most
\[
-\frac{3p_a\lambda h_n}{8}
+\frac{p_a\lambda^2h_n^2}{8}
\le
-\frac{p_a\lambda h_n}{4}
\le
-\frac{p_a\lambda h_-}{4}.
\]
Therefore
\[
\mathbb E[
e^{\lambda\Delta_n}\mid\mathcal F_{n-1}]
\le c_\lambda
\qquad\text{on }H_{n-1}.
\tag{P11}
\]
On $H_{n-1}^c$, formula \textup{(P0)} and
$R^\ast>R_0$ give
\[
d_n\le R^\ast+\Delta_+.
\]
Consequently,
\[
\mathbb E[
e^{\lambda d_n}\mid\mathcal F_{n-1}]
\le
c_\lambda e^{\lambda d_{n-1}}
\mathbf 1_{H_{n-1}}
+
e^{\lambda(R^\ast+\Delta_+)}
\mathbf 1_{H_{n-1}^c}.
\]
Taking expectations and enlarging the right-hand side gives
\[
\mathbb E e^{\lambda d_n}
\le
c_\lambda\mathbb E e^{\lambda d_{n-1}}
+
e^{\lambda(R^\ast+\Delta_+)}.
\]
Iteration yields
\[
\mathbb E e^{\lambda d_n}
\le
c_\lambda^n\mathbb E e^{\lambda d_0}
+
\frac{1-c_\lambda^n}{1-c_\lambda}
e^{\lambda(R^\ast+\Delta_+)},
\]
which proves \textup{(FT3)}.
This completes the arguments requiring $b_*<\infty$. No argument
below assumes that $b_*$ is finite.
For the exponential tail, solving $q(\delta)\le x$ over
$\delta\ge\tau$ gives
\[
q^{\leftarrow}(x)
=
\tau+\frac1\beta[\log(1/x)]_+.
\]
For the power tail, the same calculation gives
\[
q^{\leftarrow}(x)
=
\tau+[x^{-1/p}-1]_+.
\]
Since
\[
x_*=\min\{1,C_\gamma^{-1}\},
\]
substitution proves \textup{(FT4)} and \textup{(FT6)}. Moreover,
$h_\gamma=1$ for all sufficiently large $\gamma$, which proves
\textup{(FT5)} and \textup{(FT7)}.
If $q\equiv1$, then
\[
q^{\leftarrow}(x_*)=
\begin{cases}
\tau,&x_*=1,\\
+\infty,&x_*<1,
\end{cases}
\]
which proves \textup{(FT8)} as a statement about this particular
inverse-tail construction.
We next prove the independent flat-force estimate. Put
\[
T:=3R_0+2,
\qquad
u:=\gamma G_r,
\]
and fix a sample point with $d_{n-1}\ge T$. Every repulsive update
has displacement at most $u$.
If some subiterate has radius at most $R_0$, then the subsequent
radial upper envelope is at most $R_0+mu$. Hence
\[
d_n\le R_0+mu
\le d_{n-1}-1+mu.
\]
Since $h_\gamma\le1$,
\[
d_n-d_{n-1}
\le
mu-\frac{h_\gamma}{2}\mathbf 1_{\mathcal A_n}.
\]
Suppose instead that every subiterate has radius greater than
$R_0$. Every attractive update is then radius-nonincreasing, and
the total positive contribution of all repulsive updates is at most
$mu$. On $\mathcal A_n$, choose a qualifying index. If its
pre-update radius is at least $T$, formula \textup{(P3)} gives a
decrease of at least $h_\gamma/2$. If its pre-update radius equals
$T-v<T$, the prefix loss is at least $v$. When
$v\ge h_\gamma/2$, this is sufficient. When
$v<h_\gamma/2$, the two cases $U\ge1$ and $U<1$ treated in
\textup{(P1)}--\textup{(P3)} show that the qualifying update, or
the prefix together with that update, decreases the radius by at
least $h_\gamma/2$. Thus
\[
d_n-d_{n-1}
\le
m\gamma G_r
-\frac{h_\gamma}{2}\mathbf 1_{\mathcal A_n}.
\]
Taking conditional expectations proves \textup{(FT9)} and
\textup{(FT10)}.
It remains to prove part~\textup{(c)}. Under the exact-force
hypotheses, $D=\tau>0$, so
Lemma~\ref{lem:fixed-anchor-geodesic-reduction} reduces the
manifold problem to
\[
\min_{u\ge0}
\left\{
f(u)+\frac{(u-\tau)^2}{2\gamma}
\right\}.
\]
Repulsiveness gives $U\ge\tau$. The derivative of the scalar
objective at $u=\tau$ is
\[
f'(\tau)=-G_r<0.
\]
Since $\tau>0$ is an interior feasible point, the unique minimizer
satisfies $U>\tau$. Consequently, $z_+$ lies on the outward ray
and, with $s=U-\tau$,
\[
\frac{s}{\gamma}
=
-f'(\tau+s)
=
G_rq(\tau+s).
\]
This proves \textup{(FT11)}.
For the exponential tail,
\[
s=\gamma G_re^{-\beta s}.
\]
Thus, with $A=\beta\gamma G_r$,
\[
\beta s e^{\beta s}=A,
\]
and hence
\[
s=\frac1\beta W_0(A).
\]
Assume $A\ge e$ and put
\[
L:=\log A,\qquad
\ell:=\log L,\qquad
y:=L-\ell.
\]
Then
\[
ye^y
=
A\frac{L-\ell}{L}
\le A.
\]
Since $u\mapsto ue^u$ is increasing on $[0,\infty)$,
\[
W_0(A)\ge L-\ell.
\]
Furthermore, $W_0(A)\ge1$ and
\[
W_0(A)+\log W_0(A)=L,
\]
so
\[
W_0(A)\le L.
\]
This proves \textup{(FT13)}.
For the remainder estimate, define
\[
F(u):=u+\log u.
\]
Then
\[
F(W_0(A))=L
\]
and
\[
F(y)
=
L+\log\left(1-\frac{\ell}{L}\right).
\]
Since $F'(u)=1+u^{-1}\ge1$, the mean-value theorem gives, for all
sufficiently large $A$,
\[
0\le W_0(A)-(L-\ell)
\le
-\log\left(1-\frac{\ell}{L}\right)
=
O\left(\frac{\ell}{L}\right).
\]
This proves \textup{(FT14)}.
For the power tail, \textup{(FT11)} gives
\[
s(1+s)^p=\gamma G_r.
\]
Since
\[
s^{p+1}
\le s(1+s)^p
\le(1+s)^{p+1},
\]
we obtain
\[
(\gamma G_r)^{1/(p+1)}-1
\le s\le(\gamma G_r)^{1/(p+1)}.
\]
Combining the lower bound with $s\ge0$ proves
\textup{(FT16)} and \textup{(FT17)}.
The reverse triangle inequality gives
\[
d(z_+,o)
\ge d(z_+,x)-d(x,o)
\ge\tau+s-R_0,
\]
which proves \textup{(FT18)}.
Finally, we prove the envelope-sharpness assertions. Let
$f\in\mathcal R_q$. Since $D=\tau>0$,
Lemma~\ref{lem:fixed-anchor-geodesic-reduction} gives
\[
s_f\le\gamma G_rq(\tau+s_f).
\tag{P12}
\]
For the exponential envelope, \textup{(P12)} implies
\[
\beta s_f e^{\beta s_f}
\le\beta\gamma G_r,
\]
and hence
\[
s_f\le\frac1\beta W_0(\beta\gamma G_r).
\]
For the power envelope, \textup{(P12)} implies
\[
s_f(1+s_f)^p\le\gamma G_r.
\]
Because $\rho\mapsto\rho(1+\rho)^p$ is continuous and strictly
increasing on $[0,\infty)$,
\[
s_f\le\rho_p(\gamma G_r).
\]
It remains to show attainment. Let $s_*$ denote the corresponding
upper bound and put
\[
U_*:=\tau+s_*.
\]
Define
\[
f_*(u):=
G_r\int_{\min\{u,U_*\}}^{U_*}q(v)\,dv,
\qquad u\ge0.
\]
Then $f_*$ is finite, continuous, convex, nonincreasing, and
bounded below. Moreover,
\[
\partial f_*(u)=
\begin{cases}
\{-G_rq(u)\},&0<u<U_*,\\[2mm]
[-G_rq(U_*),0],&u=U_*,\\[2mm]
\{0\},&u>U_*.
\end{cases}
\]
Thus $f_*\in\mathcal R_q$. By the definition of $s_*$,
\[
\frac{U_*-\tau}{\gamma}
=
\frac{s_*}{\gamma}
=
G_rq(U_*).
\]
Therefore
\[
0\in
\partial f_*(U_*)+\frac{U_*-\tau}{\gamma}.
\]
The scalar proximal objective is strictly convex, so $U_*$ is its
unique minimizer. Hence the resulting displacement is exactly
$s_*$. This proves that both upper bounds are attained and
completes the proof.

\end{proof}

\begin{remark}[Why Assumption~\ref{ass:tail} fails for the softmax loss]
The frozen-coupling repulsive term functions of the incremental scheme are $f_j(\delta)=\log(C_j+e^{-\delta})$, which are convex and nonincreasing with $|f_j'(\delta)|=1/(1+C_je^{\delta})\le C_j^{-1}e^{-\delta}$: each is exponentially saturating with $\beta=1$ and amplitude $C_j^{-1}$. Under a common additive shift of all pair distances by $t$ (which is realizable, for instance, when the node moves outward along a ray carrying every anchor) every $C_j$ scales by $e^{-t}$ and the amplitude by $e^{t}$, so no configuration-uniform pair $(G_r,\tau)$ exists, and the balance radius of Theorem~\ref{thm:force-tail-corrected} increases with the shift. This is the sense of the common-shift invariance: Proposition~\ref{prop:flat} makes the statement quantitative for the true (unfrozen) loss.
\end{remark}

\section{Explicit excursions and instability: Theorem~\ref{thm:tail}(a) and (c)}
\label{app:instability}

\paragraph{Linear excursions.}
Suppose $d_{n-1}\in[\tau-1,\tau+1]$ and the sampled loss at step $n$ is a single repulsive term $f(\dist(\cdot,x_a))$, $x_a\in B(o,R_0)$, with $|f'(D)|\ge F_0$ at $D=\dist(\theta_{n-1},x_a)$. The explicit update moves exactly along the geodesic ray from $x_a$ through $\theta_{n-1}$ by length $\gamma|f'(D)|\ge\gamma F_0$ (geodesic rays are globally minimizing on a Hadamard manifold), so $\dist(\theta_n,x_a)=D+\gamma|f'(D)|$ and, since $D\ge d_{n-1}-R_0\ge\tau-1-R_0$,
\[
d_n\ \ge\ \dist(\theta_n,x_a)-R_0\ \ge\ \gamma F_0+\tau-1-2R_0 .
\]
With infinitely many shell visits and conditional probabilities bounded below by some $p_r>0$ for such single-term events, the L\'evy extension of Borel--Cantelli gives infinitely many of them a.s., hence $\limsup_nd_n\ge\gamma F_0+\tau-1-2R_0$. Nothing in the argument involves the tail $q$: it bounds a single step, evaluated at the \emph{pre}-update distance. \qed

\paragraph{Growth of $\cosh d_n$ where the pull vanishes.}
Rescale so $\sqrt\kappa=1$. Suppose on $\{d\ge R_1\}$ the radial component of the explicit step $v=-\gamma g_n$ satisfies $v_r\ge-\gamma\varepsilon$, that $\lVert v\rVert\le\gamma G$, and that $\mathbb P(\lVert v^\perp\rVert\ge\sigma\gamma\mid\F_{n-1})\ge p_\perp$. The hyperbolic law of cosines for the triangle $(o,\theta_{n-1},\theta_n)$ gives $\cosh d_n=\cosh d\cosh\ell-\sinh d\sinh\ell\cos A$ with $\ell=\lVert v\rVert$ and $\cos A=-v_r/\ell$; using $\sinh d\le\cosh d$, $\sinh\ell/\ell\le\cosh\ell\le\cosh(\gamma G)$ and $\cosh\ell\ge\cosh\lVert v^\perp\rVert$,
\begin{gather*}
\cosh d_n\ \ge\ \cosh d\,\big(\cosh\lVert v^\perp\rVert-\gamma\varepsilon\cosh(\gamma G)\big),\\
\E[\cosh d_n\mid\F_{n-1}]\ \ge\ \cosh d\,\big(1+p_\perp(\cosh(\sigma\gamma)-1)-\gamma\varepsilon\cosh(\gamma G)\big).
\end{gather*}
Writing $1+\varrho$ for the factor (with $\varrho>0$ once $\gamma\varepsilon\cosh(\gamma G)<p_\perp(\cosh(\sigma\gamma)-1)$, i.e.\ $\varepsilon$ small relative to $\sigma^2\gamma p_\perp$) and $T$ for the first exit time from $\{d\ge R_1\}$, $M_n:=(1+\varrho)^{-(n\wedge T)}\cosh d_{n\wedge T}$ is a submartingale, so $\E M_n\ge\cosh d_0$. Since $\cosh d_T<\cosh R_1$ on $\{T\le n\}$, this gives $\E[\cosh d_n;\,T>n]\ge(1+\varrho)^n(\cosh d_0-\cosh R_1)$: started beyond $R_1$, the cosh-radius on the no-exit event grows geometrically in mean, and no stationary law supported in $\{d\ge R_1\}$ with $\E\cosh d<\infty$ exists. For the softmax ranking loss the radial bound $\varepsilon$ is of order $e^{-2\sqrt\kappa(r-R_0)}$ and the tangential scale $\sigma$ is of order $e^{-\sqrt\kappa(r-R_0)}$ (Proposition~\ref{prop:flat}(b) and its full statement below), so $\varepsilon$ and $\sigma^2$ are of the same order and the hypothesis $\varepsilon\ll\sigma^2\gamma p_\perp$ is a condition on constants that must be verified configuration by configuration. Common-shift invariance alone does not imply it. \qed

\section{Common-shift invariance (Proposition~\ref{prop:flat}): full statement and proof}
\label{app:flat}

\begin{proposition}
[Common-shift invariance and the exact radial-displacement criterion]
\label{prop:softmax-scale-flatness-corrected}
Let $\mathbb H_\kappa^d$ have constant sectional curvature $-\kappa$,
where $\kappa>0$ and $d\ge2$. Let $k\ge1$, fix
$o\in\mathbb H_\kappa^d$, and suppose that, for some $R_0\ge0$,
\[
v,w_1,\ldots,w_k\in\overline B(o,R_0),
\qquad
r:=d(o,u)>R_0.
\]
For $z\in\mathbb H_\kappa^d$, define
\[
\ell(z)
:=
d(z,v)+\log\!\left(
e^{-d(z,v)}+\sum_{j=1}^ke^{-d(z,w_j)}
\right).
\]
At $u$, write
\[
\begin{aligned}
d_0&:=d(u,v),& d_j&:=d(u,w_j),\\
Z&:=\sum_{i=0}^ke^{-d_i},&
p_i&:=\frac{e^{-d_i}}{Z},&
Q&:=1-p_0=\sum_{j=1}^kp_j.
\end{aligned}
\]

\begin{enumerate}

\item[(a)]
For $\mathbf s=(s_0,\ldots,s_k)\in\mathbb R^{k+1}$, define
\[
\mathcal L(\mathbf s)
:=
s_0+\log\!\left(\sum_{i=0}^ke^{-s_i}\right),
\qquad
\pi_i(\mathbf s)
:=
\frac{e^{-s_i}}{\sum_{h=0}^ke^{-s_h}}.
\]
Then, at every $\mathbf s$,
\[
\partial_0\mathcal L(\mathbf s)
=
1-\pi_0(\mathbf s)
=
\sum_{j=1}^k\pi_j(\mathbf s),
\qquad
\partial_j\mathcal L(\mathbf s)
=
-\pi_j(\mathbf s),
\quad 1\le j\le k.
\]
Consequently,
\[
\partial_0\mathcal L(\mathbf s)
=
\sum_{j=1}^k|\partial_j\mathcal L(\mathbf s)|,
\qquad
\sum_{i=0}^k\partial_i\mathcal L(\mathbf s)=0.
\]
Writing $\mathbf1:=(1,\ldots,1)\in\mathbb R^{k+1}$, for every
$t\in\mathbb R$,
\[
\mathcal L(\mathbf s+t\mathbf1)=\mathcal L(\mathbf s),
\qquad
\pi_i(\mathbf s+t\mathbf1)=\pi_i(\mathbf s).
\]
For $\mathbf d:=(d_0,\ldots,d_k)$, one has
\[
\pi_i(\mathbf d)=p_i,
\qquad
\mathcal L(\mathbf d)=\ell(u).
\]
These identities concern the algebraic extension to
$\mathbb R^{k+1}$; on the set of feasible distance tuples, a shifted
tuple must remain feasible.
More generally, define the surjective linear map
$T:\mathbb R^{k+1}\to\mathbb R^k$ by
\[
(T\mathbf s)_j:=s_j-s_0.
\]
Let $g:\mathbb R^k\to\mathbb R$ be finite-valued and set
$G:=g\circ T$. Then
\[
G(\mathbf s+t\mathbf1)=G(\mathbf s).
\]
If $g$ is differentiable at $T\mathbf s$, then
\[
\partial_0G(\mathbf s)
=
-\sum_{j=1}^k\partial_jg(T\mathbf s),
\qquad
\partial_jG(\mathbf s)
=
\partial_jg(T\mathbf s),
\]
and therefore
\[
\sum_{i=0}^k\partial_iG(\mathbf s)=0.
\]
At such a point,
\[
\partial_0G(\mathbf s)
=
\sum_{j=1}^k|\partial_jG(\mathbf s)|
\]
holds if and only if
\[
\partial_jg(T\mathbf s)\le0
\qquad(1\le j\le k).
\]
In particular, it holds at every differentiability point of a
coordinatewise nonincreasing $g$.
If $g$ is convex and $\partial$ denotes the Euclidean convex
subdifferential, then
\[
\partial G(\mathbf s)
=
T^\top\partial g(T\mathbf s)
=
\left\{
\left(-\sum_{j=1}^kq_j,q_1,\ldots,q_k\right):
q\in\partial g(T\mathbf s)
\right\}.
\]
In particular, if $m\in\mathbb R$ and
$\phi:\mathbb R\to\mathbb R$ is convex and nondecreasing, then
\[
H(s_0,s_1):=\phi(m+s_0-s_1)
\]
is shift-invariant and
\[
\partial H(s_0,s_1)
=
\left\{
(\alpha,-\alpha):
\alpha\in\partial\phi(m+s_0-s_1)
\right\},
\]
and every $\alpha$ occurring in this set is nonnegative.

\item[(b)]
Let
\[
R_u:=\nabla_u d(o,u)
\]
be the outward radial unit vector, and define
\[
\eta_\kappa(r,R_0)
:=
\frac{\sinh(\sqrt\kappa R_0)}
{\sinh(\sqrt\kappa r)}.
\]
Then every distance function occurring in $\ell$ is smooth at $u$,
and
\[
\left|
\langle\nabla\ell(u),R_u\rangle
\right|
\le
Q\eta_\kappa(r,R_0)^2
\le
Qe^{-2\sqrt\kappa(r-R_0)},
\]
whereas
\[
\|\nabla\ell(u)\|
\le
2Q\eta_\kappa(r,R_0)
\le
2Qe^{-\sqrt\kappa(r-R_0)}.
\]
In particular,
\[
\langle\nabla\ell(u),R_u\rangle
=
O\!\left(e^{-2\sqrt\kappa(r-R_0)}\right).
\]
These are magnitude estimates only; they do not determine the sign.
When $R_0>0$, either strict sign is possible, depending on the anchor
labeling and configuration.

\item[(c)]
Let $\delta\in T_u\mathbb H_\kappa^d$ (the tangent vector written $z$ in the main text) and put
\[
u^+:=\Exp_u(\delta),
\qquad
r^+:=d(o,u^+),
\]
\[
\delta_r:=\langle\delta,R_u\rangle,
\qquad
\delta_\perp:=\delta-\delta_rR_u.
\]
Introduce
\[
\begin{aligned}
\bar\rho&:=\sqrt\kappa\,r,&
A&:=\sqrt\kappa\,\delta_r,\\
B&:=\sqrt\kappa\,\|\delta_\perp\|,&
S&:=\sqrt{A^2+B^2}
=\sqrt\kappa\,\|\delta\|.
\end{aligned}
\]
Define
\[
\Theta(A,B)
:=
\begin{cases}
\displaystyle
\log\!\left(
\cosh S+\frac{A}{S}\sinh S
\right),&S>0,\\[1ex]
0,&S=0.
\end{cases}
\]
Then
\[
\cosh(\sqrt\kappa\,r^+)
=
\cosh\bar\rho\cosh S
+
\sinh\bar\rho\,\frac{A}{S}\sinh S,
\]
where the second term is interpreted as zero when $S=0$. For $S>0$,
the exact radial-displacement criterion is
\[
\begin{aligned}
r^+>r
&\iff
A>-\frac{S\tanh(S/2)}{\tanh\bar\rho},\\
r^+=r
&\iff
A=-\frac{S\tanh(S/2)}{\tanh\bar\rho},\\
r^+<r
&\iff
A<-\frac{S\tanh(S/2)}{\tanh\bar\rho}.
\end{aligned}
\]
Thus $B>0$ alone does not determine the sign of $r^+-r$.
For every $L\ge0$, if $S\le L$, then
\[
\left|
\sqrt\kappa\,(r^+-r)-\Theta(A,B)
\right|
\le
C_Le^{-2\sqrt\kappa r},
\]
where
\[
C_L:=2e^L\sinh L+1+e^{2L}.
\]
Moreover,
\[
|\Theta(A,B)-\log\cosh B|\le|A|.
\]
Let $\delta$ now be a random element of
$T_u\mathbb H_\kappa^d$ on an auxiliary probability space, and
suppose $S\le L$ almost surely. Then
\[
\left|
\sqrt\kappa\,\mathbb E[r^+-r]
-
\mathbb E[\Theta(A,B)]
\right|
\le
C_Le^{-2\sqrt\kappa r}.
\]
Consequently, the sufficient condition
\[
\mathbb E[\log\cosh B]
>
\mathbb E[|A|]
+
C_Le^{-2\sqrt\kappa r}
\]
implies
\[
\mathbb E[r^+-r]>0.
\]
This condition is sufficient, not necessary. The same inequalities
hold almost surely with each expectation replaced by its conditional
version given any sub-$\sigma$-field with respect to which $u$ and
the anchors are measurable, provided $S\le L$ almost surely.
As $S\to0$, uniformly over the direction $(A,B)/S$,
\[
\Theta(A,B)
=
A+\frac{B^2}{2}-\frac{AB^2}{3}+O(S^4)
=
A+\frac{B^2}{2}+O(S^3).
\]
For any fixed $L>0$, combining this with the finite-radius estimate
gives, as
\[
S=\sqrt\kappa\|\delta\|\to0,
\qquad
\bar\rho=\sqrt\kappa r\to\infty,
\]
the joint expansion
\[
r^+-r
=
\delta_r
+
\frac{\sqrt\kappa}{2}\|\delta_\perp\|^2
+
O(\kappa\|\delta\|^3)
+
O_L\!\left(
\frac{e^{-2\sqrt\kappa r}}{\sqrt\kappa}
\right).
\]
For fixed $r>0$, the local expansion as $S\to0$ is
\[
r^+-r
=
\delta_r
+
\frac{\sqrt\kappa}{2}
\coth(\sqrt\kappa r)\,
\|\delta_\perp\|^2
+
O_{\sqrt\kappa r}(\kappa\|\delta\|^3).
\]
Thus the signed linear radial term and the quadratic transverse term
must be compared.
For example, if
\[
\delta=-\gamma\nabla\ell(u),
\qquad
0<\gamma\le\bar\gamma<\infty,
\]
then
\[
|A|
\le
\sqrt\kappa\,\bar\gamma
Q\eta_\kappa(r,R_0)^2,
\]
and
\[
\log\cosh B
\le
2\kappa\bar\gamma^2
Q^2\eta_\kappa(r,R_0)^2.
\]
Thus the signed radial contribution and the quadratic transverse
term are both
\[
O\!\left(e^{-2\sqrt\kappa(r-R_0)}\right);
\]
part~(b) alone cannot determine their difference.
Finally, define
\[
M
:=
\log\!\left(
1+\sum_{j=1}^ke^{d(v,w_j)}
\right)
\le
\log(1+ke^{2R_0}).
\]
For every $\gamma>0$, the proximal objective
\[
F_\gamma(z)
:=
\ell(z)+\frac1{2\gamma}d^2(z,u)
\]
attains its minimum. No uniqueness is asserted. Every selected
minimizer
\[
y\in\argmin_zF_\gamma(z)
\]
satisfies
\[
d(y,u)\le\sqrt{2\gamma M}.
\]
Assume that
\[
y\notin\{o,v,w_1,\ldots,w_k\}.
\]
This is automatic under the sufficient condition
\[
\sqrt{2\gamma M}<r-R_0.
\]
Then $\ell$ is differentiable at $y$, and first-order optimality gives
\[
h:=\Log_yu=\gamma\nabla\ell(y).
\]
If $\mathcal P_{y\to u}$ denotes parallel transport along the
minimizing geodesic from $y$ to $u$, reversal of this geodesic gives
\[
\Log_uy=-\mathcal P_{y\to u}h.
\]
Put
\[
r_y:=d(o,y),
\qquad
\bar\rho_y:=\sqrt\kappa r_y,
\qquad
R_y:=\nabla_y d(o,y),
\]
\[
A_y:=\sqrt\kappa\langle h,R_y\rangle,
\qquad
B_y:=
\sqrt\kappa
\|h-\langle h,R_y\rangle R_y\|,
\qquad
S_y:=\sqrt\kappa\|h\|.
\]
At every such smooth endpoint,
\[
\|\nabla\ell(y)\|\le2,
\qquad
S_y\le2\sqrt\kappa\,\gamma.
\]
If $S_y>0$, the exact proximal radial-displacement criterion is
\[
\begin{aligned}
r_y<r
&\iff
A_y>
-\frac{S_y\tanh(S_y/2)}{\tanh\bar\rho_y},\\
r_y=r
&\iff
A_y=
-\frac{S_y\tanh(S_y/2)}{\tanh\bar\rho_y},\\
r_y>r
&\iff
A_y<
-\frac{S_y\tanh(S_y/2)}{\tanh\bar\rho_y}.
\end{aligned}
\]
If $S_y\le L$, then
\[
\left|
\sqrt\kappa\,(r_y-r)+\Theta(A_y,B_y)
\right|
\le
C_Le^{-2\sqrt\kappa r_y},
\]
and hence
\[
\sqrt\kappa\,(r_y-r)
\le
|A_y|-\log\cosh B_y
+
C_Le^{-2\sqrt\kappa r_y}.
\]
Therefore
\[
\log\cosh B_y
>
|A_y|+C_Le^{-2\sqrt\kappa r_y}
\]
is sufficient for the proximal update to be inward. In particular,
if $A_y=0$ and $B_y>0$, then
\[
d(o,y)<d(o,u)
\]
exactly, without an asymptotic approximation.
When parameterized by the reverse endpoint displacement
$h=\Log_yu$, the proximal radial increment satisfies
\[
\sqrt\kappa\,(r_y-r)
=
-\Theta(A_y,B_y)
+
O_L(e^{-2\sqrt\kappa r_y}).
\]
The change of sign comes from using the reverse displacement based at
$y$; the base point and radial frame also differ from those in the
forward formula at $u$. In particular, a proximal step whose endpoint
gradient is tangential and nonzero is strictly inward, not outward.

\end{enumerate}

\end{proposition}

\begin{proof}
For part~(a), direct differentiation gives
\[
\partial_0L(\mathbf s)=1-\pi_0(\mathbf s),
\qquad
\partial_jL(\mathbf s)=-\pi_j(\mathbf s).
\]
Since
\[
\sum_{i=0}^k\pi_i(\mathbf s)=1,
\]
the balance and absolute-value identities follow. Multiplication of
every exponential by the common factor $e^{-t}$ proves invariance of
$L$ and every $\pi_i$.
Because $T\mathbf1=0$, the general shift invariance is immediate. At
a differentiability point, the chain rule gives
\[
\nabla G(\mathbf s)=T^\top\nabla g(T\mathbf s).
\]
If
\[
a_j:=\partial_jg(T\mathbf s),
\]
then
\[
-\sum_ja_j=\sum_j|a_j|
\iff
\sum_j(a_j+|a_j|)=0
\iff
a_j\le0\quad\text{for every }j.
\]
For the convex assertion, suppose first that
$q\in\partial g(T\mathbf s)$. For every $\mathbf s'$,
\[
\begin{aligned}
G(\mathbf s')
&\ge
G(\mathbf s)
+\langle q,T(\mathbf s'-\mathbf s)\rangle\\
&=
G(\mathbf s)
+\langle T^\top q,\mathbf s'-\mathbf s\rangle.
\end{aligned}
\]
Therefore
\[
T^\top q\in\partial G(\mathbf s).
\]
Conversely, suppose that
\[
\zeta\in\partial G(\mathbf s).
\]
Since $G$ is constant on $\mathbf s+\ker T$, applying the
subgradient inequality in both directions along each vector in
$\ker T$ gives
\[
\zeta\perp\ker T.
\]
Hence
\[
\zeta\in(\ker T)^\perp=\operatorname{ran}(T^\top),
\]
so $\zeta=T^\top q$ for a unique $q\in\mathbb R^k$. Given
$z\in\mathbb R^k$, surjectivity of $T$ gives
$\mathbf s'\in\mathbb R^{k+1}$ such that $T\mathbf s'=z$. Thus
\[
\begin{aligned}
g(z)=G(\mathbf s')
&\ge
G(\mathbf s)
+\langle T^\top q,\mathbf s'-\mathbf s\rangle\\
&=
g(T\mathbf s)+\langle q,z-T\mathbf s\rangle.
\end{aligned}
\]
Therefore
\[
q\in\partial g(T\mathbf s),
\]
which proves the subdifferential equality. Applying the same argument
to the affine map
\[
(s_0,s_1)\longmapsto m+s_0-s_1
\]
proves the formula for $\partial H$. Convexity and monotonicity of $\phi$ imply
\[
\partial\phi(s)\subseteq[0,\infty).
\]
For part~(b), $r>R_0$ implies that $u$ is distinct from every anchor,
so all the anchor-distance functions are smooth at $u$. For an anchor
$a\in\{v,w_1,\ldots,w_k\}$, put
\[
s_a:=d(o,a),
\qquad
D_a:=d(u,a),
\qquad
e_a:=\frac{\Log_ua}{D_a},
\qquad
e_o:=\frac{\Log_uo}{r},
\]
and let $\alpha_a$ be the angle between $e_a$ and $e_o$. In a
nondegenerate triangle $(o,u,a)$, the cosine law gives
\[
\cos\alpha_a
=
\frac{
\cosh(\sqrt\kappa r)\cosh(\sqrt\kappa D_a)
-\cosh(\sqrt\kappa s_a)
}{
\sinh(\sqrt\kappa r)\sinh(\sqrt\kappa D_a)
}>0,
\]
because $s_a\le R_0<r$. Hence
\[
0\le\alpha_a<\frac{\pi}{2}.
\]
The same conclusion is immediate in the degenerate case, in which
$\sin\alpha_a=0$. In the nondegenerate case, let $\beta_a$ be the
angle at $a$. The hyperbolic sine law gives
\[
\sin\alpha_a
=
\frac{\sinh(\sqrt\kappa s_a)}
{\sinh(\sqrt\kappa r)}
\sin\beta_a
\le
\eta_\kappa(r,R_0).
\]
Consequently,
\[
0\le1-\cos\alpha_a
=
\frac{\sin^2\alpha_a}{1+\cos\alpha_a}
\le
\eta_\kappa(r,R_0)^2.
\]
Since
\[
\nabla_ud(u,a)=-e_a,
\qquad
R_u=-e_o,
\]
we obtain
\[
\nabla\ell(u)
=
-Qe_v+\sum_{j=1}^kp_je_{w_j}
=
\sum_{j=1}^kp_j(e_{w_j}-e_v).
\]
Therefore
\[
\begin{aligned}
\langle\nabla\ell(u),R_u\rangle
&=
Q\cos\alpha_v
-
\sum_{j=1}^kp_j\cos\alpha_{w_j}\\
&=
\sum_{j=1}^kp_j(1-\cos\alpha_{w_j})
-
Q(1-\cos\alpha_v).
\end{aligned}
\]
Each of the last two nonnegative terms lies in
\[
[0,Q\eta_\kappa(r,R_0)^2].
\]
Their difference therefore has absolute value at most
$Q\eta_\kappa(r,R_0)^2$.
The sign is undetermined. If $R_0=0$, all anchors equal
$o$ and the radial component is zero. If $R_0>0$, choose
$a\in B(o,R_0)$ satisfying
\[
0<d(o,a)<R_0
\]
and not lying on the complete geodesic through $o$ and $u$. For
$k=1$, taking $v=o$ and $w_1=a$ gives
\[
\langle\nabla\ell(u),R_u\rangle
=
p_1(1-\cos\alpha_a)>0,
\]
whereas taking $v=a$ and $w_1=o$ gives
\[
\langle\nabla\ell(u),R_u\rangle
=
-p_1(1-\cos\alpha_a)<0.
\]
Furthermore,
\[
\angle(e_{w_j},e_v)
\le
\alpha_{w_j}+\alpha_v
\le
2\arcsin\eta_\kappa(r,R_0).
\]
Hence
\[
\|e_{w_j}-e_v\|^2
=
4\sin^2\!\left(
\frac{\angle(e_{w_j},e_v)}2
\right)
\le
4\eta_\kappa(r,R_0)^2.
\]
It follows that
\[
\|\nabla\ell(u)\|
\le
\sum_{j=1}^kp_j\|e_{w_j}-e_v\|
\le
2Q\eta_\kappa(r,R_0).
\]
Finally, writing
\[
a_0:=\sqrt\kappa R_0,
\qquad
t:=\sqrt\kappa(r-R_0)>0,
\]
we have
\[
\begin{aligned}
\eta_\kappa(r,R_0)
&=
\frac{\sinh(a_0)}{\sinh(a_0+t)}\\
&=
e^{-t}
\frac{1-e^{-2a_0}}{1-e^{-2(a_0+t)}}
\le e^{-t},
\end{aligned}
\]
which proves both exponential estimates.
For part~(c), let $\vartheta$ be the angle at $u$ between the
directions from $u$ to $o$ and from $u$ to $u^+$. Since the first
direction is $-R_u$,
\[
\cos\vartheta
=
-\frac{\delta_r}{\|\delta\|}
=
-\frac{A}{S}
\qquad(S>0).
\]
The hyperbolic cosine law therefore gives
\[
\cosh(\sqrt\kappa r^+)
=
\cosh\bar\rho\cosh S
+
\sinh\bar\rho\frac{A}{S}\sinh S.
\]
Because $\cosh$ is strictly increasing on $[0,\infty)$,
\[
r^+>r
\iff
\cosh S+\tanh\bar\rho\,\frac{A}{S}\sinh S>1.
\]
Using
\[
\frac{\cosh S-1}{\sinh S}=\tanh(S/2)
\]
proves all three cases of the exact criterion.
For the finite-radius estimate, set
\[
F:=\cosh S+\frac{A}{S}\sinh S,
\qquad
H_{\bar\rho}:=
\cosh S+\tanh\bar\rho\,\frac{A}{S}\sinh S.
\]
When $S=0$, the desired estimate is immediate, so assume $S>0$.
Since $|A|/S\le1$,
\[
F\ge e^{-S},
\qquad
H_{\bar\rho}\ge e^{-S}.
\]
The cosine-law identity becomes
\[
\cosh(\sqrt\kappa r^+)=\cosh\bar\rho\,H_{\bar\rho}.
\]
Consequently,
\[
\sqrt\kappa(r^+-r)
=
\log H_{\bar\rho}
+
\log
\frac{1+e^{-2\bar\rho}}
{1+e^{-2\sqrt\kappa r^+}}.
\]
If $S\le L$, then
\[
\begin{aligned}
|H_{\bar\rho}-F|
&\le
(1-\tanh\bar\rho)\sinh S\\
&\le
2e^{-2\bar\rho}\sinh L.
\end{aligned}
\]
Since $F,H_{\bar\rho}\ge e^{-L}$, the mean-value theorem gives
\[
|\log H_{\bar\rho}-\log F|
\le
2e^L\sinh L\,e^{-2\bar\rho}.
\]
The triangle inequality gives
\[
\sqrt\kappa r^+\ge\bar\rho-S\ge\bar\rho-L.
\]
Therefore
\[
\begin{aligned}
\left|
\log
\frac{1+e^{-2\bar\rho}}
{1+e^{-2\sqrt\kappa r^+}}
\right|
&\le
e^{-2\bar\rho}+e^{-2\sqrt\kappa r^+}\\
&\le
(1+e^{2L})e^{-2\bar\rho}.
\end{aligned}
\]
Combining the last two estimates proves the bound with $C_L$.
It remains to compare $\Theta$ with $\log\cosh B$. If $B=0$, then
\[
\Theta(A,0)=A,
\]
so the desired inequality is immediate. Suppose $B>0$. Hold $B$
fixed, and put
\[
q:=\frac{A}{S},
\qquad
t:=\tanh S.
\]
Direct differentiation gives
\[
\partial_A\Theta(A,B)
=
\frac{q^2+qt+(1-q^2)t/S}{1+qt}.
\]
The denominator is strictly positive, and
\[
1-\partial_A\Theta
=
\frac{(1-q^2)(1-t/S)}{1+qt}
\ge0,
\]
whereas
\[
1+\partial_A\Theta
=
\frac{
(q+t)^2+(1-t^2)+(1-q^2)t/S
}{1+qt}
\ge0.
\]
Thus
\[
|\partial_A\Theta(A,B)|\le1.
\]
Since
\[
\Theta(0,B)=\log\cosh B,
\]
integration from $0$ to $A$ yields
\[
|\Theta(A,B)-\log\cosh B|\le|A|.
\]
Taking expectations in the pointwise error bound proves the
two-sided expectation estimate. Conditional versions follow by
applying conditional expectation to the same pointwise inequality.
For the expansion, the power series of $\sinh$ and $\cosh$ give
\[
\cosh S+\frac{A}{S}\sinh S
=
1+A+\frac{S^2}{2}+\frac{AS^2}{6}+O(S^4).
\]
Expanding the logarithm and using $S^2=A^2+B^2$ yields
\[
\Theta(A,B)
=
A+\frac{B^2}{2}-\frac{AB^2}{3}+O(S^4).
\]
Division by $\sqrt\kappa$ and the finite-radius estimate give the
joint expansion.
For the fixed-radius expansion, put
\[
\Delta:=\sqrt\kappa(r^+-r).
\]
The triangle inequality gives $\Delta=O(S)$. Expanding the exact
cosine-law identity through second order gives
\[
\sinh\bar\rho\,\Delta
+
\frac12\cosh\bar\rho\,\Delta^2
=
\sinh\bar\rho\,A
+
\frac12\cosh\bar\rho\,S^2
+
O_{\bar\rho}(S^3).
\]
It follows first that
\[
\Delta=A+O(S^2).
\]
Substitution into the quadratic term then gives
\[
\Delta
=
A+\frac12\coth\bar\rho\,B^2+O_{\bar\rho}(S^3),
\]
which proves the fixed-radius expansion.
For the gradient-step bounds, part~(b) gives
\[
|A|
=
\sqrt\kappa\,\gamma
|\langle\nabla\ell(u),R_u\rangle|
\le
\sqrt\kappa\,\bar\gamma
Q\eta_\kappa(r,R_0)^2
\]
and
\[
B
\le
\sqrt\kappa\,\gamma\|\nabla\ell(u)\|
\le
2\sqrt\kappa\,\bar\gamma
Q\eta_\kappa(r,R_0).
\]
Since
\[
\log\cosh t\le\frac{t^2}{2}
\qquad(t\ge0),
\]
the claimed bound for $\log\cosh B$ follows.
It remains to prove the proximal assertions. The identity
\[
\ell(z)
=
\log\!\left(
1+\sum_{j=1}^ke^{d(z,v)-d(z,w_j)}
\right)
\]
and the triangle inequality give
\[
0\le\ell(z)
\le
\log\!\left(
1+\sum_{j=1}^ke^{d(v,w_j)}
\right)
=M.
\]
Hence $F_\gamma$ is continuous and coercive. Finite-dimensional
hyperbolic space is proper, so $F_\gamma$ attains its minimum. If
$y$ is any minimizer, comparison with $u$ gives
\[
\frac{d^2(y,u)}{2\gamma}
\le
\ell(u)-\ell(y)
\le M.
\]
This proves
\[
d(y,u)\le\sqrt{2\gamma M}.
\]
Under the displayed small-step condition,
\[
d(o,y)
\ge
r-d(y,u)
>R_0,
\]
so $y$ is neither $o$ nor an anchor. At such a smooth minimizer,
\[
\begin{aligned}
0
&=
\nabla\ell(y)
+
\frac1\gamma
\nabla_y\!\left(\frac12d^2(y,u)\right)\\
&=
\nabla\ell(y)
-
\frac1\gamma\Log_yu.
\end{aligned}
\]
Thus
\[
h=\Log_yu=\gamma\nabla\ell(y).
\]
Writing $p_{i,y}$ for the softmax weights computed from the distances
at $y$, the same direct gradient calculation gives
\[
\|\nabla\ell(y)\|
\le
(1-p_{0,y})+\sum_{j=1}^kp_{j,y}
=
2(1-p_{0,y})
\le2.
\]
Therefore
\[
S_y\le2\sqrt\kappa\,\gamma.
\]
The exact proximal criterion is the preceding exact forward criterion
applied with base point $y$, initial radius $r_y$, endpoint radius
$r$, and displacement $h=\Log_yu$. Applying the finite-radius
estimate with the same substitutions gives
\[
\left|
\sqrt\kappa(r-r_y)-\Theta(A_y,B_y)
\right|
\le
C_Le^{-2\sqrt\kappa r_y}.
\]
This is equivalent to
\[
\left|
\sqrt\kappa(r_y-r)+\Theta(A_y,B_y)
\right|
\le
C_Le^{-2\sqrt\kappa r_y}.
\]
The comparison with $\log\cosh B_y$ gives the stated sufficient
inward condition. Finally, when $A_y=0$ and $B_y>0$, the exact cosine
law reduces to
\[
\cosh(\sqrt\kappa r)
=
\cosh(\sqrt\kappa r_y)\cosh B_y
>
\cosh(\sqrt\kappa r_y),
\]
and hence $r_y<r$.

\end{proof}

\begin{remark}[Explicit counterexample to universal outward drift]
\label{rem:softmax-inward-counterexample}
Work in $\mathbb H_1^2$. Let $v=o$, fix $\varrho>0$, and let $w$ lie
at distance $\varrho$ from $o$ on a geodesic through $o$ orthogonal
to the geodesic ray from $o$ through $u$. Choose
\[
r:=d(o,u)
>
\max\left\{
\operatorname{artanh}(1/2),
\varrho+\sqrt{2\varrho}
\right\}.
\]
Put
\[
D:=d(u,w).
\]
The right-triangle identity gives
\[
\cosh D=\cosh r\cosh\varrho,
\qquad
D>r,
\]
and hence, for $k=1$,
\[
p:=p_1=\frac1{1+e^{D-r}}<\frac12.
\]
Let $\alpha\in(0,\pi/2)$ be the angle at $u$ between the directions
toward $o$ and $w$. Then
\[
\nabla\ell(u)=p(e_w-e_o),
\qquad
e_o:=\frac{\Log_uo}{r},
\qquad
e_w:=\frac{\Log_uw}{D}.
\]
For the explicit unit-step update
\[
\delta:=-\nabla\ell(u),
\]
one has
\[
\delta_r=-p(1-\cos\alpha)<0,
\qquad
\|\delta_\perp\|=p\sin\alpha>0.
\]
Set
\[
q:=\sin(\alpha/2).
\]
Then
\[
\|\delta\|=2pq<1,
\]
and the exact cosine law gives
\[
\frac{\cosh r^+}{\cosh r}
=
\cosh(2pq)-q\tanh r\,\sinh(2pq).
\]
Moreover,
\[
\frac{\cosh r^+}{\cosh r}-1
=
2\sinh(pq)\cosh(pq)
\left\{
\tanh(pq)-q\tanh r
\right\}.
\]
Since
\[
p<\frac12<\tanh r,
\]
we have
\[
\tanh(pq)<pq<q\tanh r.
\]
Therefore
\[
r^+<r
\]
even though $\delta_\perp\ne0$. Because $\|\delta\|<1$, clipping the
step length at $1$ does not alter this update.
The same fixed configuration gives an exact-prox counterexample with
$\gamma=1$. Let
\[
y\in\argmin_z
\left\{
\ell(z)+\frac12d^2(z,u)
\right\}
\]
be any selected minimizer. Here
\[
\ell(z)
=
\log\!\left(
1+e^{d(z,o)-d(z,w)}
\right).
\]
The reverse triangle inequality gives
\[
|d(z,o)-d(z,w)|\le\varrho.
\]
The oscillation of $a\mapsto\log(1+e^a)$ on
$[-\varrho,\varrho]$ is exactly $\varrho$. Comparison of the
proximal objective at $y$ and $u$ therefore gives
\[
d(y,u)\le\sqrt{2\varrho}.
\]
Our choice of $r$ implies
\[
d(o,y)
\ge
r-d(y,u)
>\varrho,
\]
so $y$ is outside the anchor ball and $\ell$ is smooth at $y$.
Let $\beta\in[0,\pi/2)$ be the angle at $y$ between the directions
toward $o$ and $w$, and let $p_y$ be the corresponding negative-anchor
softmax weight. Define
\[
e_o^y:=\frac{\Log_yo}{d(y,o)},
\qquad
e_w^y:=\frac{\Log_yw}{d(y,w)}.
\]
The stated range of $\beta$ also follows from
\[
\cos\beta
=
\frac{
\cosh d(y,o)\cosh d(y,w)-\cosh\varrho
}{
\sinh d(y,o)\sinh d(y,w)
}>0,
\]
because $d(y,o)>\varrho$. First-order optimality gives
\[
h:=\Log_yu
=
\nabla\ell(y)
=
p_y(e_w^y-e_o^y).
\]
Here
\[
R_y:=-e_o^y
\]
is the outward radial unit vector at $y$. If $\beta=0$, then
$\nabla\ell(y)=0$, whence $h=0$ and $y=u$. This is impossible because
the angle at $u$ is $\alpha>0$ and $\nabla\ell(u)\ne0$. Hence
$\beta>0$, and
\[
\langle h,R_y\rangle
=
p_y(1-\cos\beta)>0,
\]
while
\[
\|h-\langle h,R_y\rangle R_y\|
=
p_y\sin\beta>0.
\]
The exact cosine law for the displacement $h$ from $y$ to $u$ gives
\[
\begin{aligned}
\cosh r
&=
\cosh d(o,y)\cosh\|h\|\\
&\quad+
\sinh d(o,y)
\frac{\langle h,R_y\rangle}{\|h\|}
\sinh\|h\|\\
&>
\cosh d(o,y).
\end{aligned}
\]
Thus
\[
d(o,y)<d(o,u).
\]
Moreover, the actual displacement $\Log_uy$ has a nonzero component
orthogonal to $R_u$. Otherwise the geodesic segment from $u$ to $y$
would lie on the radial geodesic through $o$, so its reverse tangent
$h=\Log_yu$ would be parallel to $R_y$, contradicting the positive
transverse norm above.
The example is deterministic, so it also refutes a universal positive
expected-drift claim. Since $r$ can be arbitrarily large, explicit,
clipped, and exact-prox updates with a nonzero tangential component
can all move inward at arbitrarily large starting radii.

\end{remark}

\section{Term order (Proposition~\ref{prop:order}): full statements and proofs}
\label{app:order}

The first proposition treats one moving endpoint against fixed anchors and gives exact second-order signs in the collinear model; Corollary~\ref{cor:pair-farfield} in Appendix~\ref{app:invariant} quantifies the far-field error; the second proposition treats the two-endpoint blocks that the experiments run and shows that there the sign depends on the weights. Corollary~\ref{cor:equal-weights} evaluates the two-endpoint formulas for equal repulsive weights.

\begin{proposition}
[Ordered fixed-anchor one-endpoint proximal composition]
\label{prop:term-order-corrected}
Let \(\mathcal M=\mathbb H_\kappa^d\), where \(d\ge2\) and \(\kappa>0\).
Fix \(o\in \mathcal M\) and \(u\neq o\), and put
\[
\rho(x):=d(o,x),\qquad
r:=\rho(u),\qquad
e:=\nabla\rho(u).
\]
Let \(k\ge1\), let \(x_0,\ldots,x_k\in \mathcal M\), and assume
\(x_a\neq u\) for every \(a\). Write
\[
D_a(x):=d(x,x_a),\qquad
D_a:=D_a(u),\qquad
n_a:=\nabla D_a(u).
\]
Thus \(n_a\) is the unit vector at \(u\) pointing away from \(x_a\).
For \(0\le a\le k\), let
\(f_a:[0,\infty)\to\mathbb R\) be lower semicontinuous and bounded
below, and suppose that \(f_a\) is \(C^3\) on an open interval
containing \(D_a\). Set
\[
F_a:=f_a\circ D_a
\]
and use the convention
\[
\prox_{\gamma F_a}(y)
:=
\argmin_{z\in \mathcal M}
\left\{
F_a(z)+\frac{1}{2\gamma}d(y,z)^2
\right\}.
\]
Assume
\[
f_0'(D_0)=g_0,\qquad
f_0''(D_0)=a_0,
\]
and, for \(1\le j\le k\),
\[
f_j'(D_j)=-g_j,\qquad
f_j''(D_j)=r_j,
\]
where
\[
g_0,g_j,a_0,r_j\ge0.
\]
If \(g_j>0\), then \(f_j'<0\) on a neighborhood of \(D_j\), and
therefore
\[
r_j=-(|f_j'|)'(D_j).
\]
No such absolute-value identity is asserted when \(g_j=0\).
Identify Hessians with self-adjoint endomorphisms of \(T_uM\).
For \(v,w,z\in T_uM\), write
\[
(v\otimes w)z:=\langle w,z\rangle v.
\]
Define
\[
\varkappa_a:=\sqrt\kappa\coth(\sqrt\kappa D_a).
\]
Then
\begin{align*}
H_0:=\nabla^2F_0(u)
&=
a_0n_0\otimes n_0
+g_0\varkappa_0(I-n_0\otimes n_0),\\
H_j:=\nabla^2F_j(u)
&=
r_jn_j\otimes n_j
-g_j\varkappa_j(I-n_j\otimes n_j),
\qquad 1\le j\le k.
\end{align*}
For an ordering
\(\pi=(\pi_1,\ldots,\pi_{k+1})\) of
\(\{0,1,\ldots,k\}\), define
\[
z_0^\pi:=u,\qquad
z_\ell^\pi
:=
\prox_{\gamma F_{\pi_\ell}}(z_{\ell-1}^\pi),
\qquad 1\le\ell\le k+1.
\]
For every ordering \(\pi\), these global proximal minimizers exist
and are unique for all sufficiently small \(\gamma>0\).
Let
\[
\xi_\ell^\pi:=\Log_u z_\ell^\pi,\qquad
\mathcal G_0:=g_0n_0,\qquad
\mathcal G_j:=-g_jn_j,
\]
and
\[
S_0^\pi:=0,\qquad
S_\ell^\pi:=\sum_{q=1}^{\ell}\mathcal G_{\pi_q}.
\]
Then, as \(\gamma\downarrow0\),
\begin{equation}
\xi_{k+1}^\pi
=
-\gamma\sum_{a=0}^k\mathcal G_a
+\gamma^2
\sum_{\ell=1}^{k+1}H_{\pi_\ell}S_\ell^\pi
+O(\gamma^3).
\label{eq:one-endpoint-composition}
\end{equation}
The remainder is in \(T_uM\). With \(k\) and the configuration fixed,
it may be chosen uniformly over all orderings.
Moreover, with
\[
P_{e^\perp}:=I-e\otimes e,
\]
one has
\begin{equation}
\rho(z_{k+1}^\pi)-r
=
\langle e,\xi_{k+1}^\pi\rangle
+\frac{\sqrt\kappa\coth(\sqrt\kappa r)}{2}
\|P_{e^\perp}\xi_{k+1}^\pi\|^2
+O(\|\xi_{k+1}^\pi\|^3).
\label{eq:radius-taylor}
\end{equation}
Now assume the scalar balance condition
\[
g_0=\sum_{j=1}^kg_j,
\]
retain the repulsion order \(1,\ldots,k\), and put
\[
P_j:=\sum_{i=1}^jg_in_i,\qquad
V:=P_k-g_0n_0.
\]
For
\[
\pi_L:=(1,\ldots,k,0),\qquad
\pi_F:=(0,1,\ldots,k),
\]
define
\begin{align*}
B_L
&:=
-\sum_{j=1}^kH_jP_j
+H_0(g_0n_0-P_k),\\
B_F
&:=
H_0(g_0n_0)
+\sum_{j=1}^kH_j(g_0n_0-P_j),
\end{align*}
and let
\[
z^L:=z_{k+1}^{\pi_L},\qquad
z^F:=z_{k+1}^{\pi_F}.
\]
Then
\begin{align}
\rho(z^L)-r
&=
\gamma\langle e,V\rangle
+\gamma^2\left\{
\langle e,B_L\rangle
+\frac{\sqrt\kappa\coth(\sqrt\kappa r)}{2}
\|P_{e^\perp}V\|^2
\right\}
+O(\gamma^3),
\label{eq:radius-last}\\
\rho(z^F)-r
&=
\gamma\langle e,V\rangle
+\gamma^2\left\{
\langle e,B_F\rangle
+\frac{\sqrt\kappa\coth(\sqrt\kappa r)}{2}
\|P_{e^\perp}V\|^2
\right\}
+O(\gamma^3).
\label{eq:radius-first}
\end{align}
If
\[
n_a=e,\qquad 0\le a\le k,
\]
define
\[
A_L
:=
\sum_{j=1}^kr_j\sum_{i=1}^jg_i,
\qquad
A_F
:=
a_0g_0+\sum_{j=1}^kr_j\sum_{i=j+1}^kg_i.
\]
Then
\begin{align}
\rho(z^L)-r
&=
-\gamma^2A_L+O(\gamma^3),
\label{eq:collinear-last}\\
\rho(z^F)-r
&=
\gamma^2A_F+O(\gamma^3).
\label{eq:collinear-first}
\end{align}
Consequently, \(A_L>0\) implies
\[
\rho(z^L)<r
\]
for every sufficiently small \(\gamma>0\), whereas \(A_F>0\)
implies
\[
\rho(z^F)>r
\]
for every sufficiently small \(\gamma>0\). If the corresponding
coefficient is zero, the second-order expansion implies no strict
sign.

\end{proposition}

\begin{proof}
We first establish existence, localization, and uniqueness of all
proximal points. Choose \(R>0\) so small that
\[
\overline U:=\overline B(u,2R)
\]
is disjoint from \(o,x_0,\ldots,x_k\) and, for every \(a\),
\(D_a(\overline U)\) is contained in the interval on which \(f_a\)
is \(C^3\). Put
\[
U_0:=B(u,R)
\]
and define
\[
m_a:=\inf_MF_a>-\infty,
\]
\[
A
:=
\max_{0\le a\le k}
\left\{
\sup_{\overline U_0}F_a-m_a
\right\}
<\infty,
\]
\[
C
:=
\max_{0\le a\le k}
\sup_{\overline U}\|\nabla F_a\|
<\infty
\]
and
\[
L
:=
\max_{0\le a\le k}
\sup_{x\in\overline U}
\max\left\{
0,-\lambda_{\min}\bigl(\nabla^2F_a(x)\bigr)
\right\}
<\infty.
\]
For \(y\in \mathcal M\), let
\[
J_{a,\gamma,y}(z)
:=
F_a(z)+\frac{1}{2\gamma}d(y,z)^2.
\]
Since
\[
J_{a,\gamma,y}(z)
\ge
m_a+\frac{1}{2\gamma}d(y,z)^2,
\]
the objective is lower semicontinuous and coercive. Finite-dimensional
hyperbolic space is proper, so \(J_{a,\gamma,y}\) attains its global
minimum.
Let \(y\in U_0\), and let \(z\) be any global minimizer. Comparison
with \(z=y\) gives
\[
\frac{1}{2\gamma}d(y,z)^2
\le
F_a(y)-F_a(z)
\le
F_a(y)-m_a
\le A.
\]
If
\[
2\gamma A<R^2,
\]
then \(d(y,z)<R\), and hence
\[
d(u,z)\le d(u,y)+d(y,z)<2R.
\]
Thus every global minimizer belongs to the geodesically convex ball
\(U=B(u,2R)\).
On \(U\),
\[
\nabla^2F_a\succeq-LI.
\]
Hessian comparison on a Hadamard manifold gives
\[
\nabla_z^2\left(\frac12d(y,z)^2\right)\succeq I.
\]
Consequently,
\[
\nabla^2J_{a,\gamma,y}
\succeq
(\gamma^{-1}-L)I
\qquad\text{on }U.
\]
If \(\gamma L<1\), the restriction of \(J_{a,\gamma,y}\) to \(U\)
is strongly geodesically convex. Since every global minimizer lies
in \(U\), the global minimizer is unique.
The minimizer lies in the smooth region, so stationarity gives
\[
\Log_zy=\gamma\nabla F_a(z),
\]
and therefore
\[
d(y,z)
=
\gamma\|\nabla F_a(z)\|
\le\gamma C.
\]
Choose \(\gamma\) still smaller so that
\[
(k+1)\gamma C<R.
\]
Beginning with \(z_0^\pi=u\), induction gives
\[
d(u,z_\ell^\pi)
\le
\sum_{q=1}^{\ell}
d(z_{q-1}^\pi,z_q^\pi)
\le
\ell\gamma C<R,
\qquad 1\le\ell\le k+1.
\]
Thus every proximal center belongs to \(U_0\), and the preceding
existence, localization, uniqueness, and stationarity argument
applies at every substep, independently of the ordering. Compactness
of \(\overline U\) makes all derivative and Taylor bounds below
uniform over the finitely many terms, substeps, and orderings.
Let \(\mathsf P_{x\to y}\) denote parallel transport along the unique
geodesic from \(x\) to \(y\). For a single smooth term \(\phi\), put
\[
z=\prox_{\gamma\phi}(y),\qquad
h:=\Log_yz.
\]
Because
\[
\nabla_z\left(\frac12d(y,z)^2\right)=-\Log_zy,
\]
proximal stationarity and transport back to \(T_yM\) give
\[
\Log_zy=\gamma\nabla\phi(z),
\qquad
h=-\gamma\mathsf P_{z\to y}\nabla\phi(z).
\]
Covariant Taylor expansion along the geodesic from \(y\) to \(z\)
gives
\[
\mathsf P_{z\to y}\nabla\phi(z)
=
\nabla\phi(y)+\nabla^2\phi(y)h+O(\|h\|^2).
\]
Since \(h=O(\gamma)\),
\[
\bigl(I+\gamma\nabla^2\phi(y)\bigr)h
=
-\gamma\nabla\phi(y)+O(\gamma^3).
\]
Expanding the inverse therefore yields
\begin{equation}
h
=
-\gamma\nabla\phi(y)
+\gamma^2\nabla^2\phi(y)\nabla\phi(y)
+O(\gamma^3).
\label{eq:one-step-prox}
\end{equation}
We next justify the composition of the increments. For small
\(v,w\in T_uM\), define the double-exponential map
\[
\mathcal D_u(v,w)
:=
\Log_u\left(
\Exp_{\Exp_uv}
\bigl(\mathsf P_{u\to\Exp_uv}w\bigr)
\right).
\]
In normal coordinates at \(u\), the Christoffel symbols satisfy
\[
\Gamma(0)=0,\qquad
\Gamma(x)=O(\|x\|).
\]
Let \(y=\Exp_uv\), and let
\[
h_{\rm nc}
:=
(d\Log_u)_y\bigl(\mathsf P_{u\to y}w\bigr)
\]
be the normal-coordinate representation of the transported vector.
The parallel-transport equation gives
\[
h_{\rm nc}
=
w+O(\|v\|^2\|w\|),
\]
whereas the geodesic equation gives
\[
\mathcal D_u(v,w)
=
v+h_{\rm nc}
+O(\|v\|\|w\|^2+\|w\|^3).
\]
Consequently, on a fixed neighborhood of \((0,0)\),
\begin{equation}
\|\mathcal D_u(v,w)-v-w\|
\le
C_{\rm de}\|v\|\|w\|(\|v\|+\|w\|).
\label{eq:double-exponential-bound}
\end{equation}
Thus the double-exponential map has no term of total degree two;
its first connection-curvature correction has total degree three.
Put
\[
h_\ell
:=
\Log_{z_{\ell-1}^\pi}z_\ell^\pi,
\qquad
\overline h_\ell
:=
\mathsf P_{z_{\ell-1}^\pi\to u}h_\ell.
\]
If \(y=\Exp_u\xi\), then
\[
\Log_u(\Exp_yh)
=
\mathcal D_u
\bigl(\xi,\mathsf P_{y\to u}h\bigr).
\]
Hence, whenever \(\xi,h=O(\gamma)\),
\begin{equation}
\Log_u(\Exp_yh)
=
\xi+\mathsf P_{y\to u}h+O(\gamma^3).
\label{eq:normal-composition}
\end{equation}
Let \(a=\pi_\ell\). Covariant Taylor expansion from \(u\) to
\(z_{\ell-1}^\pi\) gives
\begin{align*}
\mathsf P_{z_{\ell-1}^\pi\to u}
\nabla F_a(z_{\ell-1}^\pi)
&=
\mathcal G_a+H_a\xi_{\ell-1}^\pi
+O(\|\xi_{\ell-1}^\pi\|^2),\\
\mathsf P_{z_{\ell-1}^\pi\to u}
\nabla^2F_a(z_{\ell-1}^\pi)
\mathsf P_{u\to z_{\ell-1}^\pi}
&=
H_a+O(\|\xi_{\ell-1}^\pi\|).
\end{align*}
Together with \eqref{eq:one-step-prox}, this gives
\[
\overline h_\ell
=
-\gamma\mathcal G_a
-\gamma H_a\xi_{\ell-1}^\pi
+\gamma^2H_a\mathcal G_a
+O(\gamma^3).
\]
Using \eqref{eq:normal-composition}, we obtain
\begin{equation}
\xi_\ell^\pi
=
\xi_{\ell-1}^\pi
-\gamma\mathcal G_{\pi_\ell}
-\gamma H_{\pi_\ell}\xi_{\ell-1}^\pi
+\gamma^2H_{\pi_\ell}\mathcal G_{\pi_\ell}
+O(\gamma^3).
\label{eq:coordinate-recurrence}
\end{equation}
A first induction gives
\[
\xi_{\ell-1}^\pi
=
-\gamma S_{\ell-1}^\pi+O(\gamma^2).
\]
Substitution in \eqref{eq:coordinate-recurrence}, followed by a
second induction, gives
\[
\xi_\ell^\pi
=
-\gamma S_\ell^\pi
+\gamma^2\sum_{m=1}^{\ell}
H_{\pi_m}S_m^\pi
+O(\gamma^3).
\]
Taking \(\ell=k+1\) proves
\eqref{eq:one-endpoint-composition}.
In curvature \(-\kappa\), the distance-Hessian identity is
\[
\nabla^2D_a(u)
=
\varkappa_a(I-n_a\otimes n_a).
\]
The chain rule gives the displayed formulas for \(H_0,H_j\).
Likewise,
\[
\nabla^2\rho(u)
=
\sqrt\kappa\coth(\sqrt\kappa r)
(I-e\otimes e).
\]
Third-order Taylor expansion of \(\rho(\Exp_u\xi)\) therefore gives
\[
\rho(\Exp_u\xi)-r
=
\langle e,\xi\rangle
+\frac{\sqrt\kappa\coth(\sqrt\kappa r)}{2}
\|P_{e^\perp}\xi\|^2
+O(\|\xi\|^3),
\]
which proves \eqref{eq:radius-taylor}.
Under scalar balance,
\[
\sum_{a=0}^k\mathcal G_a
=
g_0n_0-P_k=-V.
\]
For \(\pi_L\), the partial sums are \(-P_j\) after repulsive step
\(j\), followed by \(g_0n_0-P_k\) at the final attractive step.
For \(\pi_F\), they are \(g_0n_0\) at the first step and
\(g_0n_0-P_j\) after repulsive step \(j\). Consequently,
\[
\xi_{k+1}^{\pi_L}
=
\gamma V+\gamma^2B_L+O(\gamma^3),
\]
and
\[
\xi_{k+1}^{\pi_F}
=
\gamma V+\gamma^2B_F+O(\gamma^3).
\]
Substitution into \eqref{eq:radius-taylor} proves
\eqref{eq:radius-last}--\eqref{eq:radius-first}.
Finally, if \(n_a=e\) for all \(a\), scalar balance gives \(V=0\),
and
\[
H_0e=a_0e,\qquad H_je=r_je.
\]
Thus
\[
B_L=-A_Le,\qquad B_F=A_Fe.
\]
Equations \eqref{eq:collinear-last}--\eqref{eq:collinear-first}
follow. Dividing by \(\gamma^2\) and letting \(\gamma\downarrow0\)
proves the strict-sign assertions.

\end{proof}

\begin{remark}[Frozen-competitor-sum softmax specialization]
\label{rem:frozen-softmax-order}
Compute, once at the common initial point \(u\),
\[
E_i:=e^{-D_i},\qquad
Z:=\sum_{i=0}^kE_i,\qquad
p_i:=\frac{E_i}{Z},\qquad
C_i:=Z-E_i,
\]
and hold every \(C_i\) fixed throughout the entire ordered sweep.
Define
\[
f_0(d):=d+\log(C_0+e^{-d}),
\qquad
f_j(d):=\log(C_j+e^{-d}).
\]
Then, at \(d=D_i\),
\[
g_0=1-p_0=\sum_{j=1}^kp_j,\qquad
a_0=p_0(1-p_0),
\]
and
\[
g_j=p_j,\qquad
r_j=p_j(1-p_j).
\]
For finite distances and \(k\ge1\), every \(p_i\in(0,1)\), so
\[
A_L>0,\qquad A_F>0
\]
in the exactly collinear one-endpoint model.
If
\[
\ell(x)
=
D_0(x)+
\log\left(\sum_{i=0}^ke^{-D_i(x)}\right),
\]
then
\[
\nabla\left(\sum_{i=0}^kF_i\right)(u)
=
\nabla\ell(u),
\]
but this is only a first-order identity. Indeed, put
\[
\overline n:=\sum_{i=0}^kp_in_i.
\]
Since
\[
\nabla p_i=p_i(\overline n-n_i),
\]
one obtains
\[
\nabla^2\ell(u)
=
\nabla^2D_0(u)
-\sum_{i=0}^kp_i\nabla^2D_i(u)
+\sum_{i=0}^kp_i n_i\otimes n_i
-\overline n\otimes\overline n.
\]
Equivalently,
\[
\nabla^2\ell(u)
=
\sum_{i=0}^kH_i
-
\sum_{0\le i<j\le k}
p_ip_j
\left(
n_i\otimes n_j+n_j\otimes n_i
\right).
\]
Thus, generally,
\[
\sum_{i=0}^kF_i\neq\ell,
\qquad
\nabla^2\left(\sum_{i=0}^kF_i\right)(u)
\neq\nabla^2\ell(u).
\]
Writing
\[
\vartheta_a:=\angle(n_a,e),
\]
the quadratic contribution from the Hessian of the radius in
\eqref{eq:radius-last} is
\[
\frac{\sqrt\kappa\coth(\sqrt\kappa r)}{2}\gamma^2
\left\|
P_{e^\perp}
\left(
\sum_{j=1}^kp_jn_j-(1-p_0)n_0
\right)
\right\|^2.
\]
It is not
\[
\frac{\gamma^2}{2}
\sum_{j=1}^kp_j^2\sin^2\vartheta_j.
\]
It contains the attractive tangential component and all attractive,
repulsive, and repulsive--repulsive cross terms. Moreover, the full
second-order coefficient also contains \(\langle e,B_L\rangle\).
The first-order radial term is
\[
\gamma\left\{
\sum_{j=1}^kp_j\cos\vartheta_j
-(1-p_0)\cos\vartheta_0
\right\},
\]
whose sign is unrestricted.
Although \(p_j\le\frac12\) implies
\[
A_L
\ge
\sum_{j=1}^kp_j^2(1-p_j)
\ge
\frac12\sum_{j=1}^kp_j^2
\ge
\frac12\sum_{j=1}^kp_j^2\sin^2\vartheta_j,
\]
this inequality does not control the preceding net-tangential
radius term and does not determine the sign of the true radial
displacement.
Refreshing the \(C_i\) between substeps would generally create
additional second-order terms. If one instead uses the distinct
fixed-weight linear surrogates
\[
\widetilde f_0(d):=(1-p_0)d,\qquad
\widetilde f_j(d):=-p_jd,
\]
then
\[
\widetilde f_0''=\widetilde f_j''=0.
\]
That is a different splitting scheme. Its repulsive scalar
surrogates are not bounded below and therefore do not satisfy the
bounded-below sufficient hypothesis of
Proposition~\ref{prop:term-order-corrected}.

\end{remark}

\begin{proposition}
[Two-endpoint block proxes have no universal order sign]
\label{prop:two-endpoint-order-obstruction}
Let \(\mathcal M=\mathbb H_\kappa^d\), where \(d\ge2\) and \(\kappa>0\).
Fix \(o,u\in \mathcal M\), with \(u\neq o\), and put
\[
\rho(x):=d(o,x),\qquad
r:=\rho(u),\qquad
e:=\nabla\rho(u).
\]
Let \(k\ge1\), and let \(x_0,\ldots,x_k\) be distinct coordinate
variables satisfying
\[
x_a\neq u,\qquad
D_a:=d(u,x_a)>0,
\]
and
\[
n_a
:=
\nabla_xd(x,x_a)\big|_{x=u}
=
e,
\qquad 0\le a\le k.
\]
For every \(a\), let
\(f_a:[0,\infty)\to\mathbb R\) be lower semicontinuous and bounded
below, and suppose that \(f_a\) is \(C^3\) on an open interval
containing \(D_a\). Assume
\[
f_0'(D_0)=g_0,\qquad
f_0''(D_0)=a_0,
\]
and
\[
f_j'(D_j)=-g_j,\qquad
f_j''(D_j)=r_j,
\qquad 1\le j\le k,
\]
where
\[
g_0,g_j,a_0,r_j\ge0,
\qquad
g_0=\sum_{j=1}^kg_j.
\]
Using the unscaled product metric, define
\[
\operatorname{bprox}_{\gamma f}(x,y)
:=
\argmin_{(\widetilde x,\widetilde y)\in \mathcal M^2}
\left\{
f\bigl(d(\widetilde x,\widetilde y)\bigr)
+
\frac{
d(\widetilde x,x)^2+d(\widetilde y,y)^2
}{2\gamma}
\right\}.
\]
For an ordering
\(\pi=(\pi_1,\ldots,\pi_{k+1})\), start from
\(u_0^\pi:=u\) and define
\[
\bigl(u_\ell^\pi,\widehat x_{\pi_\ell}^\pi\bigr)
:=
\operatorname{bprox}_{\gamma f_{\pi_\ell}}
\bigl(u_{\ell-1}^\pi,x_{\pi_\ell}\bigr),
\qquad 1\le\ell\le k+1.
\]
Thus each anchor coordinate is used exactly once and is untouched
before its block.
For every sufficiently small \(\gamma>0\), every block minimizer
exists and is unique, all central iterates remain on the radial
geodesic through \(o\) and \(u\), and the central point does not
cross \(o\). Define
\[
\Delta_\pi:=\rho(u_{k+1}^\pi)-r.
\]
For attraction last,
\[
\pi_L=(1,\ldots,k,0),
\]
one has
\begin{equation}
\Delta_L^{\rm pair}
=
\gamma^2
\left\{
a_0g_0
-
\sum_{j=1}^kr_j
\left(
\sum_{i<j}g_i+2g_j
\right)
\right\}
+O(\gamma^3).
\label{eq:pair-last-corrected}
\end{equation}
For attraction first,
\[
\pi_F=(0,1,\ldots,k),
\]
one has
\begin{equation}
\Delta_F^{\rm pair}
=
\gamma^2
\left\{
2a_0g_0
+
\sum_{j=1}^kr_j
\left(
\sum_{i>j}g_i-g_j
\right)
\right\}
+O(\gamma^3).
\label{eq:pair-first-corrected}
\end{equation}
Neither coefficient has a universal sign, even in the
frozen-competitor-sum softmax specialization with
\[
p_j\le\frac12,\qquad 1\le j\le k.
\]

\end{proposition}

\begin{proof}
We first justify existence and uniqueness. Fix one block with current
central endpoint \(y\) and fresh anchor \(x_a\). Its objective is
\[
J_{\gamma,a}(\widetilde y,\widetilde x)
:=
f_a\bigl(d(\widetilde y,\widetilde x)\bigr)
+
\frac{
d(\widetilde y,y)^2+d(\widetilde x,x_a)^2
}{2\gamma}.
\]
Because \(\mathcal M^2\) is proper, \(f_a\) is lower semicontinuous and bounded
below, and the quadratic penalty is coercive, \(J_{\gamma,a}\)
attains its global minimum.
Let
\[
m_a:=\inf_{s\ge0}f_a(s)>-\infty.
\]
Comparison of any global minimizer
\((\widetilde y,\widetilde x)\) with the unchanged pair
\((y,x_a)\) gives
\begin{equation}
d(\widetilde y,y)^2+d(\widetilde x,x_a)^2
\le
2\gamma
\left\{
f_a\bigl(d(y,x_a)\bigr)-m_a
\right\}.
\label{eq:pair-localization}
\end{equation}
Because the configuration and number of blocks are finite, the
right-hand side is uniformly \(O(\gamma)\) when \(y\) lies in a
sufficiently small fixed neighborhood of \(u\). Consequently, every
global minimizer lies, for sufficiently small \(\gamma\), in a
convex product neighborhood
\[
\mathcal U_a\times\mathcal V_a
\]
of \(u\) and \(x_a\), respectively, whose two factors have disjoint
closures and on which all relevant distances lie in the prescribed
\(C^3\) neighborhood of \(D_a\).
On this product neighborhood there is an \(L_a<\infty\) such that
\[
\nabla^2(f_a\circ d)\succeq-L_aI.
\]
Since \(\mathcal M\) is Hadamard,
\[
\nabla_z^2\left(\frac12d(z,w)^2\right)\succeq I.
\]
Therefore
\[
\nabla^2J_{\gamma,a}
\succeq
(\gamma^{-1}-L_a)I
\]
on \(\mathcal U_a\times\mathcal V_a\). For
\(\gamma<L_a^{-1}\), the objective is strongly geodesically convex
there. Since all global minimizers lie in that convex product
neighborhood, the global minimizer is unique. Taking minima over
the finitely many localization radii and \(L_a^{-1}\) makes this
conclusion uniform over the sweep. Stationarity then improves the
\(O(\sqrt\gamma)\) localization in
\eqref{eq:pair-localization} to \(O(\gamma)\) endpoint movements.
We next prove preservation of collinearity. Let
\((\widetilde y,\widetilde x)\) be the minimizer in one block and
write
\[
\widetilde D:=d(\widetilde y,\widetilde x).
\]
For sufficiently small \(\gamma\),
\eqref{eq:pair-localization} ensures \(\widetilde D>0\).
Stationarity gives
\begin{align}
\Log_{\widetilde y}y
&=
\gamma f_a'(\widetilde D)
\nabla_1d(\widetilde y,\widetilde x),
\label{eq:pair-stationarity-central}\\
\Log_{\widetilde x}x_a
&=
\gamma f_a'(\widetilde D)
\nabla_2d(\widetilde y,\widetilde x).
\label{eq:pair-stationarity-anchor}
\end{align}
If \(f_a'(\widetilde D)\neq0\), these identities show that the two
old endpoints and the two new endpoints all lie on one geodesic.
The two old endpoints lie on the radial geodesic through \(o\) and
\(u\); uniqueness of geodesics therefore places both new endpoints
on that same geodesic. If \(f_a'(\widetilde D)=0\), the stationarity
identities instead imply
\[
\widetilde y=y,\qquad
\widetilde x=x_a.
\]
Thus collinearity is preserved in either case and hence throughout
the sweep.
Let \(\sigma:\mathbb R\to \mathcal M\) be the complete unit-speed radial
geodesic oriented so that
\[
\sigma(0)=o,\qquad
\sigma(r)=u,\qquad
\dot\sigma(r)=e.
\]
Since \(n_a=e\),
\[
x_a=\sigma(r-D_a).
\]
Let \(h_\ell\) be the signed displacement of the central endpoint in
block \(\ell\), positive in the direction \(e\), and define
\[
\delta_{\ell-1}:=\sum_{q<\ell}h_q.
\]
Before block \(\ell\), the central endpoint is
\[
\sigma(r+\delta_{\ell-1}),
\]
whereas the fresh anchor is
\[
\sigma(r-D_{\pi_\ell}).
\]
Equations
\eqref{eq:pair-stationarity-central}--%
\eqref{eq:pair-stationarity-anchor}
show that the central endpoint moves by \(h_\ell\), the anchor moves
by \(-h_\ell\), and
\begin{equation}
h_\ell
=
-\gamma f_{\pi_\ell}'
\left(
D_{\pi_\ell}+\delta_{\ell-1}+2h_\ell
\right).
\label{eq:pair-exact-increment}
\end{equation}
The factor \(2\) is precisely the effect of moving both endpoints
under the unscaled product metric.
Define signed first-order coefficients
\[
\chi_0:=-g_0,\qquad
\chi_j:=g_j,
\]
and curvature coefficients
\[
\lambda_0:=a_0,\qquad
\lambda_j:=r_j.
\]
Taylor expansion at \(D_a\) gives
\[
-f_a'(D_a+s)
=
\chi_a-\lambda_as+O(s^2).
\]
Since the derivatives are bounded in the localized neighborhoods,
\eqref{eq:pair-exact-increment} first gives
\[
h_\ell=O(\gamma),\qquad
\delta_{\ell-1}=O(\gamma).
\]
Substitution gives
\[
h_\ell
=
\gamma\chi_{\pi_\ell}
-
\gamma\lambda_{\pi_\ell}
\left(
\delta_{\ell-1}+2h_\ell
\right)
+O(\gamma^3).
\]
Consequently,
\[
h_\ell
=
\gamma\chi_{\pi_\ell}+O(\gamma^2),
\]
and
\[
\delta_{\ell-1}
=
\gamma\sum_{q<\ell}\chi_{\pi_q}+O(\gamma^2).
\]
Substitution of these first-order identities back into the preceding
display gives
\begin{equation}
h_\ell
=
\gamma\chi_{\pi_\ell}
-
\gamma^2\lambda_{\pi_\ell}
\left(
\sum_{q<\ell}\chi_{\pi_q}
+2\chi_{\pi_\ell}
\right)
+O(\gamma^3).
\label{eq:pair-increment}
\end{equation}
The remainders are uniform over the finitely many substeps.
For sufficiently small \(\gamma\), the central point does not cross
\(o\), and no central-anchor pair crosses. Therefore
\[
\Delta_\pi
=
\sum_{\ell=1}^{k+1}h_\ell.
\]
Scalar balance is equivalent to
\[
\sum_{a=0}^k\chi_a
=
-g_0+\sum_{j=1}^kg_j
=
0.
\]
For \(\pi_L=(1,\ldots,k,0)\), the bracket in
\eqref{eq:pair-increment} at repulsive step \(j\) is
\[
\sum_{i<j}g_i+2g_j.
\]
At the final attractive step it is
\[
\sum_{j=1}^kg_j-2g_0=-g_0.
\]
Summing \eqref{eq:pair-increment} proves
\eqref{eq:pair-last-corrected}.
For \(\pi_F=(0,1,\ldots,k)\), the first attractive step contributes
\(2a_0g_0\). At repulsive step \(j\), the bracket is
\[
-g_0+\sum_{i<j}g_i+2g_j
=
g_j-\sum_{i>j}g_i.
\]
Summing \eqref{eq:pair-increment} proves
\eqref{eq:pair-first-corrected}.
It remains to disprove universal signs. For attraction last, take
the frozen-softmax weights
\[
p_0=\frac9{10},\qquad
p_1=\frac{11}{500},\qquad
p_2=\frac3{125},\qquad
p_3=\frac{13}{500},\qquad
p_4=\frac7{250}.
\]
They are positive and distinct, sum to one, and every repulsive
weight is below \(1/2\). With
\[
g_0=1-p_0,\qquad
a_0=p_0(1-p_0),\qquad
g_j=p_j,\qquad
r_j=p_j(1-p_j),
\]
the coefficient in \eqref{eq:pair-last-corrected} equals
\[
\frac{56027}{125000000}>0.
\]
Thus attraction last moves the central endpoint outward for every
sufficiently small \(\gamma>0\).
For attraction first, take
\[
p_0=\frac3{50},\qquad
p_1=\frac{12}{25},\qquad
p_2=\frac{23}{50}.
\]
Again, the weights are positive and distinct, sum to one, and both
repulsive weights are below \(1/2\). The coefficient in
\eqref{eq:pair-first-corrected} equals
\[
-\frac{1653}{125000}<0.
\]
Thus attraction first moves the central endpoint inward for every
sufficiently small \(\gamma>0\).
For completeness, both examples are realized by bounded anchors and
an arbitrarily remote central point. For either probability vector,
let \(\sigma:\mathbb R\to \mathcal M\) be a complete unit-speed geodesic and
set
\[
o:=\sigma(0),\qquad
R_0:=1+\max_i\log(1/p_i).
\]
Choose any \(T>R_0\), and put
\[
u:=\sigma(T),\qquad
x_i:=\sigma(\log p_i).
\]
Then
\[
x_i\in B(o,R_0),\qquad
D_i=T-\log p_i,\qquad
n_i=e,
\]
and
\[
e^{-D_i}=e^{-T}p_i.
\]
Normalizing the quantities \(e^{-D_i}\) therefore gives exactly the
prescribed weights. Since \(T\) may be arbitrarily large, both
counterexamples persist in an exactly collinear far-field
configuration.

\end{proof}

\begin{remark}[Why fresh anchors are essential]
\label{rem:reused-anchor-pair-order}
Suppose that an anchor entering a block has previously acquired
signed outward displacement \(b_a\) from its initial position. If
the central endpoint has accumulated displacement \(\delta\), the
exact block equation becomes
\[
h
=
-\gamma f_a'
\bigl(D_a+\delta-b_a+2h\bigr),
\]
instead of
\[
h
=
-\gamma f_a'
\bigl(D_a+\delta+2h\bigr).
\]
Since ordinarily \(b_a=O(\gamma)\), this changes the
\(O(\gamma^2)\) coefficient. Therefore
\eqref{eq:pair-last-corrected}--\eqref{eq:pair-first-corrected}
apply only when every anchor coordinate is fresh within the sweep.
They must not be quoted unchanged for algorithms that reuse updated
endpoint variables.

\end{remark}

\begin{corollary}[Equal repulsive weights]
\label{cor:equal-weights}
In the frozen-competitor-sum softmax specialization of Proposition~\ref{prop:two-endpoint-order-obstruction} with $k$ equal repulsive weights $p_1=\dots=p_k=\bar p$ and positive weight $p_0=1-k\bar p$,
\begin{gather*}
\Delta^{\rm pair}_L=\gamma^2(1-p_0)^2\Big[p_0-\frac{(1-\bar p)(k+3)}{2k}\Big]+O(\gamma^3),\\
\Delta^{\rm pair}_F=\gamma^2(1-p_0)^2\Big[2p_0+\frac{(1-\bar p)(k-3)}{2k}\Big]+O(\gamma^3).
\end{gather*}
Hence, for every sufficiently small $\gamma>0$, attraction first moves the central endpoint outward whenever $k\ge3$, whereas attraction last moves it inward if $p_0<(1-\bar p)(k+3)/(2k)$ and outward if $p_0>(1-\bar p)(k+3)/(2k)$. The threshold tends to $1/2$ as $k\to\infty$, and at equality the second-order expansion gives no sign.
\end{corollary}

\begin{proof}
With $g_j=\bar p$, $r_j=\bar p(1-\bar p)$, $g_0=1-p_0=k\bar p$ and $a_0=p_0(1-p_0)$, the bracket in \eqref{eq:pair-last-corrected} equals $p_0(1-p_0)^2-\bar p^2(1-\bar p)\sum_{j=1}^k(j+1)=p_0(1-p_0)^2-\bar p^2(1-\bar p)\,k(k+3)/2$, and $\bar p^2k=(1-p_0)^2/k$. The bracket in \eqref{eq:pair-first-corrected} equals $2p_0(1-p_0)^2+\bar p^2(1-\bar p)\sum_{j=1}^k(k-j-1)=2p_0(1-p_0)^2+\bar p^2(1-\bar p)\,k(k-3)/2$. Both displayed identities follow, and the sign statements follow by dividing by $\gamma^2$ and letting $\gamma\downarrow0$.
\end{proof}

\section{Invariant region for the attraction-last scheme (Theorem~\ref{thm:invariant})}
\label{app:invariant}

Throughout this section $\kappa=1$, $\rho(\cdot)=d(o,\cdot)$, and the block functions are the frozen softmax terms $f_0(\delta)=\delta+\log(C_0+e^{-\delta})$ and $f_j(\delta)=\log(C_j+e^{-\delta})$ of the softmax specialization, for which $|f_a'|,|f_a''|,|f_a'''|\le1$ on $[0,\infty)$ (with $q=1/(1+Ce^{\delta})\in(0,1)$ one has $f_0'=1-q$, $f_j'=-q$, $f_a''=q(1-q)$ and $f_a'''=-q(1-q)(1-2q)$, each a product of factors of absolute value at most one). Main-text Theorem~\ref{thm:invariant} collects Lemma~\ref{lem:excursion-finite}(a),(b) as part (a), Theorem~\ref{thm:finite-drift} as part (b), Theorem~\ref{thm:finite-ball}(a) as part (c) and Corollary~\ref{cor:gamma-window} as part (d); Theorem~\ref{thm:invariant-full} is the small-step counterpart of the same drift, which the main text does not state.

\begin{corollary}[Two-endpoint composition in the far field]
\label{cor:pair-farfield}
Let $u$ have radius $r>R_0+1$, let the anchors $x_0,\dots,x_k$ lie in $B(o,R_0)$, and let the block functions satisfy the scalar balance $g_0=\sum_jg_j$ and $|f_a^{(i)}|\le M$ for $i\le3$ on $[r-R_0-1,\,r+R_0+1]$. Put $\eta=e^{-(r-R_0)}$, so that $\sinh(R_0)/\sinh(r)\le\eta$. There are $\bar\gamma_0=\bar\gamma_0(k,M)>0$ and $C=C(k,M)$ such that for $\gamma\le\bar\gamma_0$ the attraction-last (resp.\ attraction-first) two-endpoint composition of Proposition~\ref{prop:two-endpoint-order-obstruction}, run with the anchors in their actual positions, satisfies
\[
\rho(u^+)-r=\Delta^{\rm pair}_L\ (\text{resp.\ }\Delta^{\rm pair}_F)+E,\qquad |E|\le C(\gamma\eta^2+\gamma^2\eta^2+\gamma^3),
\]
where $\Delta^{\rm pair}_L,\Delta^{\rm pair}_F$ are the collinear coefficients \eqref{eq:pair-last-corrected} and \eqref{eq:pair-first-corrected} evaluated at the initial distances.
\end{corollary}

\begin{proof}
Write $n_a$ for the unit vector at the current position of $u$ pointing away from the anchor $x_a$, and $e$ for the outward radial unit vector there. Four facts are used. (i) \emph{Block geometry is one-dimensional.} The $\ell$-th block moves $u$ and its anchor along their connecting geodesic by $h_\ell$ and $-h_\ell$, so the pair distance changes by exactly $2h_\ell$, and $h_\ell$ is the unique solution of the scalar equation $h=-\gamma f_{a_\ell}'(\widetilde D_\ell+2h)$ with $\widetilde D_\ell$ the pre-block distance; this is the same equation as in the collinear case, so $|h_\ell|\le\gamma M$ and $h_\ell$ depends on $\widetilde D_\ell$ with derivative bounded by $\gamma M/(1-2\gamma M)\le2\gamma M$ for $\gamma M\le\tfrac14$. (ii) \emph{Angles.} By the sine-rule bound in the proof of Proposition~\ref{prop:flat}(b), $\langle e,n_a\rangle\ge1-\eta_\ell^2$ and $\lVert P_\perp n_a\rVert\le\eta_\ell$ at every intermediate position, where $\eta_\ell=\sinh R_0/\sinh r_\ell\le e^{-(r_\ell-R_0)}$ and $r_\ell\ge r-(k+1)\gamma M\ge r-1$ once $\gamma\le\bar\gamma_0$, so $\eta_\ell\le e^{-(r-1-R_0)}=\mathrm e\,\eta$. Consequently $1-\langle n_a,n_b\rangle=\tfrac12\lVert n_a-n_b\rVert^2\le\tfrac12(\lVert n_a-e\rVert+\lVert e-n_b\rVert)^2\le4\mathrm e^2\eta^2$. (iii) \emph{Distances.} After the blocks $q<\ell$ have moved $u$ by $h_q$ along $n_q$, the distance to the anchor of block $\ell$ is $D_{a_\ell}+\sum_{q<\ell}h_q\langle n_{a_\ell},n_{a_q}\rangle+O(\gamma^2)$ by the first-order expansion of the distance function and the double-exponential bound \eqref{eq:double-exponential-bound}, so $\widetilde D_\ell$ differs from its collinear value $D_{a_\ell}+\sum_{q<\ell}h_q$ by at most $4\mathrm e^2\eta^2\sum_{q<\ell}|h_q|+O(\gamma^2)=O(\gamma\eta^2+\gamma^2)$; by (i) each $h_\ell$ then differs from its collinear value by $O(\gamma^2\eta^2+\gamma^3)$, and the collinear values are those of Proposition~\ref{prop:two-endpoint-order-obstruction}, whose sum is $\Delta^{\rm pair}_\pi+O(\gamma^3)$. (iv) \emph{Radial coordinate.} For a displacement of length $h$ along a unit vector $n$ at radius $\rho$, $\rho(\Exp(hn))-\rho=h\langle e,n\rangle+\tfrac12\coth(\rho)\,h^2\lVert P_\perp n\rVert^2+O(h^3)$ (Hessian of the radius on $\Hyp^1$-curvature space). Summing over the blocks, with (ii), $\rho(u^+)-r=\sum_\ell h_\ell-\sum_\ell h_\ell(1-\langle e_\ell,n_{a_\ell}\rangle)+O(\gamma^2\eta^2)+O(\gamma^3)$, and the middle sum is bounded by $(k+1)\gamma M e^2\eta^2$. Combining with (iii) gives the claim with $C=C(k,M)$; $\bar\gamma_0$ is fixed by $\gamma M\le\tfrac14$, by $(k+2)\gamma M\le1$ (the distance at which block $\ell$ evaluates $f_{a_\ell}'$ is within $(\ell-1)\gamma M+2\gamma M\le(k+2)\gamma M$ of the initial anchor distance, so every such distance lies in $[r-R_0-1,\,r+R_0+1]$, where the bound $M$ is assumed) and by the localization radius of Proposition~\ref{prop:two-endpoint-order-obstruction}.
\end{proof}

\begin{theorem}[Small-step drift and moment bound in the collinear model]
\label{thm:invariant-full}
Let $(u_n)$ be the trajectory of one node under the attraction-last two-endpoint scheme with frozen softmax coefficients and step $\gamma$, where at step $n$ the sampled example supplies fresh anchors $x_0^{(n)},\dots,x_k^{(n)}\in B(o,R_0)$ on the segment from $o$ to $u_{n-1}$ and frozen weights $(p_0^{(n)},\dots,p_k^{(n)})$; let $\F_n$ be the $\sigma$-field generated by $u_0$ and the first $n$ examples, so that the anchors and weights of example $n$ are $\F_n$-measurable, and put
\[
\Lambda_n=\sum_{j=1}^kr_j\Big(\sum_{i<j}g_i+2g_j\Big)-a_0g_0,\qquad g_0=1-p_0,\ a_0=p_0(1-p_0),\ g_j=p_j,\ r_j=p_j(1-p_j).
\]
Assume (W): there are $\lambda_0>0$ and $R_1$ such that $\E[\Lambda_n\mid\F_{n-1}]\ge\lambda_0$ on $\{\rho(u_{n-1})\ge R_1\}$. Let $C_k=C(k,1)$ and $\bar\gamma_0(k,1)$ be the constants of Corollary~\ref{cor:pair-farfield} for $M=1$, and let $\gamma\le\bar\gamma:=\min\{\bar\gamma_0(k,1),\,1,\,\lambda_0/(8C_k)\}$ and $R_1\ge R_0+1+\tfrac12\log(8C_k/(\gamma\lambda_0))$. Then
\begin{enumerate}
\item[(i)] $|\rho(u_n)-\rho(u_{n-1})|\le(k+1)\gamma$ for every $n$;
\item[(ii)] $\E[\rho(u_n)-\rho(u_{n-1})\mid\F_{n-1}]\le-\gamma^2\lambda_0/4$ on $\{\rho(u_{n-1})\ge R_1\}$;
\item[(iii)] for deterministic $u_0$ and $\lambda=\lambda_0/(4(k+1)^2)$, $\sup_n\E e^{\lambda\rho(u_n)}\le\max\{e^{\lambda\rho(u_0)},\,e^{\lambda(R_1+(k+1)\gamma)}/(1-c_\star)\}$ with $c_\star=\exp(-\gamma^2\lambda_0^2/(32(k+1)^2))<1$, and hence $\mathbb P(\rho(u_n)\ge R_1+t)\le\sup_m\E e^{\lambda\rho(u_m)}\,e^{-\lambda(R_1+t)}$ for all $t\ge0$.
\end{enumerate}
\end{theorem}

\begin{proof}
(i) Each of the $k+1$ blocks moves $u$ by $|h|=\gamma|f'|\le\gamma$, since $|f_a'|\le1$ for the frozen softmax terms, and $\rho$ is $1$-Lipschitz.

(ii) On $\{\rho(u_{n-1})\ge R_1\}$ the anchors lie in $B(o,R_0)$ and $r=\rho(u_{n-1})\ge R_0+1$, so Corollary~\ref{cor:pair-farfield} with $M=1$ gives $\rho(u_n)-\rho(u_{n-1})=-\gamma^2\Lambda_n+E_n$ with $|E_n|\le C_k(\gamma\eta^2+\gamma^2\eta^2+\gamma^3)$ and $\eta^2\le e^{-2(r-R_0)}\le e^{-2(R_1-R_0)}\le\gamma\lambda_0/(8C_k)$ by the choice of $R_1$. Hence $C_k\gamma\eta^2\le\gamma^2\lambda_0/8$, $C_k\gamma^2\eta^2\le\gamma^3\lambda_0/8\le\gamma^2\lambda_0/8$ as $\gamma\le1$, and $C_k\gamma^3\le\gamma^2\lambda_0/8$ as $\gamma\le\lambda_0/(8C_k)$. Taking conditional expectations and using (W), $\E[\rho(u_n)-\rho(u_{n-1})\mid\F_{n-1}]\le-\gamma^2\lambda_0+\tfrac38\gamma^2\lambda_0\le-\gamma^2\lambda_0/4$.

(iii) Let $\Delta_n=\rho(u_n)-\rho(u_{n-1})$, $b=(k+1)\gamma$ and $\ell_0=\gamma^2\lambda_0/4$. By (i), $\Delta_n\in[-b,b]$, so Hoeffding's lemma gives $\E[e^{\lambda(\Delta_n-\E[\Delta_n\mid\F_{n-1}])}\mid\F_{n-1}]\le e^{\lambda^2b^2/2}$, and by (ii), on $\{\rho(u_{n-1})\ge R_1\}$, $\E[e^{\lambda\Delta_n}\mid\F_{n-1}]\le\exp(-\lambda\ell_0+\lambda^2b^2/2)=\exp(-\ell_0^2/(2b^2))=c_\star$ for $\lambda=\ell_0/b^2=\lambda_0/(4(k+1)^2)$. On $\{\rho(u_{n-1})<R_1\}$, $e^{\lambda\rho(u_n)}\le e^{\lambda(R_1+b)}$ by (i). Therefore $\E e^{\lambda\rho(u_n)}\le c_\star\,\E e^{\lambda\rho(u_{n-1})}+e^{\lambda(R_1+b)}$, and induction gives the stated bound. The tail bound is Markov's inequality.
\end{proof}

\begin{remark}
Condition (W) is a statement about the sampled weights, not about the loss. By Corollary~\ref{cor:equal-weights}, with $k$ equal repulsive weights $\bar p$ it reads $\E[(1-p_0)^2\{(1-\bar p)(k+3)/(2k)-p_0\}\mid\F_{n-1}]\ge\lambda_0$. Both factors must be bounded below: if, for the examples sampled while the node is beyond $R_1$, the positive weight satisfies $(1-\bar p)(k+3)/(2k)-p_0\ge\delta$ and $1-p_0\ge\delta$ for a fixed $\delta>0$, then (W) holds with $\lambda_0=\delta^3$. For $k\ge3$ the threshold is at most $(k+3)/(2k)\le1$, so the first condition implies the second, whereas for $k=2$ the threshold $5(1+p_0)/8$ exceeds $p_0$ for every $p_0<1$ and exceeds one for $p_0>3/5$, so a margin below the threshold alone does not control $(1-p_0)^2$ and the second condition is needed. The theorem is stated for step sizes below $\bar\gamma$, where the second-order expansion is valid. Theorem~\ref{thm:finite-drift} below removes that restriction.
\end{remark}

\subsection{A drift bound at every step size}
\label{sec:finite-step}

The results above are second order in $\gamma$, so they certify an inward drift only for $\gamma$ below a
threshold $\bar\gamma$ that the expansion does not quantify. This subsection removes that restriction. The block
maps of Lemma~\ref{lem:geodesic-reduction-corrected}(d) are solutions of scalar equations that can be used as they stand, without
expanding in $\gamma$, and for the frozen softmax terms both equations admit exact monotone bounds. The outcome is
a drift inequality that holds pathwise at every step size, an invariant ball whose radius grows like
$2\log\gamma$, and an explicit window of step sizes on which the hypothesis can hold at all. Throughout this
subsection the anchors are collinear, as in Proposition~\ref{prop:two-endpoint-order-obstruction}, and lie between
$o$ and the node: every anchor of an example is on the geodesic ray from $o$ through the current position $u$ of the
node, at radius below $\rho(u)$, so that the direction away from every anchor is the outward radial direction and
the radial change of the node over a block equals its signed displacement along the ray. We call this the
collinear model; it is the model compared with the experiments in Appendix~\ref{app:tests}, and
Remark~\ref{rem:offray} discusses anchors off the ray.

Fix an example with frozen softmax weights $p_0,\dots,p_k$ at its start state, in the specialization of
Remark~\ref{rem:frozen-softmax-order}, and write
\[
\omega_j:=\frac{p_j}{1-p_j},\qquad
\Omega:=\sum_{j=1}^k\omega_j,\qquad
S_\gamma:=\log(1+\gamma\Omega),\qquad
\Phi(p,y):=\frac{(1-p)e^{-y}}{(1-p)e^{-y}+p}.
\]
By Lemma~\ref{lem:geodesic-reduction-corrected}(d) with effective step $2\gamma$, each block moves both of its endpoints by the same
amount $h$, where $h$ solves
\begin{equation}
h=\gamma\,q_j(\widetilde D+2h),\quad q_j(\delta):=\frac{e^{-\delta}}{C_j+e^{-\delta}}
\qquad\text{(repulsive block $j$)},
\label{eq:block-rep}
\end{equation}
\begin{equation}
h=\min\Big\{\gamma\,\phi_0(\widetilde D-2h),\ \tfrac12\widetilde D\Big\},\quad
\phi_0(\delta):=f_0'(\delta)=\frac{C_0}{C_0+e^{-\delta}}
\qquad\text{(attractive block)},
\label{eq:block-att}
\end{equation}
with $\widetilde D$ the pre-block pair distance. The minimum in \eqref{eq:block-att} records that an attractive
block never moves the endpoints past each other: if the pull exceeds the proximal cost all the way to the
midpoint, the two endpoints meet there. That cap is what limits the inward pull at large step sizes, and it is
the reason condition \textup{(D1)} below is needed.

\begin{lemma}[One-example displacement bounds]
\label{lem:excursion-finite}
In the collinear model, let $s:=\sum_{j=1}^kh_j$ be the total displacement of the central point $u$ over the $k$
repulsive blocks of one example, processed in any order, and let $h_0$ be the displacement of the attractive
block of the attraction-last scheme. Then, for every $\gamma>0$,
\[
\textup{(a)}\quad s\ \le\ \min\big\{\gamma(1-p_0),\ S_\gamma\big\},
\qquad
\textup{(b)}\quad h_0\ \le\ H_\gamma:=\log\Big(1+\gamma\,e^{S_\gamma}\frac{1-p_0}{p_0}\Big).
\]
Both bounds are logarithmic in $\gamma$: the repulsive blocks are evaluated at distances that the earlier blocks
have increased, and the attractive block at a distance that its own displacement decreases.
\end{lemma}

\begin{proof}
Write $s_{<j}$ for the displacement accumulated before block $j$. Since $C_j+e^{-D_j}=Z$ and $e^{-D_j}=Zp_j$,
\begin{equation}
q_j(D_j)=\frac{Zp_j}{Z}=p_j,
\qquad
q_j(D_j+t)\le\frac{e^{-D_j}e^{-t}}{C_j}=\frac{Zp_j}{Z(1-p_j)}e^{-t}=\omega_je^{-t}
\quad(t\ge0).
\label{eq:tail-identity}
\end{equation}
Every anchor lies between $o$ and $u$ on the common ray, and each block moves $u$ outward, so the distance from
$u$ to the fresh anchor of block $j$ before that block is exactly $\widetilde D_j=D_j+s_{<j}$. The first bound
follows from \eqref{eq:block-rep}, the monotonicity of $q_j$ and the first identity in \eqref{eq:tail-identity}:
$h_j\le\gamma q_j(D_j)=\gamma p_j$, and $\sum_jp_j=1-p_0$.

For the second bound, \eqref{eq:block-rep} and the second bound in \eqref{eq:tail-identity} give
$h_je^{2h_j}\le\gamma\omega_je^{-s_{<j}}$. Since $e^{h}-1\le he^{2h}$ for $h\ge0$,
\[
e^{s_{\le j}}-e^{s_{<j}}
=e^{s_{<j}}\big(e^{h_j}-1\big)
\le e^{s_{<j}}h_je^{2h_j}
\le\gamma\omega_j .
\]
Summing over $j=1,\dots,k$ telescopes to $e^{s}-1\le\gamma\Omega$, which is the second bound. Neither step used
the order of the blocks.

For (b), the attractive block is evaluated at $\widetilde D_0=D_0+s$, so by the identity \eqref{eq:phi-identity} proved in Theorem~\ref{thm:finite-drift} below,
$h_0=\gamma\,\Phi(p_0,2h_0-s)$ whenever the cap in \eqref{eq:block-att} is inactive, and $h_0$ is smaller still
when it is active. Since $\Phi(p,y)\le(1-p)e^{-y}/p$,
\[
h_0e^{2h_0}\ \le\ \gamma\,e^{s}\,\frac{1-p_0}{p_0},
\]
and $e^{h_0}-1\le h_0e^{2h_0}$ gives $h_0\le\log(1+\gamma e^{s}(1-p_0)/p_0)\le H_\gamma$ by (a).
\end{proof}

The two bounds of Lemma~\ref{lem:excursion-finite}(a) cross at the positive root of
$\gamma(1-p_0)=\log(1+\gamma\Omega)$ (about $0.040$ for $k=50$ equal weights and $p_0=0.2$): below the crossing the
excursion bound is linear in the step size, above it logarithmic, because each repulsive block is
evaluated at a distance that the earlier blocks have already increased. The logarithmic branch is what makes a
finite-step statement possible.

\begin{theorem}[Inward drift at every step size]
\label{thm:finite-drift}
Consider one example of the attraction-last two-endpoint scheme in the collinear model (all anchors on the ray
from $o$ through $u$, between $o$ and $u$), with frozen softmax
weights $p_0,\dots,p_k$, positive anchor distance $D_0$, and step size $\gamma>0$. Let $c>0$ and suppose
\begin{align}
&\textup{(D1)}\qquad D_0\ \ge\ S_\gamma+2c, \label{eq:D1}\\
&\textup{(D2)}\qquad S_\gamma+c\ \le\ \gamma\,\Phi\big(p_0,\,S_\gamma+2c\big). \label{eq:D2}
\end{align}
Then the radius of the central point satisfies
\[
\rho(u^+)-\rho(u)\ \le\ -c .
\]
Condition \textup{(D2)} is equivalent to the closed form
\begin{equation}
\big(S_\gamma+c\big)\Big[(1-p_0)e^{-2c}+p_0\big(1+\gamma\Omega\big)\Big]\ \le\ \gamma(1-p_0)e^{-2c},
\label{eq:D2-closed}
\end{equation}
and involves only $\gamma$, $p_0$ and $\Omega$.
\end{theorem}

\begin{proof}
Let $s\le S_\gamma$ be the excursion of Lemma~\ref{lem:excursion-finite} and $h_0$ the displacement of the
attractive block, so that the radial change is exactly $s-h_0$ in the collinear model. It suffices to prove
$h_0\ge s+c$.

The pre-block distance of the attractive block is $\widetilde D_0=D_0+s$. The map $h\mapsto\gamma\phi_0(\widetilde
D_0-2h)$ is nonincreasing and $h\mapsto h$ is increasing, so the root in \eqref{eq:block-att} satisfies
$h_0\ge\min\{a,\tfrac12\widetilde D_0\}$ for any $a\ge0$ with $a\le\gamma\phi_0(\widetilde D_0-2a)$. Take
$a=s+c$. Then $\widetilde D_0-2a=D_0-s-2c$, and since $e^{-D_0}=Zp_0$ and $C_0=Z(1-p_0)$,
\begin{equation}
\phi_0(D_0-y)=\frac{Z(1-p_0)}{Z(1-p_0)+Zp_0e^{y}}=\frac{(1-p_0)e^{-y}}{(1-p_0)e^{-y}+p_0}=\Phi(p_0,y),
\qquad y\ge0,
\label{eq:phi-identity}
\end{equation}
so $\gamma\phi_0(\widetilde D_0-2a)=\gamma\Phi(p_0,s+2c)$. As $y\mapsto\Phi(p_0,y)$ is nonincreasing and
$s\le S_\gamma$, condition \eqref{eq:D2} gives
\[
a=s+c\ \le\ S_\gamma+c\ \le\ \gamma\Phi(p_0,S_\gamma+2c)\ \le\ \gamma\Phi(p_0,s+2c)
=\gamma\phi_0(\widetilde D_0-2a),
\]
hence $h_0\ge\min\{s+c,\tfrac12(D_0+s)\}$. Condition \eqref{eq:D1} gives $D_0\ge S_\gamma+2c\ge s+2c$, so
$\tfrac12(D_0+s)\ge s+c$ and therefore $h_0\ge s+c$. Finally \eqref{eq:D2-closed}: substituting
$e^{-S_\gamma}=(1+\gamma\Omega)^{-1}$ into $\Phi(p_0,S_\gamma+2c)$ and clearing denominators turns \eqref{eq:D2}
into \eqref{eq:D2-closed}.
\end{proof}

Both hypotheses are checkable from the sampled example. Condition \textup{(D1)} asks that the positive anchor be
farther from the node than the one-example excursion, and it holds automatically at radius
$\rho(u)\ge R_0+S_\gamma+2c$, since the anchors lie in $B(o,R_0)$ on the ray, so
$D_0\ge\rho(u)-R_0$. Condition \textup{(D2)} asks that the attractive force still exceed the accumulated
repulsion after the excursion, and constrains the softmax weight of the positive pair. The drift bound is
pathwise, not an expectation, which yields an invariant ball in place of an exponential moment.

\begin{theorem}[Conditional invariant ball for finite step sizes]
\label{thm:finite-ball}
Let $(u_n)$ be the trajectory of one node under the attraction-last two-endpoint scheme in the collinear model
with a constant step size $\gamma>0$, where at step $n$ the example supplies fresh anchors in $B(o,R_0)$ on the
segment from $o$ to $u_{n-1}$ and
frozen weights $(p_0^{(n)},\dots,p_k^{(n)})$, with $\Omega^{(n)}$ the odds sum of example $n$. Fix $c>0$, let $S_\gamma:=\log(1+\gamma\sup_n\Omega^{(n)})$, which is finite because $\omega_j=e^{-d_j}/(Z-e^{-d_j})\le e^{d_0-d_j}\le e^{2R_0}$ for anchors in $B(o,R_0)$, so that the excursion bound of Lemma~\ref{lem:excursion-finite} holds at every example with this $S_\gamma$, and put
\[
R_1:=R_0+S_\gamma+2c .
\]
\emph{(a)} If \textup{(D2)} holds for the sampled weights at every step at which $\rho(u_{n-1})\ge R_1$, then
\[
\rho(u_n)\ \le\ \max\big\{\rho(u_0),\,R_1+S_\gamma\big\}
=\max\big\{\rho(u_0),\,R_0+2S_\gamma+2c\big\}
\qquad\text{for every }n,
\]
and the bound grows like $2\log\gamma$.
\emph{(b)} If instead \textup{(D2)} holds with conditional probability at least $1-\pi$ on
$\{\rho(u_{n-1})\ge R_1\}$, with $\pi<c/(c+S_\gamma)$, then
$\E[\rho(u_n)-\rho(u_{n-1})\mid\F_{n-1}]\le-c_\pi$ there, with $c_\pi:=c-\pi(c+S_\gamma)>0$, and for
deterministic $u_0$,
\[
\sup_n\E e^{\lambda\rho(u_n)}<\infty,
\qquad
\lambda=\frac{c_\pi}{(S_\gamma+\gamma)^2},
\]
so $\mathbb P(\rho(u_n)\ge R_1+t)\le Ce^{-\lambda t}$ for all $t\ge0$, with $C:=e^{-\lambda R_1}\sup_m\E e^{\lambda\rho(u_m)}<\infty$.
\end{theorem}

\begin{proof}
In both parts, one example changes the radius by $s-h_0$ with $s\le S_\gamma$ by
Lemma~\ref{lem:excursion-finite} and $h_0\le\gamma$ by \eqref{eq:block-att}, so the increment lies in
$[-\gamma,S_\gamma]$ always; and on $\{\rho(u_{n-1})\ge R_1\}$ condition \textup{(D1)} holds because
$D_0\ge\rho(u_{n-1})-R_0\ge S_\gamma+2c$.

(a) If $\rho(u_{n-1})\ge R_1$ then \textup{(D1)} and \textup{(D2)} hold, so
$\rho(u_n)\le\rho(u_{n-1})-c<\rho(u_{n-1})$ by Theorem~\ref{thm:finite-drift}. If $\rho(u_{n-1})<R_1$ then
$\rho(u_n)\le\rho(u_{n-1})+S_\gamma<R_1+S_\gamma$. In both cases
$\rho(u_n)\le\max\{\rho(u_{n-1}),R_1+S_\gamma\}$, and induction from $\rho(u_0)$ gives the claim.

(b) On $\{\rho(u_{n-1})\ge R_1\}$ the increment is at most $-c$ on the event that \textup{(D2)} holds and at most
$S_\gamma$ otherwise, so its conditional expectation is at most $-c(1-\pi)+\pi S_\gamma=-c_\pi$. The increment is
bounded in absolute value by $b:=S_\gamma+\gamma$, so Hoeffding's lemma gives
$\E[e^{\lambda\Delta_n}\mid\F_{n-1}]\le\exp(-\lambda c_\pi+\lambda^2b^2/2)=\exp(-c_\pi^2/(2b^2))<1$ on that event
for $\lambda=c_\pi/b^2$, while on its complement $e^{\lambda\rho(u_n)}\le e^{\lambda(R_1+S_\gamma)}$. The
recursion $\E e^{\lambda\rho(u_n)}\le c'\E e^{\lambda\rho(u_{n-1})}+e^{\lambda(R_1+S_\gamma)}$ with
$c'=\exp(-c_\pi^2/(2b^2))<1$ and Markov's inequality complete the proof, exactly as in
Theorem~\ref{thm:invariant-full}(iii).
\end{proof}

\begin{corollary}[Window of step sizes]
\label{cor:gamma-window}
Fix $p_0\in(0,1)$ and $\Omega>0$ and let $c\downarrow0$ in \eqref{eq:D2-closed}. Then \textup{(D2)} holds if and
only if
\begin{equation}
\big(1+p_0\gamma\Omega\big)\log(1+\gamma\Omega)\ \le\ \gamma(1-p_0),
\label{eq:window}
\end{equation}
and the set of $\gamma>0$ satisfying \eqref{eq:window} is an interval $[\gamma_-,\gamma_+]$, empty when
$p_0$ is too large. As $\gamma\to\infty$ the right side of \eqref{eq:D2} tends to $(1-p_0)/(p_0\Omega)$ while the
left side diverges, so $\gamma_+<\infty$ always. Write $A:=(1-p_0)/(p_0\Omega)$. Whenever the interval is
nonempty, its upper endpoint satisfies
\[
\log(1+\gamma_+\Omega)=A-\frac{A}{1+p_0\gamma_+\Omega},
\qquad\text{so}\qquad
\gamma_+\le\frac{e^{A}-1}{\Omega},
\qquad\text{and}\qquad
\gamma_+=\frac{e^{A}}{\Omega}\big(1+o(1)\big)
\]
as $p_0\to0$ with $\Omega$ bounded.
\end{corollary}

\begin{proof}
Substituting $e^{-S_\gamma}=(1+\gamma\Omega)^{-1}$ into $\Phi$ gives
$\gamma\Phi(p_0,S_\gamma)=\gamma(1-p_0)/(1+p_0\gamma\Omega)$, and \eqref{eq:D2} with $c=0$ is
$S_\gamma\le\gamma\Phi(p_0,S_\gamma)$, which rearranges to \eqref{eq:window}. Writing $x=\gamma\Omega$, \eqref{eq:window} reads $w(x)\le(1-p_0)/\Omega$ with
\[
w(x):=\frac{(1+p_0x)\log(1+x)}{x}=\frac{\log(1+x)}{x}+p_0\log(1+x),
\]
so the solution set is a sublevel set of $w$. Now
\[
w'(x)=\frac{1}{1+x}\Big\{G(x)+p_0\Big\},\qquad
G(x):=\frac{x-(1+x)\log(1+x)}{x^2},
\]
and $G$ is increasing from $G(0^+)=-\tfrac12$ to $G(\infty)=0^-$, because
$G'(x)=\{(2+x)\log(1+x)-2x\}/x^3$ and the bracket vanishes at $0$ with derivative
$\log(1+x)-x/(1+x)\ge0$. Hence $G+p_0$ changes sign at most once and from negative to positive, so $w$ is
nonincreasing and then nondecreasing, and every sublevel set of $w$ is an interval. Since $w(0^+)=1$, the
solution set contains a neighbourhood of $0$ only if $\Omega\le1-p_0$; as $\omega_j\ge p_j$ gives $\Omega\ge1-p_0$
with equality only for vanishing weights, this never holds, so $\gamma_->0$. At the upper endpoint \eqref{eq:window}
holds with equality; with $x_+:=\gamma_+\Omega$, dividing by $p_0x_+$ gives
$\log(1+x_+)=A\,p_0x_+/(1+p_0x_+)=A-A/(1+p_0x_+)$, hence $x_+\le e^{A}-1$. For the asymptotic let $p_0\to0$ with
$\Omega\le\bar\Omega$. Then $A\ge(1-p_0)/(p_0\bar\Omega)\to\infty$, and $x=1/p_0$ satisfies \eqref{eq:window} once
$p_0$ is small, because $w(1/p_0)=2p_0\log(1+1/p_0)\to0$ while $(1-p_0)/\Omega\ge(1-p_0)/\bar\Omega$; so the interval
is nonempty and $p_0x_+\ge1$. The identity then gives $\log(1+x_+)\ge A/2$, so $p_0x_+\ge p_0(e^{A/2}-1)$, and
since $p_0\ge(1-p_0)/(A\bar\Omega)$,
\[
0\ \le\ A-\log(1+x_+)=\frac{A}{1+p_0x_+}\ \le\ \frac{A}{p_0e^{A/2}}\ \le\ \frac{A^2\bar\Omega}{(1-p_0)e^{A/2}}\ \longrightarrow\ 0,
\]
that is, $1+x_+=e^{A}(1+o(1))$, which is the stated asymptotic. (The regime $\Omega\to0$ at fixed $p_0$ is
excluded by $\Omega\ge1-p_0$.) The regime matters: with $k$ equal weights and $p_0\to1$ one has $p_0\Omega\to0$
while the interval is empty, so $p_0\Omega\to0$ alone does not give the asymptotic.
\end{proof}

Below $\gamma_-$ the certificate fails by definition of $\gamma_-$, and the linear branch of
Lemma~\ref{lem:excursion-finite}(a), which is the smaller bound for $\gamma$ below the crossing noted after that lemma,
would not rescue it: with $\gamma(1-p_0)$ in place of $S_\gamma$, \eqref{eq:D2} at $c=0$ reads
$1-p_0\le\Phi(p_0,\gamma(1-p_0))$, which fails for every $\gamma>0$ because $\Phi(p_0,y)<1-p_0$ for $y>0$. That regime
is exactly the one covered by the second-order
Theorem~\ref{thm:invariant-full}, and with $k=50$ equal weights $\gamma_-$ lies between $0.04$ and $0.24$ for
every $p_0\le0.4$, below the smallest step size at which the two theories are compared. The two statements are therefore
intended for complementary ranges of the step size; the second-order theorem holds below a threshold that its expansion
does not quantify, so they are not shown to cover every $\gamma<\gamma_+$.

\begin{table}[h]
\caption{The window $[\gamma_-,\gamma_+]$ of Corollary~\ref{cor:gamma-window} for $k=50$ equal repulsive weights
$\bar p=(1-p_0)/k$, as a function of the softmax weight $p_0$ of the positive pair, at $c\downarrow0$. ``None''
marks an empty window. The window contains the largest step size at which the attraction-last scheme is bounded in
Section~\ref{sec:experiments} ($\gamma=100$) when $p_0\le0.21$, and excludes the step size at which it fails
($\gamma=1000$) whenever $p_0\ge0.15$.}
\label{tab:gamma-window}
\centering
\small
\begin{tabular}{lcccccccc}
\toprule
$p_0$ & $0.05$ & $0.10$ & $0.15$ & $0.20$ & $0.25$ & $0.30$ & $0.40$ & $0.50$ \\
\midrule
$\gamma_-$ & $0.045$ & $0.051$ & $0.058$ & $0.068$ & $0.083$ & $0.105$ & $0.238$ & none \\
$\gamma_+$ & $3.4\cdot10^{8}$ & $2.0\cdot10^{4}$ & $758$ & $135$ & $42$ & $17$ & $3.2$ & none \\
\bottomrule
\end{tabular}
\end{table}

\begin{remark}[Anchors off the ray]
\label{rem:offray}
The collinear model is what Theorems~\ref{thm:finite-drift} and~\ref{thm:finite-ball} use, and it is the model
compared with the experiments in Appendix~\ref{app:tests}. Three exact consequences of the hyperbolic law of cosines
describe what changes when the anchors leave the ray; each is stated for a point $x$ with $\rho(x)\le R_0$ and a point
$y$ at radius $\rho>R_0$, with $\eta:=\sinh R_0/\sinh\rho$.
\emph{(i) Angle cone.} The ball $B(o,R_0)$ subtends at $y$ a cone of half-angle $\psi$ with $\sin\psi=\eta$, the
tangency configuration being a right triangle with hypotenuse $\rho$ and opposite side $R_0$. Hence the unit vector
$n$ at $y$ pointing away from $x$ and the outward radial unit vector $e$ satisfy $\sin\angle(e,n)\le\eta$ and
$1-\langle e,n\rangle\le\eta^2$.
\emph{(ii) Radial deficit.} For $y'=\Exp_y(hn)$ with $\vartheta=\angle(e,n)$, the law of cosines gives
$\cosh\rho(y')=\cosh\rho\cosh h+\sinh\rho\sinh h\cos\vartheta$, so
$\cosh(\rho+h)-\cosh\rho(y')=\sinh\rho\sinh h\,(1-\cos\vartheta)$ and, since
$\cosh b-\cosh a\ge(b-a)\sinh a$ for $b\ge a$ and $\rho(y')\ge\rho$ when $\cos\vartheta>0$,
\[
0\ \le\ (\rho+h)-\rho(y')\ \le\ \eta^2\sinh h .
\]
For the inward move $y''=\Exp_y(-hn)$ the same identity gives
$0\le\rho(y'')-(\rho-h)\le\eta^2\{\sinh\rho/\sinh(\rho-h)\}\sinh h$, which carries an extra factor of order $e^{h}$
that the outward bound does not, so an inward displacement has to be bounded before its radial part can be.
\emph{(iii) Monotonicity.} By (ii) each repulsive block increases the radius, so every intermediate point of the
repulsive phase has radius at least $\rho$ and (i) applies at each of them with the same $\eta$.
These facts bound the radial error of each block by a multiple of $\eta^2\le e^{-2(\rho-R_0)}/(1-e^{-2\rho})^2$,
exponentially small in the excess radius $\rho-R_0$, and Corollary~\ref{cor:pair-farfield} uses them to show that
the collinear coefficients are the leading terms for small $\gamma$. A finite-step statement off the ray would need
two further estimates that are not supplied here: off the ray the pre-block distances no longer satisfy
$\widetilde D_j=D_j+s_{<j}$ and $\widetilde D_0=D_0+s$ exactly, so the telescoping of
Lemma~\ref{lem:excursion-finite} and the comparison of roots in the proof of Theorem~\ref{thm:finite-drift} both
require distance-deficit bounds that depend on the excursion itself, and the pair-distance identities
\eqref{eq:tail-identity} and \eqref{eq:phi-identity} have to be replaced by inequalities. A finite-step invariant
ball for anchors off the ray is therefore left open, and the main text makes no claim about it.
\end{remark}

\begin{remark}[What the finite-step theory predicts, and what is measured]
\label{rem:finite-step-experiments}
Three consequences are tested in Section~\ref{sec:experiments} and Appendix~\ref{app:tests}, on the sequential scheme itself.
\emph{(i)} The excursion bound of Lemma~\ref{lem:excursion-finite}, proved for collinear anchors, holds for $99.98\%$,
$99.92\%$ and $99.96\%$ of the $4.9\cdot10^6$ examples recorded at $\gamma=1$, $10$ and $100$, whose anchors are not
collinear. In the collinear model it holds for every one of $200{,}000$ random configurations.
\emph{(ii)} The invariant ball of Theorem~\ref{thm:finite-ball}(a) has radius $R_0+2S_\gamma+2c$, which grows like
$2\log\gamma$; between $\gamma=1$ and $\gamma=100$ the reference curve of Figure~\ref{fig:ball}, anchored at the measured
radius $11.4$ at $\gamma=1$ with $\Omega\in[0.34,0.80]$, the range of the median $\Omega$ of far examples in the sequential diagnostic, rises to $17.9$ to $19.0$, against a measured late-training radius of $14.0$. The curve is a reference for the logarithmic dependence, not a
certified bound for these trajectories, whose per-step certificate is checked directly. In the collinear model, where the hypothesis can be checked at every step, no trajectory for which it holds leaves the ball (Appendix~\ref{app:tests}). The late-training radius is the mean over the
last $50$ of the $300$ epochs of the largest node radius in the epoch; the maximal radii of Table~\ref{tab:convfullb} are larger because they are maxima over all $300$ epochs.
\emph{(iii)} Corollary~\ref{cor:gamma-window} gives a threshold on the softmax weight of the positive pair above
which the certificate fails, decreasing with the step size: with $k=50$ equal weights, and at $c\downarrow0$, it is
$0.21$ at $\gamma=100$ and $0.14$ at $\gamma=1000$. In the sequential runs the median weight of far examples is $0.54$ at $\gamma=100$ and $0.47$ at $\gamma=1000$ before the first contact, so conditions (D1) and (D2) hold only for the far examples with small $p_0$ ($20\%$ and $22\%$ of them), while the far examples as a whole move inward at both step sizes. The upper end $\gamma_+$ of the window therefore limits the step sizes at which the certificate applies; it does not locate the loss of inward drift and does not predict the step size at which the sequential runs fail.
\end{remark}

\section{Direct tests of the theoretical statements}
\label{app:tests}

\begin{figure}[h]
\centering
\includegraphics[width=0.98\textwidth]{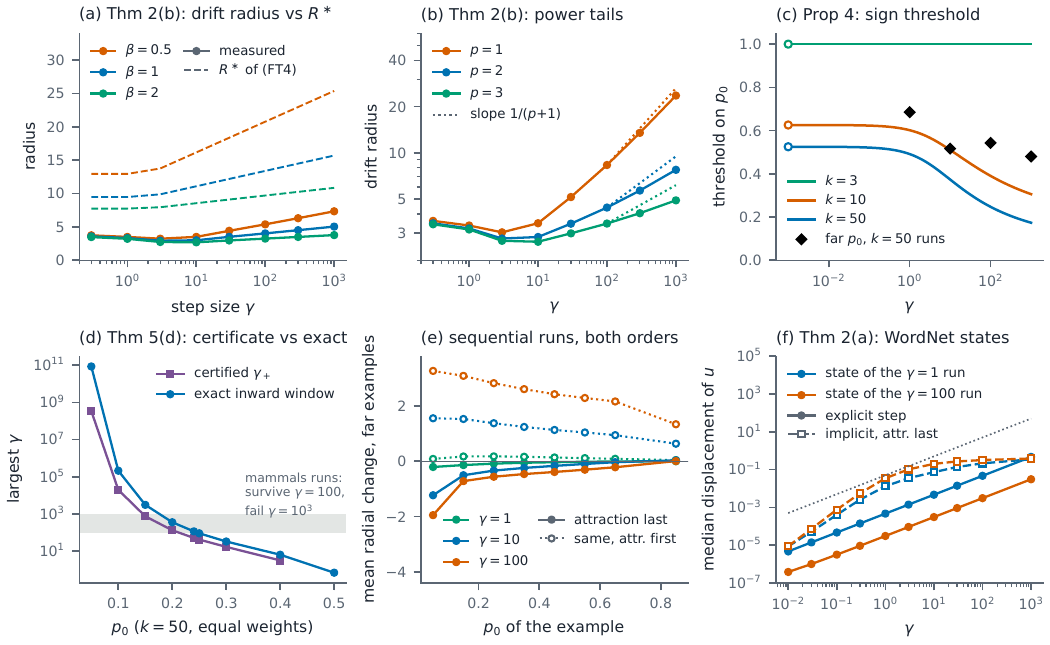}
\caption{Direct tests of five statements. (a) Theorem~\ref{thm:tail}(b), exponential tail: the radius beyond which the exact expected drift is negative at every tested angle (dots, worst of three anchor sets) and the sufficient radius $R^\ast$ of (FT4) (dashed). (b) Power tails: the measured drift radius, with dotted lines of slope $1/(p+1)$ through its value at $\gamma=100$. (c) Proposition~\ref{prop:order}: the value of $p_0$ at which the attraction-last displacement changes sign in the exact collinear model, against $\gamma$, with the second-order threshold as an open marker at the left and, as diamonds, the median $p_0$ of far examples in the sequential runs with $k=50$. (d) Theorem~\ref{thm:invariant}(d): the certified $\gamma_+$ and the end of the exact inward window of the collinear model, for $k=50$ equal weights. (e) Sequential scheme, attraction last: the mean radial change of far examples by $p_0$ (filled), and of the same examples processed with attraction first from the same start state (open). (f) From trained WordNet states: the median one-step displacement of the central node for the explicit example step and the implicit one, with a dotted line of slope one.}
\label{fig:theorytests}
\end{figure}

Each statement is tested here in the setting it assumes, by exact computation where that setting allows it, and then, where the statement has a counterpart in training, on the sequential runs of Section~\ref{sec:experiments}. Table~\ref{tab:tests} lists the tests. The code is \texttt{theory\_tests.py}, whose inner loops are the C kernels of \texttt{theory\_kernels.c}, compiled on first use, and \texttt{python theory\_tests.py all --procs 20} reruns every test of this section in about twenty minutes on twenty cores (Appendix~\ref{app:details}). Figure~\ref{fig:theorytests} shows five of them.

\begin{table}[h]
\caption{The direct tests of this appendix. Details and the full numbers are in the paragraphs below.}
\label{tab:tests}
\centering
\scriptsize
\setlength{\tabcolsep}{3pt}
\begin{tabular}{@{}p{0.13\textwidth}p{0.27\textwidth}p{0.55\textwidth}@{}}
\toprule
statement & setting and size & outcome \\
\midrule
Lemma~\ref{lem:reduction} & $\Hyp^2$ and $\Hyp^{10}$, seven block profiles, one and two endpoints, $240$ cases ($37$ collisions) & the lemma's point is the minimizer found by multistart numerical minimization (excess objective at most $5\cdot10^{-13}$, distance at most $3.2\cdot10^{-7}$) \\
Theorem~\ref{thm:tail}(b) & fixed anchors on $\Hyp^2$, $15$ configurations, $8$ step sizes, $3$ anchor sets & exact expected drift negative beyond $R^\ast$ at every tested angle, (FT2) holds beyond $R^\ast$ in all $345$ checks, measured drift radius below $R^\ast$ everywhere \\
Theorem~\ref{thm:tail}, trajectories & synthetic task of Figure~\ref{fig:frontier}, twenty seeds & the rows of Figure~\ref{fig:frontier} and Figure~\ref{fig:tail} \\
Theorem~\ref{thm:tail}(a),(c) & two trained WordNet states, $2000$ examples, $10$ step sizes & explicit displacement equals $\gamma$ times the force, slope $1.000$ in $\gamma$, the bound of (c) holds on every step that ends below radius $34$ \\
Proposition~\ref{prop:flat}(b) & $2000$ WordNet anchor sets per state, node moved outside the anchor ball & both bounds hold (largest ratio $0.0021$), decay slopes $-1.00$ and $-2.00$, radial step outward in $38$ to $42\%$ \\
Proposition~\ref{prop:flat}(c) & $14{,}779$ explicit steps and $1.5\cdot10^{7}$ sequential examples & the exact criterion predicts the sign of the radial change of every explicit step and of all but $56$ of the sequential examples \\
Proposition~\ref{prop:order} & exact collinear model, $k\in\{3,5,10,20,50\}$, $\gamma$ from $10^{-3}$ to $10^3$ & thresholds reproduced to $4\cdot10^{-5}$ at $\gamma=10^{-3}$, remainder of order $\gamma^3$, attraction first outward at every weight and step size \\
Theorem~\ref{thm:invariant}(a),(b) & collinear model, $200{,}000$ configurations & no violation of either bound, no certified example moves inward by less than $c$ \\
Theorem~\ref{thm:invariant}(c),(d) & collinear model, trajectories of $20{,}000$ examples, twenty seeds & no trajectory leaves the ball when the hypothesis holds, exact inward window $2.3$ to $4.1$ times the certified $\gamma_+$ for $p_0$ from $0.15$ to $0.24$ \\
Theorem~\ref{thm:invariant}(a),(b), training & sequential scheme on mammals, five seeds, $300$ epochs & excursion bound on $99.2$ to $99.98\%$ of examples, every far example satisfying (D1),(D2) inward by $c$ at $\gamma\le100$, inward drift beyond the weights of the collinear-model window (Table~\ref{tab:seqdiag}) \\
\bottomrule
\end{tabular}
\end{table}

\paragraph{Lemma~\ref{lem:reduction}.} For $240$ random configurations in $\Hyp^2$ and $\Hyp^{10}$ (hyperboloid model), with the softmax attractive and repulsive blocks, the distance, the squared distance, the logistic profile of the synthetic task, the margin hinge and an exponential-tail force, and with one or two free endpoints, the proximal objective was minimized by Powell's method from three starts, one of them the lemma's point. The lemma's point was never worse than the best minimizer found by more than $4.9\cdot10^{-13}$ in the objective, and the best minimizer lay within $3.2\cdot10^{-7}$ of it in tangent coordinates. The $37$ collision cases, attractive blocks with $D/\gamma$ below $f'_+(0)$, land on the anchor as stated, and for two free endpoints the pair meets at the midpoint.

\paragraph{Theorem~\ref{thm:tail}(b): the drift in its own model.} For one point against twenty fixed anchors in $B(o,R_0)\subset\Hyp^2$, each step processes $m$ terms, each attractive with probability $p_a$ (profile $\log(1+e^{\delta-1})$, so $c_a=1/2$) or repulsive with force exactly $G_rq(\delta)$, the envelope of Assumption~\ref{ass:tail} attained. The implicit update of each term is the geodesic move of Lemma~\ref{lem:reduction}, computed with a convergent root solver, and the expected radial change is summed exactly over the $(2\cdot20)^m$ term sequences on a grid of radii and angles (step $0.05$ and $90$ angles for one term per step, $0.1$ and $36$ for two). Fifteen configurations vary one constant at a time from $(\tau,\beta,R_0,G_r,p_a,m)=(4,1,1,1,\tfrac12,1)$, and three power tails replace the exponential one; here $p_a$ is the probability that one term is attractive, so with $m=2$ the step contains an attractive term with probability $\tfrac34$, which is the value that enters $R^\ast$. In all $15\times8$ configurations and step sizes, and for each of three anchor sets, the radius beyond which the drift is negative at every tested angle lies below $R^\ast$ of (FT4) or (FT6), and at every grid radius beyond $R^\ast$ the drift is below the bound $-\tfrac38p_ah_\gamma$ of (FT2), by at least $0.06$, in the $345$ cases in which $R^\ast$ lies inside the grid (all but $p=1$ at $\gamma\ge10$). Table~\ref{tab:thm2drift} gives the radii. The measured radius has the form of $R^\ast$ with smaller coefficients: for the exponential tail with $p_a=\tfrac12$ it grows by $0.44/\beta$ per unit of $\log\gamma$ over $\gamma\in[30,10^3]$ ($0.438$, $0.835$ and $0.228$ for $\beta=1$, $0.5$ and $2$) and moves by $0.44$ per unit of $\tau$, against $1/\beta$ and $1$ for $R^\ast$, and for the power tails its growth exponent over $\gamma\in[100,10^3]$ is $0.45$, $0.25$ and $0.15$ for $p=1,2,3$, at most the single-step scale $1/(p+1)$ and below the $1/p$ of $R^\ast$. The proof credits an attractive term with a pull of at most one unit per step ($h_\gamma=\min\{1,\gamma c_a\}$), while at large $\gamma$ an implicit attractive step moves the point to within unit distance of its anchor, and this is one source of the difference. The constant $p_a$ has the largest effect on the measured radius ($7.7$ at $p_a=\tfrac14$ against $2.7$ at $\tfrac34$, $\gamma=10^3$) and a small one on $R^\ast$.

\begin{table}[h]
\caption{Theorem~\ref{thm:tail}(b) in its own model: the radius beyond which the exact expected drift of the implicit update is negative at every tested angle (worst of three anchor sets) and the sufficient radius $R^\ast$ of (FT4) and (FT6), at three step sizes, with the measured growth rate (exponential tails: per unit of $\log\gamma$ over $\gamma\ge30$; power tails: exponent in $\gamma$ over $\gamma\ge100$) and the corresponding coefficient of $R^\ast$. The last column counts the grid checks beyond $R^\ast$ at which (FT2) holds, out of the $8\times3$ step sizes and anchor sets in which $R^\ast$ lies inside the grid of radii; for $p=1$ it lies outside the grid at $\gamma\ge10$, which leaves $9$.}
\label{tab:thm2drift}
\centering
\scriptsize
\setlength{\tabcolsep}{3.5pt}
\begin{tabular}{@{}lccccccccc@{}}
\toprule
 & \multicolumn{2}{c}{$\gamma=10$} & \multicolumn{2}{c}{$\gamma=100$} & \multicolumn{2}{c}{$\gamma=10^3$} & \multicolumn{2}{c}{growth} & (FT2) \\
\cmidrule(lr){2-3}\cmidrule(lr){4-5}\cmidrule(lr){6-7}\cmidrule(lr){8-9}
configuration & measured & $R^\ast$ & measured & $R^\ast$ & measured & $R^\ast$ & measured & $R^\ast$ & holds \\
\midrule
base: exponential, $\tau=4$, $\beta=1$ & $2.98$ & $11.1$ & $4.01$ & $13.4$ & $5.03$ & $15.7$ & $0.44$ & $1.00$ & 24/24 \\
$\tau=2$ & $2.23$ & $9.1$ & $3.16$ & $11.4$ & $4.14$ & $13.7$ & $0.42$ & $1.00$ & 24/24 \\
$\tau=6$ & $3.84$ & $13.1$ & $4.89$ & $15.4$ & $5.94$ & $17.7$ & $0.45$ & $1.00$ & 24/24 \\
$\beta=0.5$ & $3.49$ & $16.2$ & $5.37$ & $20.8$ & $7.32$ & $25.4$ & $0.83$ & $2.00$ & 24/24 \\
$\beta=2$ & $2.67$ & $8.5$ & $3.23$ & $9.7$ & $3.76$ & $10.8$ & $0.23$ & $0.50$ & 24/24 \\
$R_0=0.5$ & $2.84$ & $10.6$ & $3.84$ & $12.9$ & $4.87$ & $15.2$ & $0.44$ & $1.00$ & 24/24 \\
$R_0=2$ & $3.21$ & $12.1$ & $4.30$ & $14.4$ & $5.30$ & $16.7$ & $0.43$ & $1.00$ & 24/24 \\
$G_r=0.5$ & $2.71$ & $10.4$ & $3.71$ & $12.7$ & $4.72$ & $15.0$ & $0.43$ & $1.00$ & 24/24 \\
$G_r=2$ & $3.26$ & $11.8$ & $4.32$ & $14.1$ & $5.34$ & $16.4$ & $0.44$ & $1.00$ & 24/24 \\
$p_a=0.25$ & $4.69$ & $11.8$ & $6.15$ & $14.1$ & $7.69$ & $16.4$ & $0.66$ & $1.00$ & 24/24 \\
$p_a=0.75$ & $1.76$ & $10.7$ & $2.24$ & $13.0$ & $2.75$ & $15.3$ & $0.22$ & $1.00$ & 24/24 \\
$m=2$ & $3.10$ & $11.4$ & $4.07$ & $13.7$ & $5.12$ & $16.0$ & $0.45$ & $1.00$ & 24/24 \\
power tail $p=1$ & $3.48$ & $165.0$ & $8.33$ & $1605.0$ & $23.60$ & $1.6\cdot10^{4}$ & $0.45$ & $1.00$ & 9/9 \\
power tail $p=2$ & $2.83$ & $17.6$ & $4.40$ & $45.0$ & $7.75$ & $131.5$ & $0.25$ & $0.50$ & 24/24 \\
power tail $p=3$ & $2.64$ & $10.4$ & $3.46$ & $16.7$ & $4.90$ & $30.2$ & $0.15$ & $0.33$ & 24/24 \\
\bottomrule
\end{tabular}

\end{table}

\paragraph{Theorem~\ref{thm:tail}: the trajectories with twenty seeds.} The synthetic runs of Figure~\ref{fig:frontier} and Figure~\ref{fig:tail} were repeated with twenty seeds, each drawing its own anchors and term sequence, with seed $1$ reproducing the single-seed runs of \texttt{tail.json} and \texttt{synth.json} (to $4\cdot10^{-11}$). The explicit maximum reaches the clamp in every seed from $\gamma\approx32$ on the exponential and $p=2$ tails and from $\gamma\approx16$ on $p=1$. The implicit maximum stays below it in every seed up to $\gamma=10^3$ on the exponential tail (worst seed $13.5$, median $13.1$), up to $\gamma\approx500$ on $p=2$ (three of twenty seeds reach it at $10^3$, median $33.1$), and up to $\gamma\approx32$ on $p=1$, where every seed fails at $\gamma\approx63$. Over the passing points at $\gamma\ge10$ the slope of $\log(\max-\tau)$ against $\log\gamma$ has median $0.36$ (range $0.35$ to $0.38$) for $p=2$ and $0.53$ ($0.51$ to $0.55$) for $p=1$. Clipping at step length one stays bounded in every seed on the exponential tail (worst $13.7$), has median slope $0.41$ ($0.31$ to $0.44$) on $p=2$ with its first seed failure at $\gamma\approx500$, and on $p=1$ one seed fails at $\gamma\approx16$ and nineteen from $32$.

\paragraph{Theorem~\ref{thm:tail}(a),(c) on WordNet states.} From the final embeddings of the attraction-last runs at $\gamma=1$ and $\gamma=100$ (seed $0$), $2000$ training examples were drawn with the training sampler, and each was stepped once at ten step sizes from $10^{-2}$ to $10^3$. One explicit step of the repulsive term with the largest weight moves the node by $\gamma$ times that weight, as (a) states: the measured displacement agrees to relative accuracy $5\cdot10^{-5}$ from the $\gamma=1$ state, and from the $\gamma=100$ state to $10^{-4}$ for $98\%$ of the steps, the others starting beyond radius $10$ and deviating by at most $10^{-2}$, where float64 ball coordinates resolve the distance between nearby points less accurately. Its median displacement grows with slope $1.000$ in $\gamma$, and the lower bound of (c), in the form $\rho(u^+)\ge\rho(u)+\gamma p_j-2\rho(w_j)$, holds for every one of these steps that ends below radius $34$ ($86\%$ of the $40{,}000$). At $\gamma=100$ that single-term step takes $31\%$ of the examples to the clamp from the $\gamma=1$ state and $56\%$ from the $\gamma=100$ state, and at $\gamma=10^3$ $93\%$ and $85\%$. From the $\gamma=1$ state, the full explicit example step, whose gradient norm has median $4.7\cdot10^{-4}$, also grows with slope $1.000$ and reaches the clamp in $1.7\%$ of the examples at $\gamma=10^3$, while the implicit example with attraction last moves the node by a median $0.073$, $0.21$ and $0.35$ at $\gamma=10$, $100$ and $10^3$ (slope $0.33$), by at most $2.4$ over all step sizes ($2.3$ at $\gamma=100$), and never beyond radius $11.2$. From the $\gamma=100$ state the implicit median is $0.32$ at $\gamma=100$ and the largest move $4.5$, and no implicit step ends beyond radius $13.43$, the largest starting radius among the sampled nodes.

\paragraph{Proposition~\ref{prop:flat}(b),(c) on WordNet configurations.} For each of the $2000$ examples, the anchors $v,w_1,\dots,w_{50}$ are kept at their trained positions, $R_0$ is the largest anchor radius, and the node is placed on its own radial direction at radius $R_0+\delta$, $\delta\in\{0.25,\dots,16\}$. The gradient is computed in closed form from hyperbolic trigonometry, stable at any radius, and agrees with the ball-coordinate gradient to $10^{-12}$ where both apply. Both bounds of (b) hold with a large margin: the largest ratio of the force to $2(1-p_0)\eta$ is $0.0021$ and of the radial component to $(1-p_0)\eta^2$ is $9\cdot10^{-6}$, because most anchors lie well inside the radius $R_0$ that enters $\eta$. The median decay slopes in $\delta$ are $-1.000$ and $-2.000$. The radial component of the gradient step points outward in $38\%$ of the configurations of the $\gamma=1$ state and $42\%$ of the $\gamma=100$ state, at every $\delta$, so both signs occur on real configurations, as (b) states. For (c), the exact criterion was evaluated on $9{,}328$ and $5{,}451$ explicit gradient steps whose tangent vector is known in closed form (both radii below $25$), and it predicts the sign of every radial change, with the identity for $\cosh r^+$ holding to $3.6\cdot10^{-6}$. On the sequential runs below it predicts the sign for all but $56$ of the $1.5\cdot10^{7}$ recorded examples (below).

\paragraph{Proposition~\ref{prop:order} in its own model.} The two-endpoint frozen-coupling example was computed exactly, one scalar root per block without expansion in $\gamma$, for fresh anchors on the inward radial ray and equal repulsive weights (far field, $D_0=60$, so that the attractive cap is inactive). At $\gamma=10^{-3}$ the displacement divided by $\gamma^2$ agrees with the two coefficients of the proposition to $0.17\%$ at every weight away from the threshold, the remainder scales with exponent $3.00$ in $\gamma$, and the sign of the attraction-last displacement changes at $p_0=0.7619$, $0.6256$, $0.5624$ and $0.5249$ for $k=5$, $10$, $20$ and $50$, against $0.7619$, $0.6257$, $0.5624$ and $0.5250$ from the formula, while for $k=3$ it is inward at every weight. With unequal weights (Dirichlet, $8{,}523$ configurations away from the thresholds) the general two-endpoint coefficients of Proposition~\ref{prop:two-endpoint-order-obstruction} are reproduced to $0.9\%$ with the same sign in every case. Beyond small $\gamma$ the model keeps the sign pattern: at every $\gamma$ up to $10^3$ attraction first moves the node outward at every weight, attraction last leaves it at a smaller radius than attraction first for every weight, and attraction last is inward below a threshold that falls with $\gamma$, for $k=50$ from $0.525$ to $0.491$, $0.373$, $0.247$ and $0.173$ at $\gamma=1$, $10$, $100$ and $10^3$, and for $k=10$ from $0.626$ to $0.602$, $0.510$, $0.390$ and $0.306$ (Figure~\ref{fig:theorytests}(c)). These computations stay inside the model of the proposition. Full training at large $\gamma$, with moving, non-collinear anchors and unequal weights, is outside it, and the sequential diagnostic below measures what happens there.

\paragraph{Theorem~\ref{thm:invariant}(a),(b) in its own model.} Over $200{,}000$ random collinear configurations ($k\in\{10,50\}$, Dirichlet weights of three concentrations, $\gamma$ from $10^{-2}$ to $10^4$, $c\in\{0.01,0.1,0.5\}$, $D_0$ satisfying (D1)), no configuration violates $s\le\min\{\gamma(1-p_0),S_\gamma\}$ or $h_0\le H_\gamma$, and all $17{,}525$ configurations that satisfy (D2) move inward by at least $c$. The excursion bound is nearly attained ($s/S_\gamma$ has median $0.93$ and $99$th percentile $0.997$), and the certificate covers $46\%$ of the configurations that move inward by at least $c$.

\paragraph{Theorem~\ref{thm:invariant}(c),(d) in its own model.} For $k=50$ equal weights and $c\downarrow0$, Table~\ref{tab:window} compares the certified window of Corollary~\ref{cor:gamma-window} with the range of $\gamma$ over which the exact collinear example moves the node inward. The exact window ends between $\gamma=3126$ and $3162$, between $363$ and $367$ and between $117$ and $119$ for $p_0=0.15$, $0.20$ and $0.24$ (the last passing point and the next point of a grid with $200$ points per decade), against the certified $758$, $135$ and $52$, a factor of $2.3$ to $4.1$, and the certificate with the exact excursion $s$ in place of $S_\gamma$ reproduces the exact window at every weight, so in this model the whole gap comes from the bound $s\le S_\gamma$, although $s/S_\gamma$ is $0.97$ to $0.98$ at $\gamma_+$: the window depends exponentially on the excursion. Trajectories of $20{,}000$ examples with fresh collinear anchors inside $B(o,4)$ (twenty seeds, twelve step sizes from $0.3$ to $10^6$, three weight regimes near $p_0=0.15$, $0.20$ and $0.24$, started at radius $5$ or $24$) never leave the ball $\max\{\rho(u_0),R_0+2S_\gamma+2c\}$ when the hypothesis of (c) holds, and every example at which (D2) holds beyond $R_0+S_\gamma+2c$ moves inward by at least $c$. They stay bounded up to $\gamma=3000$, $300$ and $100$ in the three regimes and reach the clamp within the $20{,}000$ examples above these step sizes, the transition that the exact window locates, and the late maximal radius, $8.3$ at $\gamma=100$ for $p_0\approx0.20$, lies well inside the ball of radius $13.2$.

\begin{table}[h]
\caption{The certified window of Theorem~\ref{thm:invariant}(d) against the exact collinear model, $k=50$ equal weights, $c\downarrow0$. ``Exact (grid)'' is the largest point of a grid with $200$ points per decade at which the exact example still moves the node inward (the root lies between it and the next grid point, $1.2\%$ higher), and ``with exact $s$'' is the end of the certified window when the exact excursion replaces $S_\gamma$. ``None'' marks an empty certified window.}
\label{tab:window}
\centering
\small
\begin{tabular}{@{}lccccc@{}}
\toprule
$p_0$ & $\gamma_-$ (certified) & $\gamma_+$ (certified) & exact (grid) & with exact $s$ & exact$/\gamma_+$ \\
\midrule
$0.05$ & $0.045$ & $3.4\cdot10^{8}$ & $8.5\cdot10^{10}$ & $8.5\cdot10^{10}$ & $248.4$ \\
$0.10$ & $0.051$ & $2.0\cdot10^{4}$ & $2.1\cdot10^{5}$ & $2.1\cdot10^{5}$ & $10.7$ \\
$0.15$ & $0.058$ & $758$ & $3126$ & $3126$ & $4.1$ \\
$0.20$ & $0.068$ & $135$ & $363$ & $363$ & $2.7$ \\
$0.24$ & $0.080$ & $52.1$ & $117$ & $117$ & $2.3$ \\
$0.25$ & $0.083$ & $42.4$ & $92.3$ & $92.3$ & $2.2$ \\
$0.30$ & $0.105$ & $17.2$ & $33.5$ & $33.5$ & $1.9$ \\
$0.40$ & $0.238$ & $3.24$ & $6.53$ & $6.53$ & $2.0$ \\
$0.50$ & none & none & $0.708$ & $0.708$ & none \\
\bottomrule
\end{tabular}

\end{table}

\paragraph{Theorem~\ref{thm:invariant}(a),(b) in the sequential scheme.} The sequential scheme of the main tables was re-implemented in C (\texttt{theory\_kernels.c}), line for line from the compiled kernel, with a shadow table for the writes of an example so that the same code can also evaluate the other term order from the same start state without applying it. With the example stream of the principal runs (same seeds, same random calls) it reproduces them: at $\gamma=1$, $10$ and $100$ the worst-seed late-training radius is $11.36$, $11.67$ and $14.00$, the values of Figure~\ref{fig:ball}, and the mean MAP is $0.607$, $0.371$ and $0.343$ against the reported $0.607$, $0.371$ and $0.347$ (the last differs by $0.004$, see below). Every example of the second half of each run was recorded ($4.9\cdot10^6$ per step size over five seeds), and at $\gamma=10^3$ every example of the epochs before the first one that ends with a node beyond radius $34$. ``Far'' means the top decile of the pre-example radius. Table~\ref{tab:seqdiag} gives the statistics. The excursion bound of (a), which the theorem proves for collinear anchors, holds for $99.2$ to $99.98\%$ of the examples, and $h_0\le H_\gamma$ for all of them. Conditions (D1) and (D2) with $c=0.1$ hold for $0.03\%$, $17\%$, $20\%$ and $22\%$ of far examples at $\gamma=1$, $10$, $100$ and $10^3$; the anchors of training are not collinear, so this is a check of the conditions and of the conclusion on examples outside the theorem's model, not an application of the theorem. Every far example satisfying them moves inward by at least $c$ at $\gamma\le100$ ($99.5\%$ at $10^3$), although the radius precondition $\rho(u)\ge R_0+S_\gamma+2c$ of the theorem, with $R_0$ the largest anchor radius of the example, holds for fewer than $5\%$ of the far examples. The remaining far examples move inward on average as well, by $0.13$ at $\gamma=10$ and $0.29$ at $\gamma=100$. The median weight of the positive pair among far examples is $0.69$, $0.51$, $0.54$ and $0.47$, where the collinear equal-weight model gives no certified window, so the inward drift of training extends beyond the weights the certificate covers.

\begin{table}[h]
\caption{The sequential scheme with attraction last on WordNet mammals ($k=50$, five seeds, $300$ epochs, convergent root solver): means over seeds of the statistics of the recorded examples. ``Far'': top decile of the pre-example radius. ``Same examples, attraction first'': the radial change the same example would produce from the same start state with attraction first, computed and not applied. ``Far node per epoch'': the radial change a node in the top decile of radius at the start of an epoch receives during that epoch, as the central node of its own examples, as a negative of other examples, as the positive partner of other examples, and in total (net). The rows for (D1) and (D2) use $c=0.1$. The three role rows do not sum exactly to the net row: in the rare examples (about $0.07\%$) whose single rejection-resampling pass leaves a negative equal to the central node or to the positive partner, the repulsive move of that negative is discarded by the applied update (the later write of the same node overrides it) but is still counted in the ``as negative'' row, whose mean therefore differs from the applied moves by about $-0.005$ at $\gamma=10$ and $-0.006$ at $\gamma=100$; the net row is the measured change. $^\dagger$At $\gamma=10^3$ the statistics cover the epochs before the first one that ends with a node beyond radius $34$, and the per-epoch rows epochs $2$ to $6$.}
\label{tab:seqdiag}
\centering
\scriptsize
\setlength{\tabcolsep}{4pt}
\begin{tabular}{@{}lcccc@{}}
\toprule
$\gamma$ & $1$ & $10$ & $100$ & $10^3$$^\dagger$ \\
\midrule
MAP (mean) & $0.607$ & $0.371$ & $0.343$ & $0.045$ \\
late radius, worst seed & $11.36$ & $11.67$ & $14.00$ & $35.23$ \\
$s\le\min\{\gamma(1-p_0),S_\gamma\}$ & $99.98$\% & $99.92$\% & $99.96$\% & $99.18$\% \\
$h_0\le H_\gamma$ & $100.00$\% & $100.00$\% & $100.00$\% & $100.00$\% \\
median $s/S_\gamma$, far & $0.90$ & $0.77$ & $0.70$ & $0.67$ \\
median $p_0$, far & $0.69$ & $0.51$ & $0.54$ & $0.47$ \\
median $\Omega$, far & $0.34$ & $0.61$ & $0.64$ & $0.80$ \\
(D1) and (D2) hold, far & $0.03$\% & $16.9$\% & $19.9$\% & $22.0$\% \\
of those, inward by $\ge c$ & $100.0$\% & $100.0$\% & $100.0$\% & $99.5$\% \\
mean radial change, far & $-0.019$ & $-0.294$ & $-0.641$ & $-1.051$ \\
\;\; same examples, attraction first & $+0.086$ & $+1.073$ & $+2.243$ & $+3.557$ \\
far node per epoch: as central node & $-0.081$ & $-0.935$ & $-2.344$ & $-4.568$ \\
\;\; as negative of other examples & $+0.076$ & $+0.700$ & $+1.813$ & $+4.343$ \\
\;\; as positive partner & $0.000$ & $-0.003$ & $-0.113$ & $-0.736$ \\
\;\; net & $-0.005$ & $-0.233$ & $-0.638$ & $-0.953$ \\
\bottomrule
\end{tabular}

\end{table}

\paragraph{Proposition~\ref{prop:flat}(c) and the term order on the sequential runs.} On the attraction-last runs with $k=50$, the exact criterion of Proposition~\ref{prop:flat}(c), evaluated on the net displacement of each example, predicts the sign of the radial change for all $9.8\cdot10^6$ examples at $\gamma\le10$, for all but $27$ of $4.9\cdot10^6$ at $\gamma=100$ and for all but $29$ of $2.2\cdot10^5$ at $\gamma=10^3$, evaluated where both radii are below $25$ (with $k=10$, for all but $5$ of $9.8\cdot10^6$). The exceptions found in the per-example samples saved with the runs all start beyond radius $12.5$, where the M\"obius form of the logarithm in float64 ball coordinates loses the length and direction of short displacements. The runs with attraction first have more exceptions ($0.15$ to $0.74\%$ of the examples evaluated), all beyond radius $12.6$ in the samples, and at $\gamma\le3$ most of their examples lie beyond radius $25$ and are not evaluated. The same evaluation also splits the mean radial change of far examples into the signed radial part $A$ and a transverse part: the transverse part is at most $3\cdot10^{-5}$ in every seed at $\gamma\le100$, because from a far node almost every anchor lies in the inward direction, so the mean radial change is the signed radial term, $-0.019$, $-0.29$ and $-0.64$ at $\gamma=1$, $10$ and $100$. The same far examples processed with attraction first from the same start state would move outward, by $0.086$, $1.07$ and $2.24$, and in $99.97$ to $99.98\%$ of them attraction last gives the smaller radius. By bins of $p_0$ (Figure~\ref{fig:theorytests}(e)), attraction last moves far examples inward in every bin below $0.7$ at every step size, and attraction first moves them outward in every bin. In the exact collinear model the attraction-last threshold at $\gamma=10$ and $100$ is $0.37$ and $0.25$ for $k=50$, so the order acts in training over a wider range of weights than the model predicts, with the same sign pattern. The $k=10$ runs, read against the $k$ dependence of the thresholds, show the same shift. Their far examples have a median $p_0$ of $0.94$ and $0.92$ at $\gamma=1$ and $10$, above the model thresholds $0.60$ and $0.51$, and attraction last moves them inward in every bin of $p_0$, including the bin above $0.7$ where it is outward at $k=50$, while attraction first moves them outward in every bin. Fewer negatives raise the model threshold, and in training they widen the range of weights over which far nodes move inward.

\paragraph{A node's other roles.} The theory follows the central node of an example against its anchors. In training a node is also a positive partner and, about $278$ times per epoch, a negative of other examples, and each of these moves it too. Per epoch, a node in the top decile of radius moves inward by $0.08$, $0.93$ and $2.34$ at $\gamma=1$, $10$ and $100$ as the central node of its own examples (about $4.6$ of them), outward by $0.08$, $0.70$ and $1.81$ as a negative, and inward by less than $0.12$ as a positive partner. The outward displacements received as a negative offset $75$ to $93\%$ of the inward drift, and the one-node theory does not describe them. At $\gamma=10^3$, over epochs $2$ to $6$ (the first starts from the near-zero initialization), the two are $-4.6$ and $+4.3$, far examples still move inward on average in the epochs before contact ($-1.05$), and the first epoch that ends with a node beyond radius $34$ is epoch $2$ to $15$, after rare large outward moves: in one example of seed $0$, in its third epoch, a node moves from radius $13.2$ to the clamp while one negative carries almost all of the softmax weight ($\Omega=7.7\cdot10^8$). The failure at $\gamma=10^3$ is therefore not a reversal of the drift that Theorem~\ref{thm:invariant} describes, and it involves the whole embedding.

\paragraph{Scalar roots of the first release.} The compiled kernels of the first release solved each block equation by a Newton iteration whose safeguard accepted any step that stayed inside the current bracket. Across a steep root, which the block equations have at large step sizes, that iteration can alternate between the two sides of the root and stop after its sixty iterations away from it. On $408{,}000$ block equations formed from $1000$ sampled examples of each of the two trained states above, at $\gamma=1$, $10$, $100$ and $10^3$, it misses one root, at $\gamma=100$, by $7.9$ in the change of the pair's distance, of which each endpoint moves half. The released kernels now use the rtsafe safeguard, which takes a bisection step whenever a Newton step leaves the bracket or fails to halve the previous step, and they agree with \texttt{brentq} to $3\cdot10^{-14}$ on the same equations. Counting during training the block solves at which the two iterations differ by more than $10^{-9}(1+|\text{root}|)$, including the unapplied solves of the other order on recorded examples, gives $1.1\cdot10^{-8}$ of them at $\gamma=10$, $3.4\cdot10^{-5}$ at $\gamma=100$ and $3.1\cdot10^{-6}$ at $\gamma=10^3$ with attraction last, and none at $\gamma=3$ and $4.3\cdot10^{-4}$ at $\gamma=10$ with attraction first, where every seed reaches boundary contact in its second epoch. The largest difference is $8.1$ at $\gamma=100$ and $8.8$ at $\gamma=10^3$. Table~\ref{tab:solver} reruns the attraction-last configurations at $\gamma=10$, $30$, $100$ and $10^3$ and the other two orders at $\gamma=3$ and $10$, where their windows end: no failure count changes, and the configurations that survive change their mean MAP by at most $0.004$ and their worst late-training radius by at most $0.03$. The C port reproduces the reported runs with $k=50$ to $10^{-8}$ in every seed at $\gamma=1$ and $10$ with attraction last. With the convergent roots, per-seed MAPs differ from the reported ones by up to $0.011$ where the first-release iteration misses roots ($\gamma=100$), by up to $0.005$ with attraction first at $\gamma=3$, whose nodes are near the clamp, and by up to $0.08$ in runs that reach it. The random order is not compared per seed, because the C port uses a different random stream for it. The tables of the paper report the first-release runs.

\begin{table}[h]
\caption{The configurations of Table~\ref{tab:conv} that the root solver can affect, as reported (numba kernel, first-release root iteration), rerun with the C port and the same iteration, and rerun with a convergent iteration: mean MAP over five seeds, worst-seed late-training radius, and failed seeds; n/r: not run.}
\label{tab:solver}
\centering
\scriptsize
\setlength{\tabcolsep}{3.5pt}
\begin{tabular}{@{}llccccccccc@{}}
\toprule
 & & \multicolumn{3}{c}{reported (numba, first release)} & \multicolumn{3}{c}{C port, first-release roots} & \multicolumn{3}{c}{C port, convergent roots} \\
\cmidrule(lr){3-5}\cmidrule(lr){6-8}\cmidrule(lr){9-11}
order & $\gamma$ & MAP & late radius & failed & MAP & late radius & failed & MAP & late radius & failed \\
\midrule
attr.\ last & $10$ & $0.371$ & $11.67$ & 0/5 & $0.371$ & $11.67$ & 0/5 & $0.371$ & $11.67$ & 0/5 \\
attr.\ last & $30$ & $0.345$ & $12.78$ & 0/5 & n/r & n/r & n/r & $0.345$ & $12.80$ & 0/5 \\
attr.\ last & $100$ & $0.347$ & $14.00$ & 0/5 & $0.344$ & $14.00$ & 0/5 & $0.343$ & $14.00$ & 0/5 \\
attr.\ last & $1000$ & $0.047$ & $35.23$ & 5/5 & $0.050$ & $35.23$ & 5/5 & $0.045$ & $35.23$ & 5/5 \\
attr.\ first & $3$ & $0.259$ & $33.81$ & 0/5 & $0.260$ & $33.81$ & 0/5 & $0.260$ & $33.81$ & 0/5 \\
attr.\ first & $10$ & $0.092$ & $35.18$ & 5/5 & $0.112$ & $35.17$ & 5/5 & $0.118$ & $35.07$ & 5/5 \\
random & $3$ & $0.260$ & $33.79$ & 0/5 & n/r & n/r & n/r & $0.258$ & $33.79$ & 0/5 \\
random & $10$ & $0.138$ & $35.16$ & 5/5 & n/r & n/r & n/r & $0.144$ & $35.04$ & 5/5 \\
\bottomrule
\end{tabular}

\end{table}

\paragraph{What these tests do not establish.} Every test above either stays inside the setting of the statement it tests or reports, for the sequential runs, quantities that the statements define but do not predict. None of them bears on a statement for a whole embedding, and the role decomposition above measures the balance that such a statement would have to control without proving it.

\paragraph{Results outside the scope of the theory.} The following results are reported without a theoretical account and are left to future work. \emph{Accuracy:} which method has the highest peak or grid mean (Table~\ref{tab:conv}), and why projection, ahead on reconstruction, drops on held-out link prediction on the two graphs from $\gamma=3$ (Table~\ref{tab:lp}). \emph{Radius-control baselines:} weight decay, clipping, the placement of the rescaling of \citet{bdeir2025}, on the free variable of the Euclidean parameterization or after each step, and the default projection of the geoopt implementation (Table~\ref{tab:extra}). \emph{Generalization:} the held-out gap on the nouns, where the fixed-step scheme reaches the lowest training loss and a lower held-out MAP than projection, weight decay being ahead at $\gamma=1$ and behind at $\gamma=10$ on the graphs, and the smaller peak gain at larger dimension (Table~\ref{tab:dims}). \emph{Euclidean space:} the order effect in $\R^{10}$ (Table~\ref{tab:euclid}), an empirical test of the mechanism of Proposition~\ref{prop:order} and not a case of it. \emph{Learning-rate-free step sizes:} the combination of the implicit update with RDoG (Appendix~\ref{app:tables}). The statements of the paper concern the radius of one node against its anchors, and none of these results is a statement about that radius.

\section{Experimental details and full results}
\label{app:details}

Except for the geoopt reference runs (PyTorch) and the C kernels of the direct tests (Appendix~\ref{app:tests}), all code is NumPy/SciPy with numba-compiled inner loops in float64, with one CPU core per configuration, and the hardware and the cost of each experiment are given below. The scripts (\texttt{geo}, \texttt{run\_wordnet}, \texttt{run\_wordnet\_v2}, \texttt{fast\_steppers}, \texttt{datasets}, \texttt{sweep}, \texttt{run\_synth}, \texttt{run\_tail} and \texttt{make\_tables}, all Python files), together with the raw JSON results, accompany the paper. Scalar prox roots are computed on the monotone equations of Lemma~\ref{lem:reduction} by a Newton iteration with a bracketing safeguard (the reference NumPy implementation uses $60$ bisection steps, and the released iteration agrees with it to $10^{-14}$ on $2000$ random instances, \texttt{verify\_roots.py}). At large step sizes the safeguard of the reported runs can stop away from a steep root. Appendix~\ref{app:tests} measures how often this happened in training and reruns the affected configurations with the convergent safeguard of the released code, with no change in any failure count. Poincar\'e-ball operations clamp at Euclidean norm $1-10^{-15}$, i.e.\ at hyperbolic radius $2\,\mathrm{artanh}(1-10^{-15})=\log(2\cdot10^{15}-1)\approx35.23$, the numerical-failure level in the figures (the level is implementation dependent, and every method here is held to the same one). \textbf{Failure taxonomy} (reported separately throughout): \emph{numerical failure} = non-finite values or radius at the clamp, \emph{boundary contact} = maximum radius $\ge34$, \emph{task failure} = MAP $<0.15$.

\paragraph{Step clipping.} Clipped RSGD replaces each per-point explicit update $\Exp_x(-\gamma g)$ by $\Exp_x(-\gamma g\cdot\min(1,1/L))$ with $L=\lambda_{\mathrm c}(x)\lVert\gamma g\rVert_2$ the geodesic step length, $\lambda_{\mathrm c}(x)=2/(1-\lVert x\rVert^2)$ the conformal factor of the ball: the geodesic step is capped at length $1$. In the synthetic tasks the clipped update caps the length of every explicit step, attractive or repulsive, at $1$ in the same way.

\begin{figure}[h]
\centering
\includegraphics[width=0.92\textwidth]{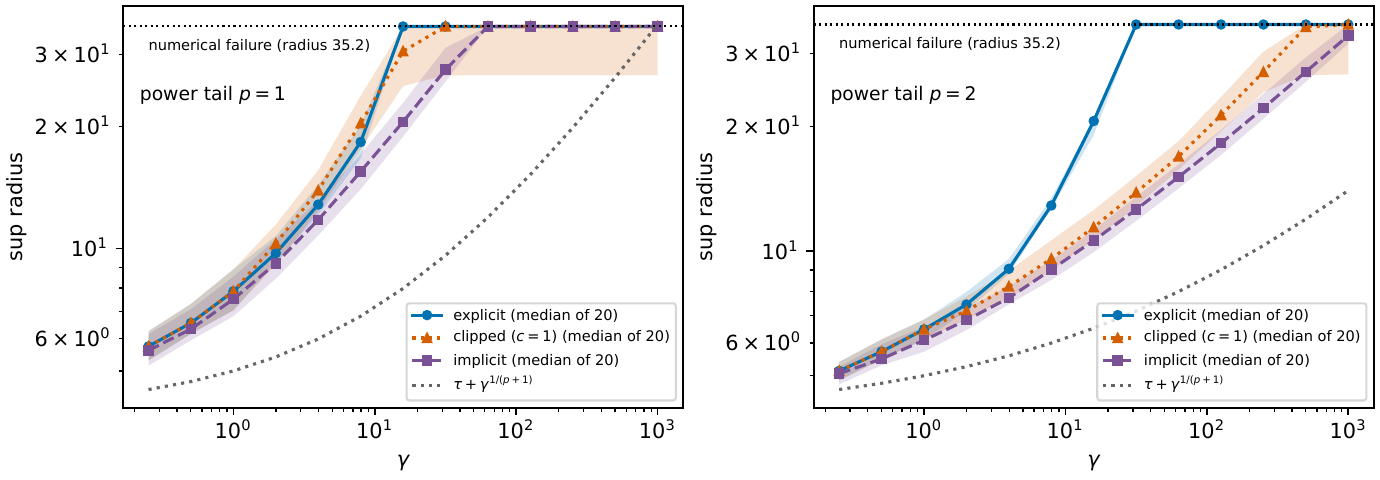}
\caption{Supremum radius over $4000$ steps versus step size $\gamma$ on $\Hyp^2$ with twenty fixed anchors, for power-law repulsion tails $p=1$ (left) and $p=2$ (right), on log-log axes, for the explicit, clipped and implicit updates: median over twenty seeds, with the range of seeds shaded; the grey dotted curve is $\tau+\gamma^{1/(p+1)}$, the scale of one implicit step. A curve that reaches the black dotted line at radius $35.2$ has reached numerical failure. The explicit radius grows linearly in $\gamma$ and reaches the line in every seed at $\gamma\approx16$ and $32$. The implicit radius grows polynomially, with median exponents $0.53$ and $0.36$ fitted per seed over the points without numerical failure at $\gamma\ge10$, and reaches the line in every seed at $\gamma\approx63$ for $p=1$ and in three of twenty seeds at $\gamma=10^3$ for $p=2$. The clipped update with $c=1$ lies between the two for $p=2$, with its first seed at the line at $\gamma\approx500$; for $p=1$ it reaches the line in nineteen seeds from $\gamma\approx32$, so on that tail clipping is not separated from the explicit update.}
\label{fig:tail}
\end{figure}

\paragraph{Excursion dynamics (\S\ref{sec:experiments}, Figure~\ref{fig:tail}).}
Twenty anchors sampled as $\exp_o(v)$ with $v$ uniform in the unit tangent ball ($R_0=1$; the same construction in both synthetic tasks); each step samples one anchor and, with probability $1/2$ each, the attractive term $\log(1+e^{\delta-1})$ or a repulsive term with force $q(\delta)$: exponential $\log(1+e^{\tau-\delta})$ (force $\le e^{-(\delta-\tau)}$; $\beta=1$, $G_r=1$), or power-law $q(\delta)=(1+(\delta-\tau)_+)^{-p}$, $p\in\{1,2\}$; $\tau=4$, $m=1$, $4000$ steps, common random numbers across all step sizes and methods within a seed, twenty seeds (seeds $1$ to $20$, each with its own anchors and term sequence; seed $1$ reproduces the single-seed runs of \texttt{tail.json} and \texttt{synth.json} to $4\cdot10^{-11}$). The implicit repulsive displacement solves $s/\gamma=q(D+s)$ by bisection. Numerical-failure thresholds (first grid point at which every seed is at the clamp): explicit $15.8$ ($p=1$), $31.6$ ($p=2$ and exponential); implicit $63$ ($p=1$), none for $p=2$ (three of twenty seeds at the clamp at $10^3$, none below) and none for the exponential tail (worst seed $13.49$, median $13.08$ at $10^3$); clipped none on the exponential tail (worst $13.72$), and on $p=2$ four seeds at $501$ and nineteen at $10^3$, on $p=1$ one seed at $15.8$ and nineteen from $31.6$. Growth exponents are least-squares slopes of $\log(\sup-\tau)$ against $\log\gamma$ over the points without numerical failure with $\gamma\ge10$, per seed: implicit median $0.532$ (range $0.509$ to $0.554$) for $p=1$ on two points and $0.361$ ($0.353$ to $0.377$) for $p=2$ on six or seven, clipped $0.41$ ($0.31$ to $0.44$) for $p=2$. The clipped update caps the explicit step length at $c=1$.

\paragraph{WordNet and graph protocol (\S\ref{sec:experiments}).}
Datasets are built with the released loader: the mammals closure of \citet{nickel2017} ($1{,}182$ synsets, $6{,}542$ pairs including instance hypernyms), the full noun closure ($82{,}115$ synsets, $743{,}086$ pairs), and the SNAP collaboration networks ca-GrQc ($5{,}242$ nodes, $14{,}496$ edges) and ca-CondMat ($23{,}133$ nodes, $93{,}497$ edges), each graph edge used in both directions, whereas the WordNet closure pairs are directed, so an epoch of mammals is $6{,}542$ examples. Embeddings are initialized uniformly in $[-10^{-3},10^{-3}]^{10}$, each pair in a batch of $128$ receives $k$ negatives, uniform with one rejection-resampling pass (a negative that still coincides with $u$ or $v$ after that pass, about $0.07\%$ of the mammals examples, is processed like any other), and MAP and mean rank follow \citet{nickel2017}. \emph{Sequential processing:} for every optimizer in the compiled family (explicit RSGD, clipped, projection, weight-decayed, margin-loss, and all implicit variants) the examples of a batch are processed one after another, each reading the current embedding, so that a node appearing in several examples receives all its updates. Within an example the explicit gradient is the full gradient of the sampled loss at the example's start state, applied to $u$, $v$ and then each negative, while the implicit scheme applies the sub-proxes in the stated term order with couplings frozen at the start state. RADAM \citep{becigneul2019}, RDoG and the joint prox are batch methods and keep batched semantics. \emph{Link prediction:} held-out pairs are $10\%$ of non-basic closure pairs (nouns) or $10\%$ of undirected edges (graphs), removed from training. Each held-out target is ranked among the nodes not linked to its source in the full graph, and the evaluation uses $5{,}000$ uniformly sampled source nodes, or every eligible source node when there are fewer ($1{,}758$ on ca-GrQc). \emph{Compiled kernels} (\texttt{fast\_steppers.py}) reproduce the NumPy steppers bit for bit for the explicit family and, on the random instances above, to $10^{-14}$ for the implicit family (Newton in place of a $60$-step bisection; see the scalar roots above). Median seconds per epoch on one core over the recorded mammals runs at $300$ epochs, $k=50$ and $d=10$: explicit $0.18$ ($75$ runs), implicit with attraction last $0.29$ ($55$), margin implicit $0.19$ ($55$). The approximate joint prox ($T=25$ inner Riemannian gradient steps, step $\gamma/(2(1+\gamma))$) remains in NumPy at $13$\,s/epoch, which is why it was run at two step sizes only.

\begin{figure}[htbp]
\centering
\includegraphics[width=0.92\textwidth]{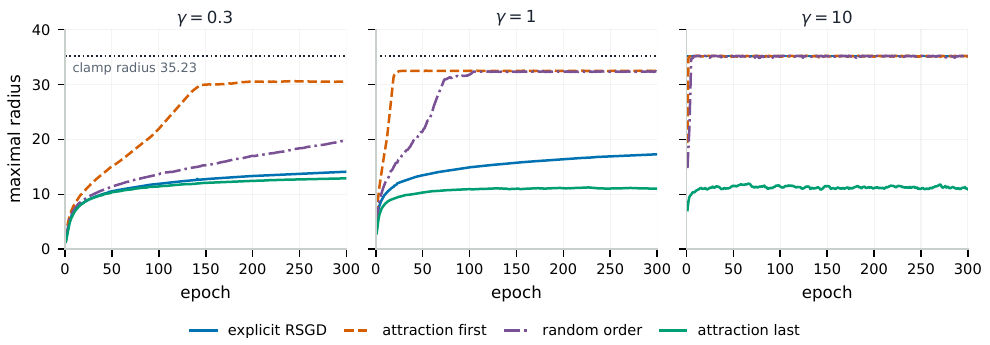}
\caption{Maximum radius versus epoch on WordNet mammals ($300$ epochs, $50$ negatives, seed $0$) at $\gamma=0.3$, $1$, $10$. The attraction-last composition remains at a bounded radius, the explicit radius keeps increasing, and at $\gamma=1$ the attraction-first and random-order compositions reach radius $32$ and remain there. Across seeds, explicit RSGD first reaches boundary contact (radius $34$) at epochs $191$--$209$ ($\gamma=2$), $39$--$66$ ($\gamma=3$) and $1$ ($\gamma=10$), the attraction-first and random-order compositions at epochs $2$ and $4$--$5$ ($\gamma=10$), and the attraction-last composition never within $300$ epochs for $\gamma\le100$.}
\label{fig:traces}
\end{figure}

\paragraph{Optimizers.}
\emph{Clipped RSGD} caps the geodesic length of each point's step at $1$. \emph{NK17 recipe}: first-order retraction $x\mapsto x-\gamma g$ followed by projection to Euclidean norm $1-10^{-5}$ when exceeded, as in the reference implementation of \citet{nickel2017}, which is a hard cap at hyperbolic radius $12.2$. \emph{Burn-in}: the first $10$ epochs at $\gamma/10$. \emph{Hyperbolic weight decay}: after each batch every touched node is contracted toward $o$, $r\mapsto r(1-\gamma\lambda)$ (explicit) or $r\mapsto r/(1+\gamma\lambda)$ (implicit, exact prox), $\lambda=0.01$. It is included as an empirical radius control, and no result of this paper covers it. \emph{Margin loss}: $\tfrac12\dist^2(u,v)+\sum_{j}(\mu-\dist(u,w_j))_+^2$ with margin $\mu=2$, whose repulsive force $2(\mu-\delta)_+$ vanishes past the margin, so the loss is the compact-support member of the class of Assumption~\ref{ass:tail} and the strongest decay the theory covers. Explicit RSGD applies the full gradient of the sampled loss. The incremental implicit scheme uses the two-endpoint roots of Lemma~\ref{lem:reduction}: the attractive block moves the pair together by a total of $T_\gamma=2\gamma D/(1+2\gamma)$ with $D$ the pair distance the block inherits, and each repulsive block within the margin moves the pair apart by a total of $\Sigma_\gamma=4\gamma(\mu-D)/(1+4\gamma)$, which is smaller than $\mu-D$ at every $\gamma$, so a repulsive block never carries a pair past the margin. Both term orders were run, attraction first being the default for this loss, and Table~\ref{tab:margin} reports them. \emph{RDoG} (our reimplementation of the rule of \citealp{dodd2024}, with a global step): $\eta_t=\bar r_t/\sqrt{\sum_{s\le t}\lVert g_s\rVert^2_{\mathrm{R}}}$, $\bar r_t=\max(r_\epsilon,\max_{s\le t}\dist_{\mathrm{prod}}(\theta_s,\theta_0))$ the product-manifold geodesic distance of the whole embedding from its initialization (updated incrementally over touched nodes), $\lVert g_s\rVert_{\mathrm{R}}$ the Riemannian norm of the batch gradient. \emph{RDoG + implicit} computes $\eta_t$ from the same statistics and applies the incremental implicit update with step $\eta_t$. \emph{Term orders}: attraction first, attraction last (default for the softmax loss), or a uniformly random permutation of the $k+1$ terms per example; Figure~\ref{fig:traces} shows the maximal radius against the epoch for the three orders and explicit RSGD. \emph{Lorentz model}: explicit RSGD on the hyperboloid $\{x:\langle x,x\rangle_L=-1\}$ with the exact exponential map and the Riemannian gradient $\nabla_x\dist(x,y)=-(y-ax)/\sqrt{a^2-1}$, $a=-\langle x,y\rangle_L$, sequential semantics, evaluated with hyperboloid distances and the intrinsic radius $\operatorname{arcosh}x_0$, and numerical failure is a non-finite value.

\begin{figure}[h]
\centering
\includegraphics[width=\textwidth]{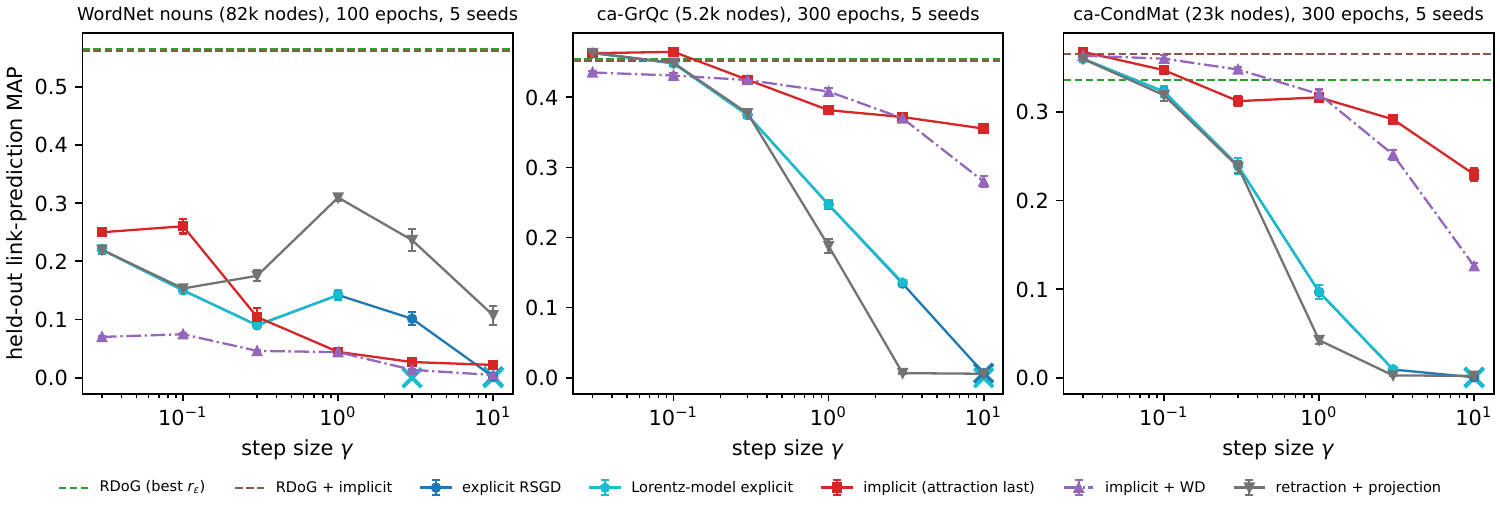}
\caption{Held-out link prediction versus step size, for the configurations of Table~\ref{tab:lpfull} (mean $\pm$ sd; a cross marks a step size at which every seed fails numerically). Dashed lines: the best learning-rate-free result of RDoG and of RDoG + implicit on each dataset; on the noun hierarchy these are two seeds at $40$ epochs, against the five seeds at $100$ epochs of the panel title.}
\label{fig:lp}
\end{figure}

\paragraph{A batch-frozen variant.} An earlier NumPy diagnostic (\texttt{measure\_drift.py}; \texttt{results/drift\_lr*.json}) ran the attraction-last scheme with the couplings and the block distances frozen at the start of each batch of $128$ rather than at the start of each example. It is a different algorithm from the sequential scheme of the main tables (its late-training radii are $8.7$ to $12.9$ over $\gamma\in[1,10^3]$ and it does not fail at $\gamma=10^3$), none of its statistics is used in the paper, and the sequential diagnostic of Appendix~\ref{app:tests} replaces it; the files remain in the supplement for completeness.

\paragraph{Why the post-step rescaling fails, in two regimes (\S\ref{sec:experiments}).}
The maximum-distance rescaling of \citet{bdeir2025}, $r\mapsto m\tanh(r\,\mathrm{artanh}(0.99)/(sm))$ with
$m=9.1$ and $s=2.6$, caps the radius at $m$. Inside the Euclidean parameterization it is evaluated on the free
variable, before the exponential map, and it is applied once per update to the parameter. Applied to explicit
RSGD it is a map on the point after the step, applied after every batch to every node the batch touched. The
two regimes of its failure have different causes.

\emph{Small step sizes: the iterated contraction.} The map is not the identity below the cap. At radius $2.12$ it
shrinks the radius by $0.072\%$, at $3$ by $1.9\%$, at $4$ by $4.5\%$, at $5.6$ by $9.7\%$ and at $8$ by
$19\%$, values that follow from the formula with the recorded constants. On mammals a batch of $128$ examples
with $50$ negatives touches $6{,}656$ node slots among $1{,}182$ nodes, about $5.6$ per node, so nearly every
node is touched in every batch and receives the map about $51$ times per epoch, once per batch. A shrink of
$0.072\%$ applied $51$ times per epoch is $3.6\%$ per epoch, which the explicit step at $\gamma=0.01$ cannot
overcome: the radius stabilizes where the outward displacement produced by one epoch of steps equals the contraction
applied in the same epoch, and that radius is set by the step size. The recorded worst-seed maximal radii are
$2.12$, $2.20$, $2.42$, $2.89$, $4.06$, $5.62$ and $8.86$ at $\gamma=0.01$, $0.03$, $0.1$, $0.3$, $1$, $2$ and
$3$, with MAP $0.465$, $0.433$, $0.466$, $0.544$, $0.623$, $0.627$ and $0.577$, while explicit RSGD alone
reaches radius $8.43$ and MAP $0.894$ at $\gamma=0.01$. No float64 effect is involved: the largest radius
any node reaches at these step sizes is $8.86$, far below the $22$ at which the coordinates fail.

\emph{Large step sizes: the coordinates.} Realized as $\Exp_x(\alpha\Log_x o)$, the map in the ball is a M\"obius
addition of two vectors that both lie within $10^{-7}$ of the unit sphere once $\rho(x)$ passes $22$: the
numerator and the denominator of $(t+n)/(1+tn)$ are then each about $10^{-7}$ of their operands, and the
quotient rounds to $1$ or below.

The rounding error affects the radius and not the direction. Evaluating the map on a point at a prescribed radius in
float64, over the coordinate axis and five random directions in $\R^{10}$ (\texttt{verify\_rescale\_cap.py}),
the cosine between the input and output directions is $1$ to within $2\cdot10^{-10}$ at every radius, up to a sign flip
past about $27.6$ where the output direction reverses, while the radius behaves as follows: the cap is
accurate to $0.1\%$ out to radius $21.98$, the same threshold for every direction tested, it returns the clamp
$B_{\mathrm{num}}=35.23$ itself on a window of about $[24.6,27.2]$, and past about $27.2$ it returns a point of
radius below $1$. The same realization carried out in $80$-digit arithmetic (logarithm map, scaling and exponential
map) returns the cap value at every radius to all
digits printed, so the round-trip error is caused by the float64 coordinates and not by the formula.

A count of the cap applications in a short run with the recorded constants (mammals, $k=50$, $d=10$, seed
$0$, six epochs, the cap applied after every example to the nodes it touched, $2.0\cdot10^6$ applications) gives the frequency of these errors. At $\gamma=10$ the cap is exact on all
but $119$ applications, of which $113$ discard the node. At $\gamma=30$ it fails on $40{,}180$, two per cent of
the total, of which $17{,}344$ discard the node, $13{,}010$ return the clamp and $9{,}826$ return another
incorrect radius. The recorded maximal radius of Table~\ref{tab:extra} is the explicit step's own clamp, which the
cap then fails to undo; the drop of MAP to $0.12$ and $0.14$ at $\gamma=10$ and $30$ is caused by the discarded nodes.

The two regimes together indicate where a radius control must be applied. Applied after the step, the cap is a contraction
that runs once per batch on every touched node, which sets the radius at small step sizes, and a map evaluated beyond radius $22$ at large step
sizes, where the float64 coordinates cannot represent the result. Applied to the free variable
before the exponential map, as the parameterization of \citet{mishne2023} does, the same formula acts on the
parameter once per update and is evaluated where the coordinates resolve, and the recorded peak is $0.994$
with no numerical failure at any step size run. Implicit hyperbolic weight decay uses the same primitive as the post-step cap and has no
numerical failure on the grid, because its contraction $r\mapsto r/(1+\gamma\lambda)$ holds the worst-seed radius at $5.6$,
so the map is never evaluated beyond radius $22$, and it loses accuracy at small step sizes, $0.808$ against
$0.967$ at $\gamma=0.03$, which is the iterated contraction again.

\paragraph{Assets and licenses.} WordNet \citep{miller1995} is distributed by Princeton University under the WordNet License and accessed through NLTK, the mammal and noun closures are built with the scripts of \citet{nickel2017}, and the ca-GrQc and ca-CondMat networks are distributed by the Stanford Network Analysis Project \citep{leskovec2014} for research use. The closure scripts of \citet{nickel2017} are released under CC BY-NC 4.0 and the geoopt reference implementation under the Apache License 2.0. The networks are co-authorship graphs of arXiv authors and contain no personal information beyond authorship, and WordNet is a lexical database. The code released with the paper is new, is provided in the supplementary material under the MIT License, and depends only on NumPy, SciPy, numba and NLTK.

\paragraph{Compute.} All experiments except the direct tests of Appendix~\ref{app:tests} were run on a single workstation with a 20-core CPU (Intel-class x86-64, 64\,GB RAM) under Linux, with Python 3.8, NumPy 1.24 and numba 0.58. No GPU was used by any experiment in this paper. Configurations were run as independent single-core processes, 20 at a time. Table~\ref{tab:compute} gives, for each experiment, the number of runs, the median wall-clock seconds per epoch of a single run, and the total single-core CPU-hours. The reported study is $138.1$ CPU-hours for the WordNet and graph runs, $138.3$ with the synthetic grids and $145.5$ in total, including the geoopt reference runs and $6.5$ hours of unreported development grids, about $7$ hours of wall-clock time at 20-way parallelism. The geoopt reference runs of Table~\ref{tab:extra} are PyTorch on CPU and took $41$ minutes in total for $35$ runs, which are counted in the WordNet and SNAP run total; the geoopt row of the table carries these $41$ minutes ($0.7$ hours) with no median, since that implementation does not record per-epoch time, and the rows above the direct tests then sum to $145.5$. The direct tests of Appendix~\ref{app:tests} were run separately, on a 2-core Intel Xeon at 2.1\,GHz under Linux with Python 3.11, NumPy 2.4, SciPy 1.17 and gcc 13, and take $3.5$ CPU-hours, of which $3.1$ are the $85$ sequential runs; at 20-way parallelism \texttt{theory\_tests.py all} takes about $20$ minutes, as estimated from the per-run times.

\begin{table}[h]
\caption{Compute cost by experiment. Single-core CPU-hours; where a median is given, measured from the per-epoch timings recorded in the result files. The geoopt reference runs are counted in the WordNet and SNAP run total and their time is listed separately, since that implementation records no per-epoch timings. No GPU was used. $^\ast$Direct tests of Appendix~\ref{app:tests}, run on a different machine (see text).}
\label{tab:compute}
\centering
\scriptsize
\setlength{\tabcolsep}{4pt}
\begin{tabular}{llrrr}
\toprule
experiment & setting & runs & median s/epoch & CPU-hours \\
\midrule
WordNet mammals, full budget & 300 epochs, 50 neg., $d{=}10$, 5 seeds & 880 & $0.25$ & $38.2$ \\
WordNet mammals, additional baselines & 300 epochs, 50 neg., 5 seeds & 220 & $0.65$ & $9.2$ \\
WordNet mammals, dimensions & $d\in\{5,20,50\}$, 300 epochs, 5 seeds & 195 & $0.32$ & $5.6$ \\
WordNet mammals, 10 negatives & 300 epochs, 10 neg., 5 seeds & 105 & $0.07$ & $0.6$ \\
WordNet mammals, short budget & 40 epochs, 10 neg. & 113 & $0.16$ & $0.3$ \\
WordNet nouns, link prediction & $82{,}115$ nodes, 20--100 epochs & 262 & $7.04$ & $51.8$ \\
ca-GrQc and ca-CondMat, link prediction & 50 and 300 epochs & 476 & $0.93$ & $32.4$ \\
\midrule
WordNet and SNAP total & & 2251 & & $138.1$ \\
geoopt reference (PyTorch; its 35 runs are counted above) & RADAM, default projection & 35 & n/a & $0.7$ \\
synthetic phase diagram, single seed (twenty-seed runs: direct tests) & $\Hyp^2$, 20 anchors, $4000$ steps & 78 & n/a & $0.2$ \\
development grids, not reported & 3 geometries, $126$ cells, $300$ reps & 3 & n/a & $6.5$ \\
direct tests, sequential runs$^\ast$ & C kernels, 300 epochs, 5 seeds & 85 & $0.47$ & $3.1$ \\
direct tests, model computations$^\ast$ & exact models, WordNet states & n/a & n/a & $0.4$ \\
\bottomrule
\end{tabular}
\end{table}

\begin{table}[h]
\caption{Additional baselines on WordNet mammals at the full budget ($300$ epochs, $50$ negatives, dimension $10$, five seeds): best MAP over the stated sweep with its standard deviation, the learning rate or $r_\epsilon$ at which it is attained, the best MAP over the step sizes at which no seed fails with the step size at which that is attained, the first step size at which every seed fails, and the worst-seed maximal radius over the sweep. Sweeps: $\gamma\in[10^{-4},10^{3}]$ for RADAM, $[10^{-4},10^{-1}]$ for the geoopt reference and the two Euclidean-parameterization rows, the eleven-point grid $[10^{-2},10^{3}]$ for explicit RSGD with rescaling, $r_\epsilon\in[10^{-3},1]$ for RDoG without $\zeta$ and $[10^{-10},1]$ with it. A superscript on a best MAP gives the number of failed seeds at that step size: RADAM and the RDoG reimplementation without $\zeta$ attain their best MAP at step sizes at which most or all seeds fail, which is why the no-failure column is reported beside it. The geoopt row uses the official implementation at its default settings (\texttt{python run\_radam\_ref.py}). The official RDoG code was not run.}
\label{tab:extra}
\centering
\scriptsize
\setlength{\tabcolsep}{4pt}
\begin{tabular}{p{0.30\textwidth}ccccc}
\toprule
method & best MAP & at & no-failure best (at) & first failure & max radius \\
\midrule
RADAM (ours) & $0.677\pm0.033^{4/5}$ & $0.0003$ & $0.216$ ($0.0001$) & $0.001$ & $35.2$ \\
RADAM, geoopt reference (projects to radius $12.2$) & $0.856\pm0.004$ & $0.003$ & $0.856$ ($0.003$) & none & $12.2$ \\
Euclidean param.\ + Adam \citep{mishne2023} & $0.991\pm0.000$ & $0.01$ & $0.991$ ($0.01$) & $0.03$ & $35.2$ \\
Euclidean param.\ + rescaling + Adam \citep{bdeir2025} & $0.994\pm0.001$ & $0.01$ & $0.994$ ($0.01$) & none & $9.1$ \\
explicit RSGD + rescaling after the step \citep{bdeir2025} & $0.627\pm0.027$ & $2$ & $0.627$ ($2$) & $30$ & $35.2$ \\
RDoG (reimpl., no $\zeta$) & $0.862\pm0.010^{5/5}$ & $0.001$ & none & $0.001$ & $35.2$ \\
RDoG (reimpl., with $\zeta$) & $0.945\pm0.001$ & $1$ & $0.945$ ($1$) & none & $9.8$ \\
RDoG (with $\zeta$) + implicit (attr.\ last) & $0.938\pm0.002$ & $1$ & $0.938$ ($1$) & none & $9.5$ \\
\bottomrule
\end{tabular}
\end{table}

\begin{table}[h]
\caption{Term-order experiment in $\R^{10}$ on the WordNet mammal closure with the softmax ranking loss and $50$ negatives, $100$ epochs, three seeds: reconstruction MAP (mean) and the maximal Euclidean norm reached during training (worst seed), for explicit SGD and the incremental scheme with three term orders. Produced by \texttt{python run\_euclid\_order.py}.}
\label{tab:euclid}
\centering
\scriptsize
\setlength{\tabcolsep}{4pt}
\begin{tabular}{lcccccccc}
\toprule
method & $0.01$ & $0.03$ & $0.1$ & $0.3$ & $1$ & $3$ & $10$ & $100$ \\
\midrule
explicit SGD: MAP & $0.211$ & $0.296$ & $0.402$ & $0.437$ & $0.414$ & $0.312$ & $0.273$ & $0.259$ \\
explicit SGD: max norm & $3.9$ & $6.5$ & $10.5$ & $15.1$ & $20.7$ & $69.6$ & $2440.2$ & $2589108.0$ \\
incremental, attraction first: MAP & $0.211$ & $0.297$ & $0.403$ & $0.429$ & $0.409$ & $0.363$ & $0.097$ & $0.045$ \\
incremental, attraction first: max norm & $3.9$ & $6.5$ & $10.8$ & $17.7$ & $28.2$ & $38.9$ & $543338.1$ & $6144870.4$ \\
incremental, random order: MAP & $0.212$ & $0.294$ & $0.398$ & $0.432$ & $0.415$ & $0.363$ & $0.312$ & $0.046$ \\
incremental, random order: max norm & $3.9$ & $6.5$ & $10.4$ & $15.5$ & $20.7$ & $26.1$ & $36.8$ & $6019011.7$ \\
incremental, attraction last: MAP & $0.209$ & $0.293$ & $0.396$ & $0.429$ & $0.408$ & $0.356$ & $0.311$ & $0.277$ \\
incremental, attraction last: max norm & $3.9$ & $6.5$ & $9.9$ & $13.8$ & $14.9$ & $16.1$ & $22.6$ & $36.5$ \\
\bottomrule
\end{tabular}
\end{table}

\subsection{Full results}
\label{app:tables}
Tables~\ref{tab:convfull} to \ref{tab:convfulld} list every softmax-loss mammals configuration run for $300$ epochs with $50$ negatives in dimension $10$, except the $\zeta$-RDoG rows, which Table~\ref{tab:extra} summarizes (mean $\pm$ sd over five seeds, mean rank, worst-seed maximal radius over training, number of failed seeds: at the clamp, or non-finite for the Lorentz model), including the step sizes below the grid of Table~\ref{tab:conv} for RADAM, the geoopt reference implementation and the two Euclidean-parameterization rows, and the approximate joint proximal update, an approximate solver with $25$ inner steps, which was run at two step sizes ($\gamma=1$ and $10$) and fails at both; this result does not bear on an exactly solved joint proximal map. Tables~\ref{tab:dims} and \ref{tab:k10} give the dimension and negative-sampling ablations, and Table~\ref{tab:lpfull} and Figure~\ref{fig:lp} every link-prediction configuration at the reported budgets ($100$ epochs on the nouns, $300$ on the graphs); the shorter runs counted in Table~\ref{tab:compute} ($20$ epochs on the nouns, $50$ on the graphs) are in \texttt{results/v2\_all.json} and in no table. Link-prediction standard deviations over the seeds are below $0.01$ except on the noun hierarchy, where they reach $0.011$ to $0.019$ for the incremental scheme at $\gamma\in\{0.1,0.3\}$, for explicit RSGD at $\gamma=3$, for the retraction recipe at $\gamma\ge3$ and for RDoG composed with the incremental scheme at $r_\epsilon=1$. Table~\ref{tab:margin} gives the margin-loss runs of Section~\ref{sec:experiments}, which test the behaviour that Theorem~\ref{thm:tail}(b) describes outside its fixed-anchor setting: the attraction-last order gives $0.774$ at $\gamma=0.03$ and $0.147$ at $10^3$ with radius $\le4.71$ (versus $0.783$, $0.237$, radius $\le7.09$ for attraction first), and explicit RSGD on the same loss fails numerically in every seed from $\gamma=0.3$. On this loss the order is not needed to avoid numerical failure, and it still changes MAP at large step sizes; the run moves every node, so it is consistent with the fixed-anchor theorem but not a case of it. The $40$-epoch, $10$-negative grid (\texttt{sweep.py --plan draft}) is a short-budget check with one seed: on it explicit RSGD first fails at $\gamma=10$.

\paragraph{Learning-rate-free rows.} The rule of \citet{dodd2024} is reimplemented with a global step (the RDoG entry of the optimizer list above), with and without its curvature correction $\zeta$. On mammals the schedule alone fails numerically at every $r_\epsilon$ without $\zeta$ and reaches $0.945$ with it, and composed with the attraction-last scheme it reaches $0.982$ without $\zeta$ (Table~\ref{tab:convfulld}) and $0.938$ with it (Table~\ref{tab:extra}), so the composite without $\zeta$ is the most accurate learning-rate-free method run on mammals. In link prediction (Table~\ref{tab:lpfull}), where every learning-rate-free run is without $\zeta$, the composite is ahead on CondMat ($0.366$ against $0.336$), and the schedule alone is ahead on ca-GrQc ($0.454$ against $0.451$) and on the noun hierarchy ($0.564$ against $0.562$), where both exceed every fixed-step method. Three caveats keep these rows out of the main comparison. The rule is a reimplementation and the official code was not run. The noun rows are two seeds at $40$ epochs, against five seeds at $100$ epochs for the fixed-step rows. The mammal comparison sets the composite without $\zeta$ against the schedule with it, because the schedule without $\zeta$ fails at every $r_\epsilon$.

\begin{table}[h]
\caption{The margin loss on WordNet mammals ($300$ epochs, $50$ negatives, dimension $10$, five paired seeds): reconstruction MAP and worst-seed maximal radius for explicit RSGD and for the incremental implicit scheme in both term orders, over the eleven-point grid. A dagger marks a step size at which every seed has reached the clamp radius. The repulsive force of this loss vanishes past the margin, so the behaviour described by Theorem~\ref{thm:tail}(b) suggests a bounded implicit iterate without any ordering, and both orders stay below radius $7.1$ at every step size up to $10^3$ while the explicit update fails numerically from $\gamma=0.3$.}
\label{tab:margin}
\centering
\scriptsize
\setlength{\tabcolsep}{4pt}
\begin{tabular}{lccccccccccc}
\toprule
margin loss, $\mu=2$ & $0.01$ & $0.03$ & $0.1$ & $0.3$ & $1$ & $2$ & $3$ & $10$ & $30$ & $100$ & $1000$ \\
\midrule
explicit RSGD: MAP & 0.768 & 0.788 & 0.714 & 0.376$^\dagger$ & 0.015$^\dagger$ & 0.018$^\dagger$ & 0.024$^\dagger$ & 0.022$^\dagger$ & 0.018$^\dagger$ & 0.018$^\dagger$ & 0.017$^\dagger$ \\
implicit (attr.\ first): MAP & 0.768 & 0.783 & 0.729 & 0.599 & 0.424 & 0.367 & 0.321 & 0.272 & 0.260 & 0.250 & 0.237 \\
implicit (attr.\ last): MAP & 0.766 & 0.774 & 0.703 & 0.533 & 0.347 & 0.261 & 0.231 & 0.173 & 0.152 & 0.142 & 0.147 \\
\addlinespace[1.5pt]
explicit RSGD: max radius & 2.10 & 4.94 & 12.41 & 35.23 & 35.23 & 35.23 & 35.23 & 35.23 & 35.23 & 35.23 & 35.23 \\
implicit (attr.\ first): max radius & 2.11 & 2.13 & 2.30 & 2.67 & 3.60 & 4.44 & 4.97 & 6.27 & 6.76 & 6.85 & 7.09 \\
implicit (attr.\ last): max radius & 2.08 & 2.17 & 2.23 & 2.66 & 2.98 & 3.66 & 3.85 & 4.18 & 4.45 & 4.36 & 4.71 \\
\bottomrule
\end{tabular}
\end{table}

\begin{table}[h]
\caption{Held-out link prediction, every configuration run: mean average precision at each learning rate, with a dagger where every seed has failed. The fixed-step rows are five seeds at $100$ epochs on the noun hierarchy and at $300$ epochs on the two graphs, with $10$ negatives and dimension $10$ throughout, and the two margin-loss rows on the noun hierarchy are two seeds. The learning-rate-free rows give the result at each initial distance estimate $r_\epsilon$ in parentheses, over five seeds at $300$ epochs on the graphs and two seeds at $40$ epochs on the noun hierarchy. Section~\ref{sec:experiments} discusses the rows.}
\label{tab:lpfull}
\centering
\scriptsize
\setlength{\tabcolsep}{4pt}
\begin{tabular}{llcccccc}
\toprule
dataset & method & $0.03$ & $0.1$ & $0.3$ & $1$ & $3$ & $10$ \\
\midrule
WordNet nouns & explicit RSGD & 0.220 & 0.150 & 0.090 & 0.142 & 0.101 & 0.002$^\dagger$ \\
 & Lorentz-model explicit & 0.220 & 0.150 & 0.090 & 0.142 & $\dagger$ & $\dagger$ \\
 & implicit (attr.\ last) & 0.250 & 0.260 & 0.104 & 0.044 & 0.027 & 0.022 \\
 & implicit + WD & 0.070 & 0.075 & 0.046 & 0.044 & 0.014 & 0.005 \\
 & retraction + projection & 0.220 & 0.153 & 0.175 & 0.310 & 0.236 & 0.107 \\
 & explicit, margin loss & 0.025 & 0.025 & 0.018 & 0.000$^\dagger$ & 0.000$^\dagger$ & 0.000$^\dagger$ \\
 & implicit, margin loss & 0.025 & 0.027 & 0.021 & 0.015 & 0.010 & 0.008 \\
 & RDoG ($r_\epsilon$) & 0.529 (0.01), 0.564 (0.1) & \multicolumn{5}{l}{RDoG + implicit ($r_\epsilon$): 0.517 (0.1), 0.562 (1)} \\
\addlinespace[2pt]
ca-GrQc & explicit RSGD & 0.463 & 0.448 & 0.375 & 0.247 & 0.134 & 0.006$^\dagger$ \\
 & Lorentz-model explicit & 0.463 & 0.448 & 0.375 & 0.247 & 0.136 & $\dagger$ \\
 & implicit (attr.\ last) & 0.463 & 0.465 & 0.425 & 0.382 & 0.372 & 0.355 \\
 & implicit + WD & 0.435 & 0.431 & 0.425 & 0.408 & 0.370 & 0.280 \\
 & retraction + projection & 0.463 & 0.449 & 0.377 & 0.188 & 0.007 & 0.006 \\
 & RDoG ($r_\epsilon$) & 0.454 (0.1) & \multicolumn{5}{l}{RDoG + implicit ($r_\epsilon$): 0.451 (1)} \\
\addlinespace[2pt]
ca-CondMat & explicit RSGD & 0.360 & 0.323 & 0.239 & 0.097 & 0.009 & 0.001$^\dagger$ \\
 & Lorentz-model explicit & 0.360 & 0.323 & 0.239 & 0.097 & 0.010 & $\dagger$ \\
 & implicit (attr.\ last) & 0.368 & 0.347 & 0.312 & 0.316 & 0.292 & 0.229 \\
 & implicit + WD & 0.363 & 0.360 & 0.348 & 0.320 & 0.252 & 0.126 \\
 & retraction + projection & 0.360 & 0.319 & 0.238 & 0.042 & 0.003 & 0.002 \\
 & RDoG ($r_\epsilon$) & 0.336 (0.1) & \multicolumn{5}{l}{RDoG + implicit ($r_\epsilon$): 0.366 (1)} \\
\addlinespace[2pt]
\bottomrule
\end{tabular}
\end{table}

\begin{table}[h]
\caption{Dimension ablation on WordNet mammals ($300$ epochs, $50$ negatives, five seeds): MAP at $d\in\{5,10,20,50\}$. For the RDoG + implicit rows the column headers are read as $r_\epsilon$ (only $r_\epsilon=0.1$ was run for $d\ne10$; n/r: not run).}
\label{tab:dims}
\centering
\scriptsize
\setlength{\tabcolsep}{4pt}
\begin{tabular}{llcccccc}
\toprule
setting & method & $0.01$ & $0.03$ & $0.1$ & $0.3$ & $1$ & $3$ \\
\midrule
$d=5$ & explicit RSGD & 0.868 & 0.938 & 0.833 & 0.681 & 0.608 & 0.154$^\dagger$ \\
 & implicit (attr.\ last) & 0.858 & 0.958 & 0.904 & 0.773 & 0.504 & 0.360 \\
 & RDoG + implicit & n/r & n/r & 0.977 & n/r & n/r & n/r \\
$d=10$ & explicit RSGD & 0.894 & 0.947 & 0.832 & 0.683 & 0.619 & 0.163$^\dagger$ \\
 & implicit (attr.\ last) & 0.883 & 0.967 & 0.914 & 0.782 & 0.607 & 0.426 \\
 & RDoG + implicit & 0.982 & n/r & 0.979 & n/r & 0.950 & n/r \\
$d=20$ & explicit RSGD & 0.899 & 0.949 & 0.830 & 0.683 & 0.625 & 0.120$^\dagger$ \\
 & implicit (attr.\ last) & 0.889 & 0.967 & 0.913 & 0.771 & 0.626 & 0.438 \\
 & RDoG + implicit & n/r & n/r & 0.975 & n/r & n/r & n/r \\
$d=50$ & explicit RSGD & 0.906 & 0.954 & 0.831 & 0.687 & 0.621 & 0.132$^{3/5}$ \\
 & implicit (attr.\ last) & 0.896 & 0.968 & 0.911 & 0.773 & 0.639 & 0.477 \\
 & RDoG + implicit & n/r & n/r & 0.975 & n/r & n/r & n/r \\
\bottomrule
\end{tabular}
\end{table}

\begin{table}[h]
\caption{Negative-sampling ablation: $k=10$ negatives at $300$ epochs, five seeds (compare Table~\ref{tab:conv} at $k=50$).}
\label{tab:k10}
\centering
\scriptsize
\setlength{\tabcolsep}{4pt}
\begin{tabular}{llccccccc}
\toprule
setting & method & $0.01$ & $0.03$ & $0.1$ & $0.3$ & $1$ & $3$ & $10$ \\
\midrule
$d=10$ & explicit RSGD & 0.738 & 0.920 & 0.832 & 0.680 & 0.620 & 0.059$^\dagger$ & 0.007$^\dagger$ \\
 & implicit (attr.\ last) & 0.712 & 0.917 & 0.905 & 0.750 & 0.532 & 0.391 & 0.316 \\
 & implicit (attr.\ first) & 0.717 & 0.921 & 0.882 & 0.717 & 0.272 & 0.131$^\dagger$ & 0.065$^\dagger$ \\
\bottomrule
\end{tabular}
\end{table}

\begin{table}[htbp]
\caption{Every configuration run on WordNet mammals at the full budget ($300$ epochs, $50$ negatives, five seeds), part 1: explicit family, Lorentz model and the approximate joint proximal update.}
\label{tab:convfull}
\centering
\scriptsize
\setlength{\tabcolsep}{5pt}
\begin{tabular}{llrrrl}
\toprule
method & $\gamma$ & MAP & mean rank & max radius & failed \\
\midrule
explicit RSGD & $0.01$ & $0.894\pm0.002$ & $1.9$ & $8.43$ & 0/5 \\
 & $0.03$ & $0.947\pm0.004$ & $1.6$ & $10.56$ & 0/5 \\
 & $0.1$ & $0.832\pm0.005$ & $4.9$ & $12.61$ & 0/5 \\
 & $0.3$ & $0.683\pm0.003$ & $13.0$ & $14.29$ & 0/5 \\
 & $1$ & $0.619\pm0.008$ & $21.1$ & $17.30$ & 0/5 \\
 & $2$ & $0.225\pm0.040$ & $112.4$ & $35.23$ & 3/5 \\
 & $3$ & $0.163\pm0.049$ & $244.7$ & $35.23$ & 5/5 \\
 & $10$ & $0.006\pm0.000$ & $615.7$ & $35.23$ & 5/5 \\
 & $30$ & $0.076\pm0.021$ & $534.9$ & $35.23$ & 5/5 \\
 & $100$ & $0.062\pm0.014$ & $556.8$ & $35.23$ & 5/5 \\
 & $1000$ & $0.047\pm0.035$ & $572.3$ & $35.23$ & 5/5 \\
\addlinespace[2pt]
clipped $c{=}1$ & $0.01$ & $0.894\pm0.002$ & $1.9$ & $8.43$ & 0/5 \\
 & $0.03$ & $0.947\pm0.004$ & $1.6$ & $10.56$ & 0/5 \\
 & $0.1$ & $0.832\pm0.005$ & $4.9$ & $12.61$ & 0/5 \\
 & $0.3$ & $0.683\pm0.003$ & $13.0$ & $14.29$ & 0/5 \\
 & $1$ & $0.620\pm0.008$ & $21.1$ & $17.32$ & 0/5 \\
 & $2$ & $0.299\pm0.035$ & $122.0$ & $35.23$ & 5/5 \\
 & $3$ & $0.289\pm0.032$ & $161.0$ & $35.23$ & 5/5 \\
 & $10$ & $0.144\pm0.014$ & $484.3$ & $35.23$ & 5/5 \\
 & $30$ & $0.061\pm0.010$ & $582.7$ & $35.23$ & 5/5 \\
 & $100$ & $0.061\pm0.011$ & $583.6$ & $35.23$ & 5/5 \\
 & $1000$ & $0.057\pm0.010$ & $586.7$ & $35.23$ & 5/5 \\
\addlinespace[2pt]
RADAM & $0.0001$ & $0.216\pm0.010$ & $63.3$ & $6.67$ & 0/5 \\
 & $0.0003$ & $0.677\pm0.033$ & $9.0$ & $35.23$ & 4/5 \\
 & $0.001$ & $0.406\pm0.017$ & $180.5$ & $35.23$ & 5/5 \\
 & $0.003$ & $0.436\pm0.024$ & $285.2$ & $35.23$ & 5/5 \\
 & $0.01$ & $0.359\pm0.026$ & $300.5$ & $35.23$ & 5/5 \\
 & $0.03$ & $0.244\pm0.013$ & $305.1$ & $35.23$ & 5/5 \\
 & $0.1$ & $0.193\pm0.017$ & $298.3$ & $35.23$ & 5/5 \\
 & $0.3$ & $0.217\pm0.008$ & $274.0$ & $35.23$ & 5/5 \\
 & $1$ & $0.131\pm0.022$ & $478.6$ & $35.23$ & 5/5 \\
 & $2$ & $0.095\pm0.008$ & $532.6$ & $35.23$ & 5/5 \\
 & $3$ & $0.073\pm0.013$ & $543.6$ & $35.23$ & 5/5 \\
 & $10$ & $0.018\pm0.010$ & $608.8$ & $35.23$ & 5/5 \\
 & $30$ & $0.012\pm0.001$ & $611.7$ & $35.23$ & 5/5 \\
 & $100$ & $0.017\pm0.007$ & $608.3$ & $35.23$ & 5/5 \\
 & $1000$ & $0.010\pm0.003$ & $613.8$ & $35.23$ & 5/5 \\
\addlinespace[2pt]
burn-in explicit & $0.3$ & $0.932\pm0.004$ & $1.9$ & $14.87$ & 0/5 \\
 & $1$ & $0.796\pm0.009$ & $5.8$ & $18.05$ & 0/5 \\
 & $3$ & $0.185\pm0.025$ & $229.0$ & $35.23$ & 5/5 \\
 & $10$ & $0.006\pm0.000$ & $615.7$ & $35.23$ & 5/5 \\
\addlinespace[2pt]
Lorentz-model explicit RSGD & $0.01$ & $0.894\pm0.002$ & $1.9$ & $8.43$ & 0/5 \\
 & $0.03$ & $0.947\pm0.004$ & $1.6$ & $10.56$ & 0/5 \\
 & $0.1$ & $0.832\pm0.005$ & $4.9$ & $12.61$ & 0/5 \\
 & $0.3$ & $0.685\pm0.003$ & $12.9$ & $40.77$ & 3/5 \\
 & $1$ & $\dagger$ & n/a & $65.27$ & 5/5 \\
 & $2$ & $\dagger$ & n/a & $45.40$ & 5/5 \\
 & $3$ & $\dagger$ & n/a & $69.59$ & 5/5 \\
 & $10$ & $\dagger$ & n/a & n/a & 5/5 \\
 & $30$ & $\dagger$ & n/a & n/a & 5/5 \\
 & $100$ & $\dagger$ & n/a & n/a & 5/5 \\
 & $1000$ & $\dagger$ & n/a & n/a & 5/5 \\
\addlinespace[2pt]
joint prox (approx., $T{=}25$) & $1$ & $0.165\pm0.031$ & $329.8$ & $35.23$ & 5/5 \\
 & $10$ & $0.032\pm0.011$ & $565.5$ & $35.23$ & 5/5 \\
\addlinespace[2pt]
\bottomrule
\end{tabular}
\end{table}

\begin{table}[htbp]
\caption{Part 2: the incremental implicit scheme under the three term orders, and explicit weight decay. Radii are rounded to one decimal; attraction first at $\gamma=3$ reaches $33.96$, below the boundary-contact threshold $34$.}
\label{tab:convfullb}
\centering
\scriptsize
\setlength{\tabcolsep}{5pt}
\begin{tabular}{llrrrl}
\toprule
method & $\gamma$ & MAP & mean rank & max radius & failed \\
\midrule
implicit, attraction first & $0.01$ & $0.884\pm0.003$ & $1.9$ & $8.49$ & 0/5 \\
 & $0.03$ & $0.968\pm0.002$ & $1.3$ & $10.63$ & 0/5 \\
 & $0.1$ & $0.894\pm0.005$ & $2.9$ & $13.45$ & 0/5 \\
 & $0.3$ & $0.723\pm0.009$ & $16.9$ & $30.64$ & 0/5 \\
 & $1$ & $0.411\pm0.030$ & $66.0$ & $32.62$ & 0/5 \\
 & $2$ & $0.298\pm0.038$ & $112.7$ & $33.42$ & 0/5 \\
 & $3$ & $0.259\pm0.033$ & $145.0$ & $33.96$ & 0/5 \\
 & $10$ & $0.092\pm0.015$ & $502.9$ & $35.23$ & 5/5 \\
 & $30$ & $0.056\pm0.014$ & $569.8$ & $35.23$ & 5/5 \\
 & $100$ & $0.051\pm0.012$ & $581.2$ & $35.23$ & 5/5 \\
 & $1000$ & $0.040\pm0.015$ & $591.0$ & $35.23$ & 5/5 \\
\addlinespace[2pt]
implicit, random order & $0.01$ & $0.884\pm0.003$ & $1.9$ & $8.47$ & 0/5 \\
 & $0.03$ & $0.967\pm0.002$ & $1.3$ & $10.57$ & 0/5 \\
 & $0.1$ & $0.897\pm0.006$ & $2.7$ & $13.36$ & 0/5 \\
 & $0.3$ & $0.745\pm0.008$ & $8.7$ & $20.07$ & 0/5 \\
 & $1$ & $0.432\pm0.024$ & $52.6$ & $32.46$ & 0/5 \\
 & $2$ & $0.301\pm0.025$ & $94.6$ & $33.37$ & 0/5 \\
 & $3$ & $0.260\pm0.033$ & $127.4$ & $33.87$ & 0/5 \\
 & $10$ & $0.138\pm0.036$ & $446.7$ & $35.23$ & 5/5 \\
 & $30$ & $0.054\pm0.022$ & $571.9$ & $35.23$ & 5/5 \\
 & $100$ & $0.043\pm0.013$ & $586.6$ & $35.23$ & 5/5 \\
 & $1000$ & $0.031\pm0.009$ & $597.3$ & $35.23$ & 5/5 \\
\addlinespace[2pt]
implicit, attraction last & $0.01$ & $0.883\pm0.003$ & $1.9$ & $8.47$ & 0/5 \\
 & $0.03$ & $0.967\pm0.002$ & $1.3$ & $10.47$ & 0/5 \\
 & $0.1$ & $0.914\pm0.006$ & $2.3$ & $12.87$ & 0/5 \\
 & $0.3$ & $0.782\pm0.010$ & $6.6$ & $12.91$ & 0/5 \\
 & $1$ & $0.607\pm0.017$ & $13.6$ & $11.49$ & 0/5 \\
 & $2$ & $0.466\pm0.023$ & $17.6$ & $10.89$ & 0/5 \\
 & $3$ & $0.426\pm0.030$ & $20.2$ & $11.03$ & 0/5 \\
 & $10$ & $0.371\pm0.037$ & $27.9$ & $12.38$ & 0/5 \\
 & $30$ & $0.345\pm0.053$ & $33.4$ & $14.75$ & 0/5 \\
 & $100$ & $0.347\pm0.076$ & $38.0$ & $17.30$ & 0/5 \\
 & $1000$ & $0.047\pm0.012$ & $573.9$ & $35.23$ & 5/5 \\
\addlinespace[2pt]
explicit + WD & $0.01$ & $0.737\pm0.003$ & $4.7$ & $5.47$ & 0/5 \\
 & $0.03$ & $0.836\pm0.003$ & $3.0$ & $5.55$ & 0/5 \\
 & $0.1$ & $0.853\pm0.010$ & $3.7$ & $5.33$ & 0/5 \\
 & $0.3$ & $0.652\pm0.016$ & $10.0$ & $5.18$ & 0/5 \\
 & $1$ & $0.522\pm0.037$ & $15.0$ & $5.98$ & 0/5 \\
 & $2$ & $0.435\pm0.050$ & $17.1$ & $7.55$ & 0/5 \\
 & $3$ & $0.327\pm0.049$ & $26.8$ & $10.69$ & 0/5 \\
 & $10$ & $0.083\pm0.009$ & $862.0$ & $33.00$ & 0/5 \\
 & $30$ & $0.079\pm0.008$ & $516.1$ & $35.23$ & 5/5 \\
 & $100$ & $0.010\pm0.001$ & $545.5$ & $0.95$ & 0/5 \\
 & $1000$ & $0.009\pm0.002$ & $687.8$ & $35.23$ & 5/5 \\
\addlinespace[2pt]
\bottomrule
\end{tabular}
\end{table}

\begin{table}[htbp]
\caption{Part 3: hyperbolic weight decay under both term orders and the retraction-plus-projection recipe.}
\label{tab:convfullc}
\centering
\scriptsize
\setlength{\tabcolsep}{5pt}
\begin{tabular}{llrrrl}
\toprule
method & $\gamma$ & MAP & mean rank & max radius & failed \\
\midrule
implicit + WD (attr.\ last) & $0.01$ & $0.715\pm0.004$ & $5.0$ & $5.43$ & 0/5 \\
 & $0.03$ & $0.808\pm0.002$ & $3.3$ & $5.56$ & 0/5 \\
 & $0.1$ & $0.870\pm0.005$ & $2.5$ & $5.44$ & 0/5 \\
 & $0.3$ & $0.834\pm0.016$ & $3.4$ & $5.12$ & 0/5 \\
 & $1$ & $0.749\pm0.027$ & $3.9$ & $5.08$ & 0/5 \\
 & $2$ & $0.653\pm0.024$ & $6.0$ & $4.79$ & 0/5 \\
 & $3$ & $0.527\pm0.021$ & $10.4$ & $4.54$ & 0/5 \\
 & $10$ & $0.179\pm0.004$ & $101.0$ & $3.58$ & 0/5 \\
 & $30$ & $0.052\pm0.001$ & $656.0$ & $3.54$ & 0/5 \\
 & $100$ & $0.018\pm0.001$ & $932.8$ & $2.81$ & 0/5 \\
 & $1000$ & $0.010\pm0.000$ & $902.0$ & $0.70$ & 0/5 \\
\addlinespace[2pt]
implicit + WD (attr.\ first) & $0.01$ & $0.719\pm0.003$ & $5.0$ & $5.54$ & 0/5 \\
 & $0.03$ & $0.817\pm0.002$ & $3.2$ & $5.62$ & 0/5 \\
 & $0.1$ & $0.890\pm0.004$ & $2.5$ & $5.64$ & 0/5 \\
 & $0.3$ & $0.759\pm0.014$ & $7.3$ & $5.52$ & 0/5 \\
 & $1$ & $0.577\pm0.017$ & $18.5$ & $6.87$ & 0/5 \\
 & $2$ & $0.557\pm0.023$ & $20.0$ & $8.29$ & 0/5 \\
 & $3$ & $0.607\pm0.020$ & $13.9$ & $9.40$ & 0/5 \\
 & $10$ & $0.559\pm0.021$ & $9.4$ & $11.64$ & 0/5 \\
 & $30$ & $0.206\pm0.011$ & $70.8$ & $11.92$ & 0/5 \\
 & $100$ & $0.024\pm0.002$ & $363.5$ & $8.41$ & 0/5 \\
 & $1000$ & $0.015\pm0.002$ & $439.7$ & $2.65$ & 0/5 \\
\addlinespace[2pt]
NK17 retraction + projection & $0.01$ & $0.893\pm0.002$ & $1.9$ & $8.43$ & 0/5 \\
 & $0.03$ & $0.947\pm0.004$ & $1.6$ & $10.54$ & 0/5 \\
 & $0.1$ & $0.832\pm0.005$ & $5.0$ & $12.21$ & 0/5 \\
 & $0.3$ & $0.683\pm0.003$ & $13.2$ & $12.21$ & 0/5 \\
 & $1$ & $0.611\pm0.007$ & $33.6$ & $12.21$ & 0/5 \\
 & $2$ & $0.547\pm0.022$ & $95.3$ & $12.21$ & 0/5 \\
 & $3$ & $0.548\pm0.022$ & $124.4$ & $12.21$ & 0/5 \\
 & $10$ & $0.497\pm0.059$ & $228.1$ & $12.21$ & 0/5 \\
 & $30$ & $0.410\pm0.098$ & $248.2$ & $12.21$ & 0/5 \\
 & $100$ & $0.278\pm0.072$ & $300.9$ & $12.21$ & 0/5 \\
 & $1000$ & $0.199\pm0.096$ & $360.1$ & $12.21$ & 0/5 \\
\addlinespace[2pt]
\bottomrule
\end{tabular}
\end{table}

\begin{table}[htbp]
\caption{Part 4: the Euclidean parameterization of \citet{mishne2023} with and without the maximum-distance rescaling of \citet{bdeir2025}, the same rescaling applied to explicit RSGD after the step, the geoopt RADAM reference, and the learning-rate-free methods.}
\label{tab:convfulld}
\centering
\scriptsize
\setlength{\tabcolsep}{5pt}
\begin{tabular}{llrrrl}
\toprule
method & $\gamma$ & MAP & mean rank & max radius & failed \\
\midrule
Euclidean param.\ + Adam \citep{mishne2023} & $0.0001$ & $0.286\pm0.012$ & $46.4$ & $3.75$ & 0/5 \\
 & $0.0003$ & $0.894\pm0.006$ & $2.2$ & $7.87$ & 0/5 \\
 & $0.001$ & $0.967\pm0.002$ & $1.3$ & $12.23$ & 0/5 \\
 & $0.003$ & $0.987\pm0.001$ & $1.1$ & $14.99$ & 0/5 \\
 & $0.01$ & $0.991\pm0.000$ & $1.0$ & $18.31$ & 0/5 \\
 & $0.03$ & $0.340\pm0.006$ & $417.2$ & $35.23$ & 5/5 \\
 & $0.1$ & $0.345\pm0.005$ & $388.3$ & $35.23$ & 5/5 \\
\addlinespace[2pt]
Euclidean param.\ + rescaling + Adam \citep{bdeir2025} & $0.0001$ & $0.287\pm0.011$ & $46.1$ & $3.59$ & 0/5 \\
 & $0.0003$ & $0.870\pm0.006$ & $2.5$ & $6.62$ & 0/5 \\
 & $0.001$ & $0.965\pm0.002$ & $1.4$ & $8.56$ & 0/5 \\
 & $0.003$ & $0.988\pm0.001$ & $1.1$ & $8.98$ & 0/5 \\
 & $0.01$ & $0.994\pm0.001$ & $1.0$ & $9.08$ & 0/5 \\
 & $0.03$ & $0.992\pm0.001$ & $1.0$ & $9.10$ & 0/5 \\
 & $0.1$ & $0.980\pm0.003$ & $1.2$ & $9.10$ & 0/5 \\
\addlinespace[2pt]
explicit RSGD + rescaling after the step \citep{bdeir2025} & $0.01$ & $0.465\pm0.011$ & $22.7$ & $2.12$ & 0/5 \\
 & $0.03$ & $0.433\pm0.004$ & $18.5$ & $2.20$ & 0/5 \\
 & $0.1$ & $0.466\pm0.001$ & $13.5$ & $2.42$ & 0/5 \\
 & $0.3$ & $0.544\pm0.002$ & $10.0$ & $2.89$ & 0/5 \\
 & $1$ & $0.623\pm0.013$ & $7.6$ & $4.06$ & 0/5 \\
 & $2$ & $0.627\pm0.027$ & $7.3$ & $5.62$ & 0/5 \\
 & $3$ & $0.577\pm0.031$ & $8.5$ & $8.86$ & 0/5 \\
 & $10$ & $0.116\pm0.019$ & $243.2$ & $35.23$ & 2/5 \\
 & $30$ & $0.140\pm0.063$ & $558.9$ & $35.23$ & 5/5 \\
 & $100$ & $0.064\pm0.013$ & $272.8$ & $35.23$ & 5/5 \\
 & $1000$ & $0.013\pm0.001$ & $528.9$ & $35.23$ & 5/5 \\
\addlinespace[2pt]
RADAM, geoopt ref.\ (proj.\ $12.2$) & $0.0001$ & $0.160\pm0.003$ & $87.1$ & $1.30$ & 0/5 \\
 & $0.0003$ & $0.265\pm0.018$ & $48.9$ & $3.70$ & 0/5 \\
 & $0.001$ & $0.799\pm0.006$ & $4.4$ & $9.10$ & 0/5 \\
 & $0.003$ & $0.856\pm0.004$ & $4.2$ & $10.30$ & 0/5 \\
 & $0.01$ & $0.799\pm0.005$ & $6.8$ & $10.50$ & 0/5 \\
 & $0.03$ & $0.723\pm0.003$ & $11.3$ & $10.00$ & 0/5 \\
 & $0.1$ & $0.652\pm0.001$ & $20.0$ & $12.20$ & 0/5 \\
\addlinespace[2pt]
RDoG (reimpl., no $\zeta$) & $r_\epsilon{=}0.001$ & $0.862\pm0.010$ & $43.1$ & $35.23$ & 5/5 \\
 & $r_\epsilon{=}0.01$ & $0.852\pm0.008$ & $45.3$ & $35.23$ & 5/5 \\
 & $r_\epsilon{=}0.1$ & $0.842\pm0.013$ & $48.8$ & $35.23$ & 5/5 \\
 & $r_\epsilon{=}1$ & $0.757\pm0.020$ & $78.4$ & $35.23$ & 5/5 \\
\addlinespace[2pt]
RDoG (no $\zeta$) + implicit (attr.\ last) & $r_\epsilon{=}0.001$ & $0.982\pm0.005$ & $1.1$ & $16.46$ & 0/5 \\
 & $r_\epsilon{=}0.01$ & $0.982\pm0.006$ & $1.1$ & $15.95$ & 0/5 \\
 & $r_\epsilon{=}0.1$ & $0.979\pm0.005$ & $1.1$ & $15.61$ & 0/5 \\
 & $r_\epsilon{=}1$ & $0.950\pm0.005$ & $1.5$ & $15.50$ & 0/5 \\
\addlinespace[2pt]
RDoG (no $\zeta$) + implicit (attr.\ first) & $r_\epsilon{=}0.001$ & $0.911\pm0.003$ & $36.6$ & $33.72$ & 0/5 \\
 & $r_\epsilon{=}0.01$ & $0.911\pm0.005$ & $35.8$ & $33.74$ & 0/5 \\
 & $r_\epsilon{=}0.1$ & $0.909\pm0.003$ & $33.6$ & $34.17$ & 0/5 \\
 & $r_\epsilon{=}1$ & $0.853\pm0.007$ & $39.1$ & $35.23$ & 1/5 \\
\addlinespace[2pt]
\bottomrule
\end{tabular}
\end{table}

\paragraph{Reproducibility.}
Every number and figure is generated by the accompanying scripts from fixed seeds. \texttt{results/v2\_all.json} holds all $2{,}251$ WordNet and SNAP runs, and \texttt{synth.json}, \texttt{tail.json} and \texttt{drift\_lr*.json} hold the single-seed synthetic and tail runs and the batch-frozen drift diagnostic of Appendix~\ref{app:details}. Of the $2{,}251$ runs, $2{,}046$ carry per-epoch radius and loss traces; the remaining $205$ (the post-step rescaling rows, the Euclidean parameterization without rescaling, the geoopt reference and the sub-grid RADAM and $\zeta$-RDoG step sizes) were reconstructed from the run logs and carry summary statistics only, at the printed precision. \texttt{verify\_rescale\_cap.py} reproduces the float64 breakdown of the post-step rescaling reported in Section~\ref{sec:experiments}, against $80$-digit arithmetic. The direct tests of Appendix~\ref{app:tests} are produced by \texttt{theory\_tests.py}, whose inner loops are the C kernels of \texttt{theory\_kernels.c} (compiled on first use by \texttt{tt\_kernels.py}), and their tables and Figure~\ref{fig:theorytests} by \texttt{make\_theory\_tables.py} and \texttt{make\_theory\_figs.py}. Their outputs are in \texttt{results/theory\_reference}, and \texttt{compare\_theory.py} compares a rerun with them. \texttt{README.md} lists the commands, the plan definitions and the measured cost model behind the runtime estimates.

\section{AI Use Statement (full)}
\label{app:llm}

We disclose that an LLM (Anthropic's Claude) played a significant role in this work beyond general-purpose assistance: under the direction of the human author(s), it implemented the experimental codebase, executed and monitored the experiments, drafted the proofs from jointly developed strategies, and produced the manuscript text, including revisions in response to expert critique. All theorem statements, proofs, experimental protocols, and reported numbers were reviewed by the human author(s), who bear final responsibility for the content, and the raw result files accompany the paper to permit independent verification.

\end{document}